\documentclass[10pt,a4paper]{amsart}

\usepackage{verbatim}
\usepackage{tikz}

\usepackage[toc]{appendix}
\usepackage[T1]{fontenc}

\usepackage{graphicx}
\usepackage{enumerate}
\usepackage{amsmath,amsfonts,amssymb}
\usepackage{color}
\def\loc{\operatorname{loc}}
\usepackage{cite}
\usepackage{ latexsym }
\definecolor{citation}{rgb}{0.11,0.67,0.84}
\definecolor{formula}{rgb}{0.1,0.2,0.6}
\definecolor{url}{rgb}{0.11,0.67,0.84}
\usepackage{pgf,tikz}
\usepackage{mathrsfs}
\usepackage{fancyhdr}
\usepackage{dutchcal}

\newcommand{\medint}{-\kern -,375cm\int}

\newcommand{\medintinrigo}{-\kern -,315cm\int}

\makeatletter
\newcommand{\linethrough}{\mathpalette\@thickbar}
\newcommand{\@thickbar}[2]{{#1\mkern0mu\vbox{
    \sbox\z@{$#1#2\mkern-0.5mu$}%
    \dimen@=\dimexpr\ht\tw@-\ht\z@+2\p@\relax 
    \hrule\@height0.5\p@ 
    \vskip\dimen@
    \box\z@}}
}
\makeatother

\newtheorem{theorem}{Theorem}

\newtheorem{lemma}{Lemma}[section]
\newtheorem{proposition}[lemma]{Proposition}

\newtheorem{corollary}[lemma]{Corollary}
\newtheorem{definition}[lemma]{Definition}
\newtheorem{remark}[lemma]{Remark}

\numberwithin{equation}{section}

\newcommand{\ttt}{\textnormal{\texttt{t}}}

\usepackage{dsfont}

\newcommand{\reqnomode}{\tagsleft@false}

\usepackage{hyperref}

\def\dx{\,{\rm d}x}

\def \d{\,{\rm d}}
\def \diver{\,{\rm div}}

\def\diam{\,{\rm diam}}

\allowdisplaybreaks
\makeatletter
\DeclareRobustCommand*{\bfseries}{%
  \not@math@alphabet\bfseries\mathbf
  \fontseries\bfdefault\selectfont
  \boldmath
}

\makeatother

\newlength{\defbaselineskip}
\newcommand{\mint}{\mathop{\int\hskip -1,05em -\, \!\!\!}\nolimits}

\def \diver{\,{\rm div}}

\newcommand{\R}{\mathbb{R}}

\newcommand{\eps}{\varepsilon}

\newcommand{\er}{\mathbb R}

\newcommand{\snr}[1]{\lvert #1\rvert}
\newcommand{\nr}[1]{\lVert #1 \rVert}
\newcommand{\rif}[1]{\eqref{#1}}
\newcommand{\tx}[1]{\textnormal{\texttt{#1}}}

\def\loc{\operatorname{loc}}

\def\eqn#1$$#2$${\begin{equation}\label#1#2\end{equation}}

\def\Xint#1{\mathchoice
   {\XXint\displaystyle\textstyle{#1}}%
   {\XXint\textstyle\scriptstyle{#1}}%
   {\XXint\scriptstyle\scriptscriptstyle{#1}}%
   {\XXint\scriptscriptstyle\scriptscriptstyle{#1}}%
   \!\int}
\def\XXint#1#2#3{{\setbox0=\hbox{$#1{#2#3}{\int}$}
     \vcenter{\hbox{$#2#3$}}\kern-.5\wd0}}

\def\dashint{\Xint-}

\author[De Filippis]{Cristiana De Filippis}  \address{Cristiana De Filippis\\Dipartimento SMFI, Universit\`a di Parma\\ Parco Area delle Scienze 53/A, 43124 Parma, Italy} \email{\url{cristiana.defilippis@unipr.it}}
\author[Kuusi]{Tuomo Kuusi}  \address{Tuomo Kuusi\\Department of Mathematics and Statistics, University of Helsinki\\ Gustaf Hällströmin katu 2, FI-00014 Helsinki, Finland} \email{\url{tuomo.kuusi@helsinki.fi}}
\author[Mingione]{Giuseppe Mingione}  \address{Giuseppe Mingione\\Dipartimento SMFI, Universit\`a di Parma\\ Parco Area delle Scienze 53/A, 43124 Parma, Italy} \email{\url{giuseppe.mingione@unipr.it}}

\begin{document}


\keywords{Regularity, Measure data problems, Calderón-Zygmund theory\vspace{1mm}}

\title[Nonlinear Calder\'on-Zygmund theorems]{Nonlinear Calder\'on-Zygmund theorems}

\begin{abstract} If $1<p< \infty$ and $-\diver \, (|Du|^{p-2}Du)=\mu$ (in the measure data sense), then
\[
\begin{array}{@{}l@{\qquad}l@{}}
D(|Du|^{p-2}Du)\in L^{\gamma}_{\loc}
& \text{if } \mu\in L^{\gamma}_{\loc}, \quad 1<\gamma<2+\sigma_0, \\[4pt]
D(|Du|^{p-2}Du)\in \textnormal{weak-}L^{1}_{\loc}
& \text{if } \mu \text{ is locally a Radon measure}, \\[4pt]
D(|Du|^{p-2}Du)\in L^{1}_{\loc}
& \text{if } \mu\in L\log L_{\loc}.
\end{array}
\]
Here $D$ denotes the distributional gradient when it is a locally integrable function, and the
approximate gradient otherwise, while $\sigma_0$ is a positive constant depending only on $n$ and $p$. 
 \end{abstract}
\maketitle

\setcounter{tocdepth}{1}
{\small \tableofcontents}

\section{Introduction} We consider equations of the type\footnote{In the rest of the paper 
$\Omega$ will denote an open subset of $\er^n$, and we shall always consider the case $n\geq 2$.}
\eqn{mainex}
$$
-\diver \, a(Du)=\mu \qquad \mbox{in}\  \Omega \subset \R^n,
$$ 
where $n\geq 2$, and the vector field $a \colon \R^n \to \R^n$
is modelled on the $p$-Laplacean operator in the sense that it satisfies the assumptions 
\eqn{0}
$$
\begin{cases}
\displaystyle
\ a\in C^0(\mathbb{R}^{n};\mathbb{R}^{n})\cap C_{\loc}^{1}(\mathbb{R}^{n}\setminus \{0\};\mathbb{R}^{n})\vspace{1.5mm}\\
\displaystyle
\ \snr{a(z)}+\snr{\partial a(z)} (|z|^2+s^{2})^{1/2}\le \Lambda (|z|^2+s^{2})^{(p-1)/2}\vspace{1.5mm}\\
\displaystyle
\ \langle\partial a(z)\xi,\xi\rangle\ge \Lambda^{-1} (|z|^2+s^{2})^{(p-2)/2}\snr{\xi}^{2}, 
\end{cases} \quad 1<p, 
\ \ 0\leq s, \ \   1 \leq \Lambda,
$$ 
for every $z\in \er^n\setminus\{0\}, \xi\in \er^n$. In fact, the admissible case $a(z)= |z|^{p-2}z$ provides us with the non-homogeneous $p$-Laplacean equation
\eqn{pipinolap}
$$-\diver \, (|Du|^{p-2}Du)=\mu,$$
which is degenerate for $p>2$ and singular for $1<p<2$\footnote{In this respect note that the parameter $s$ appearing in \eqref{0} serves to distinguish the degenerate/singular case, given by $s=0$, from the non-degenerate case $s>0$.}. Although these operators are naturally defined on the Sobolev spaces $W^{1,p}$, solvability is not always possible in such spaces when the datum $\mu$ has low integrability properties or it is a measure \footnote{A distributional solution to \eqref{mainex} may have
infinite energy, as the example of $G_p$ below shows already
for $p=2$. If $\Omega$ is bounded and $u\in W^{1,p}(\Omega)$ is an energy solution
to \eqref{mainex}, then
$\mu\in W^{-1,p'}(\Omega)=(W^{1,p}_0(\Omega))^*$,
where $p'=p/(p-1)$, and the weak formulation reads
$$
\int_{\Omega}\langle a(Du),D\varphi\rangle\dx
=\langle\mu,\varphi\rangle
\qquad\mbox{for every }\varphi\in W^{1,p}_0(\Omega).
$$
}. Here we are interested precisely in this case and in the related maximal Calderón-Zygmund estimates for solutions to \eqref{mainex}. This is a classical problem that has attracted attention over decades. In the spirit of the approaches first pioneered in \cite{dm10,km11}, our aim here is to derive unifying linear estimates for solutions to such nonlinear problems. For this reason we briefly recap the situation by recalling prototypical results valid for the Poisson equation 
\eqn{poisson}
$$-\Delta u=\mu.$$ 
In this case the following maximal gradient integrability estimates hold (take $\Omega$ to be a ball with homogeneous Dirichlet data, for instance):
\eqn{sta2}
$$
\|D u\|_{L^{\frac{n\gamma}{n-\gamma}}} \lesssim \|\mu\|_{L^\gamma}, \ \  1<\gamma <n, \qquad  
\|D u\|_{\mathcal M^{\frac{n}{n-1}}} \lesssim \|\mu\|_{L^1},
$$
where 
\eqn{marci}
$$\mathcal M^\gamma(\Omega)\equiv L(\gamma,\infty)(\Omega)\equiv  \textnormal{weak-}L^{\gamma}(\Omega)$$ denotes the Marcinkiewicz space for $\gamma>0$. This is defined as the set of measurable maps 
$g\colon \Omega \to \er^k$ such that\footnote{Note that $\|g\|_{\mathcal M^\gamma(\Omega)}$ is only a quasinorm.}
\eqn{marc}
$$
\|g\|_{\mathcal M^\gamma(\Omega)}^\gamma =\|g\|_{L(\gamma, \infty)(\Omega)}^\gamma:= \sup_{\tau >0} \tau^\gamma |\{x \in \Omega \, \colon\, |g(x)|>\tau\}|<\infty \,. 
$$
The second estimate in \eqref{sta2} still holds when $\mu$ is a Radon measure, provided a suitable notion of solution is  considered. This, in the linear case, has been done in several ways and for general equations, starting from the classical paper by Littman, Stampacchia and Weinberger \cite{lsw63}. 

The existence and gradient integrability theory in the nonlinear case \eqref{mainex} started in the classical papers \cite{bg89,bg92,bgv93,isei}, where gradient higher integrability results analogous to those in \eqref{sta2} were established. Indeed, for the model equation \eqref{pipinolap} on a ball with homogeneous Dirichlet data, these estimates read
\eqn{sta3}
$$
\|D u\|_{L^{\frac{n\gamma(p-1)}{n-\gamma}}}^{p-1} \lesssim \|\mu\|_{L^\gamma}, \quad 1<\gamma <n, \qquad   
\|D u\|_{\mathcal M^{\frac{n(p-1)}{n-1}}}^{p-1} \lesssim \|\mu\|_{L^1}. 
$$
In such a theory great emphasis is put on the case when $\mu$ is a measure, when (distributional) solutions do not in general belong to $W^{1,p}$. These are usually called very weak solutions. We refer to the subsequent Section \ref{solasec1}, and in particular Remark \ref{solare}, for a thorough discussion on the precise notion of solution adopted in this setting. 

The higher order theory was instead initiated in \cite{min07}, where the author proved that solutions to general nonlinear equations as in \eqref{mainex} with right-hand side being a Radon measure are such that\footnote{The restriction $p\le n$ singles out the range in which
a Radon measure need not belong to $W^{-1,p'}_{\loc}(\Omega)$,
as the example of a Dirac mass shows. For $p>n$, every Radon
measure belongs to this space by Morrey's inequality.
See also Remark \ref{solare}.}
\eqn{sharpy1}
$$
Du\in W_{\loc}^{\frac{\sigma}{p-1},p-1}, \qquad 2\leq p \leq n, \qquad \mbox{for every $\sigma \in (0,1)$}\,.
$$
In particular, it holds that
\eqn{sharpy2}
$$
Du\in W_{\loc}^{\sigma,1} , \qquad p=2, \qquad  \mbox{for every $\sigma\in (0,1)$}
$$
and this is a sharp result when considering the realm of fractional Sobolev spaces as the classical Calder\'on-Zygmund theory fails in the limiting $L^1$-case. The sharpness of  \eqref{sharpy1}, and also of the weak estimate in \eqref{sta3}, can be deduced by looking at
$$
\left\{
    \begin{array}{cc}
    -\Delta_p u=\delta & \qquad \mbox{in $B_1$}\\[4pt]
        u= 0&\qquad \mbox{on $\partial B_1$\,,}
\end{array}\right.
$$
 involving the Dirac measure charging the origin on the right hand side, whose solution is
 \eqn{greenpbb}
$$
G_p(x)\thickapprox
\begin{cases}
|x|^{\frac{p-n}{p-1}}-1
 & \mbox{if} \ \ 1<p<n,\\[4pt]
\log\frac1{|x|}
& \mbox{if} \ \ p=n,\\[4pt]
1-|x|^{\frac{p-n}{p-1}}
& \mbox{if} \ \ p>n.
\end{cases}
$$
Moreover, \cite[Theorem 5]{min10} proves that, if
$\mu\in L^\gamma$, then\footnote{The upper bound on $\gamma$ corresponds to the
duality threshold $np/(np-n+p)$, as displayed in the title of \cite{min10}. Below this threshold,
$L^\gamma$ is not contained in the dual of $W^{1,p}_0$,
and solutions need not belong to the energy space.}
$$
Du\in W_{\loc}^{\frac{\sigma}{p-1},\gamma(p-1)},
\qquad
2\le p<n,\qquad
0<\sigma<1,\qquad
1<\gamma\le\frac{np}{np-n+p}.
$$
We refer to \cite{min11} for a survey of such results. For $p>2$, the differentiability order in \eqref{sharpy1}
depends on $p$ and remains below one; this reflects the degeneracy of the $p$-Laplacean operator. A natural way to
recover a full differentiability scale which is independent of $p$
is to look at  $a(Du)$, rather than $Du$.
 The main advantage is that the intrinsic vector field $a(Du)$, called the stress or the flux, incorporates the degeneracy features of equation \eqref{mainex} that can be viewed as a linear equation in $a(Du)$ rather than a nonlinear one in $Du$. In \cite{akm18} the authors proved that, again when $\mu$ is a Radon measure, 
\eqn{sharpy4}
$$
a(Du)\in W_{\loc}^{\sigma,1} , \qquad 2-\frac1n < p\leq n, \qquad 0<\sigma<1
$$
holds, and this last result easily implies \eqref{sharpy1}-\eqref{sharpy2} when $p\geq 2$ as again shown in \cite{akm18}. Further results in this direction have been obtained in the planar case $n=2$ and for $p>2$ in the interesting work \cite{bdw20}, where Balci, Diening and Weimar transfer fractional Besov and Triebel--Lizorkin regularity from $F$ to the flux $|Du|^{p-2}Du$ in the case $\mu=-\diver\,  F$. See also \cite{dks12} for pointwise oscillation estimates for $|Du|^{p-2}Du$. Towards a full analog of Calder\'on-Zygmund theory, it is now tempting to ask for a limiting case of \eqref{sharpy4} when $\sigma \to 1$. The Poisson equation \eqref{poisson} suggests what to expect from
\eqref{sharpy4} at the endpoint $\sigma=1$. Let $E$ be the fundamental
solution of $-\Delta$ and, for $\mu\in C^\infty_c(\er^n)$, set
\eqn{rappresenta}
$$
u=E*\mu.
$$
The classical weak-$(1,1)$ estimate of Calder\'on and Zygmund \cite{cz52}
gives
\eqn{sti10}
$$
\|D^2u\|_{\mathcal M^{1}(\er^n)}
\lesssim_n \|\mu\|_{L^1(\er^n)}.
$$
By a classical localization procedure involving cut-off functions, we also have 
\eqn{sti11}
$$
\|D^2u\|_{\mathcal M^{1}(B_R)}
\lesssim_n
\frac{1}{R}\int_{B_{2R}}|Du|\dx
+ \int_{B_{2R}}|\mu|\dx, 
$$
where $B_R\Subset B_{2R}$ are concentric balls. 
In both estimates, $\mathcal M^1$ cannot in general be replaced by $L^1$.
For $\mu\in L^1$, or more generally for Radon measure data, existence of locally integrable second derivatives of solutions in general fails. This leads us to consider the
approximate derivative of $Du$, whose definition we now recall.
\begin{definition}[Approximate gradient]\label{d.apgradient}
Let $\Omega\subset\mathbb R^n$ be open and let
$w:\Omega\to\mathbb R^k$ be a measurable map.
We say that $w$ is approximately differentiable
at $x\in\Omega$ if there exists a matrix 
$\xi\in\mathbb R^{k\times n}$ such that, for every
$\varepsilon>0$,
$$
\lim_{r\to 0}\frac{|\left\{y\in B_r(x):|w(y)-w(x)-\xi(y-x)|>\varepsilon|y-x|\right\}|}{|B_r(x)|}=0.
$$
The matrix $\xi$ is uniquely determined by the previous property and it is denoted by $D_{\mathrm{ap}}w(x)$ and it is called the approximate derivative of $w$ at $x$. When $w\in W^{1,1}_{\loc}(\Omega)$, we have $Dw=D_{\mathrm{ap}}w$ almost everywhere.  
\end{definition} 
In this respect, Calder\'on and Zygmund
\cite[p.~137]{cz52} observed that  the gradient of the Newtonian potential
of a measure, like the one in \eqref{rappresenta}, is approximately differentiable almost everywhere.
Their representation of the approximate derivatives together with \eqref{sti10} yields, again after standard localization
\eqn{sti112}
$$
\|D_{\mathrm{ap}}Du\|_{\mathcal M^{1}(B_R)}
\lesssim_n
\frac{1}{R}\int_{B_{2R}}|Du|\dx
+|\mu|(B_{2R}).
$$
 More results in this direction have been obtained by Alberti, Bianchini and Crippa \cite[Theorem 3.4, (3.4), and Remark 4.5(ii)]{abc14}. Needless to say, when instead $\mu\in L^\gamma$, $1<\gamma < \infty$, the mapping properties of the operator defined via \eqref{rappresenta} imply $D^2u\in L^\gamma$, and this is the most well-known example of classical Calderón-Zygmund theory. In this case local estimates read as (see Section \ref{notazioni} below for the notation used here)
\eqn{gammalineare}
$$
\left(
\dashint_{B_R}|D^2u|^\gamma\dx
\right)^{1/\gamma}
\lesssim_{n,\gamma}
\frac{1}{R}
\dashint_{B_{2R}}|Du|\dx
+\left(
\dashint_{B_{2R}}|\mu|^\gamma\dx
\right)^{1/\gamma}. 
$$
We finally come to a borderline case. For the Poisson equation \eqref{poisson}, it is classical that $\mu\in L\log L_{\loc}(\Omega)$ implies $D^2u\in L^1_{\loc}(\Omega)$. Recall that $\mu \in L\log L(\Omega)$ means 
\eqn{normalog}
$$
\|\mu\|_{L\log L(\Omega)} :=\int_{\Omega} |\mu| \log \left(\textnormal{e}+ \frac{|\mu|}{\int_{\Omega}|\mu|\dx}\right) \dx<\infty\footnote{Note that the quantity in \rif{normalog} defines a norm in the space $L\log L(\Omega)$, as proved in \cite{iv99}. As a convention, we set this quantity equal to zero when $\mu\equiv 0$ almost everywhere. 
The local variant $L\log L_{\loc}(\Omega)$ can be defined in the obvious way.}. 
$$
In this paper we show that, although the proof of these three Hessian integrability results is linear, being linked to the representation formula in \eqref{rappresenta}, their nature is instead nonlinear and they extend to equations as in \eqref{mainex} when $a(Du)$ replaces $Du$. We indeed provide a full nonlinear analog of the classical Calderón-Zygmund results by showing that
\eqn{summy} 
$$
\begin{array}{@{}l@{\qquad}l@{}}
Da(Du)\in L^{\gamma}_{\loc}
& \text{if } \mu\in L^{\gamma}_{\loc}, \quad 1<\gamma<2+\sigma_0, \\[4pt]
Da(Du)\in \textnormal{weak-}L^{1}_{\loc}
& \text{if } \mu \text{ is locally a Radon measure}, \\[4pt]
Da(Du)\in L^{1}_{\loc}
& \text{if } \mu\in L\log L_{\loc}.
\end{array}
$$
This comes along with natural local estimates, extending those in \eqref{sti11} and \eqref{gammalineare}. 
In the above display $D$ denotes the distributional gradient when it is
represented by a locally integrable function, and the approximate gradient otherwise. Note that \eqref{summy}$_1$   was known in certain cases $\gamma \in [2, 2+\eps)$, where it follows by testing function methods - corresponding to Plancherel theorem in the classical linear case; see for instance the works of Cianchi and Maz'ya \cite{cm14,cm18} and Guarnotta and Mosconi \cite{gm23}. One ingredient of our proof is indeed  an 
extension of Cianchi and Maz'ya's results to vector fields $a$ satisfying
\eqref{0}, without assuming symmetry
of their Jacobian; see Theorem \ref{megliosola}. 

The plan for the rest of this section is now as follows. In Section \ref{solasec1} we introduce the natural notions of solution which enable us to deal with measure data and low-integrability problems in the nonlinear case. Such notions are standard in the literature. The results 
in \eqref{summy} hold precisely for such solutions. The statements and the a priori estimates related to \eqref{summy} will be presented in Section \ref{risultaticz} for the three cases $\mu\in L^{\gamma}$, $\mu$ is a measure and $\mu \in L\log L$.  We believe that techniques developed here will find applications elsewhere too. 

In the rest of the paper $n,p,\Lambda$ will always be the ones appearing in \rif{0} and will be fixed throughout.

\subsection{The notion of solution.}\label{solasec1}
As already remarked after \rif{sta3}, for measure data problems solutions need not belong to the natural
energy space $W^{1,p}_{\loc}(\Omega)$.  
See the discussion in \cite{km14,min11} and related references. The prototypical example is given by the function $G_p$ in \eqref{greenpbb}, that indeed belongs to $W^{1,p}$ only when $p>n$. The situation is in fact even more problematic, as $G_p$ belongs to $W^{1,1}$ only when 
\eqn{thebound}
$$
p>2-\frac1n\,.
$$
Therefore even Sobolev regularity fails when $p$ is close to one. For this reason, we divide our analysis according to the occurrence of \eqref{thebound}. 
There are several ways to introduce solutions to measure data problems, all essentially equivalent when measures are positive \cite{kkt11}\footnote{Specifically, for nonnegative measure data, the notions of SOLA, renormalized solution and $\mathcal A$-superharmonic solution are locally equivalent under the assumptions of \cite{kkt11}.}. 
We adopt the very natural one of SOLA (Solution Obtained as Limit of Approximations). These are essentially solutions obtained as limits of energy solutions of equations with more regular data. Such a selection principle yields sharp a priori gradient estimates reflecting the regularity properties of $G_p$ in \eqref{greenpbb}, that can be indeed used to test the optimality of the results. This definition finds its origin in \cite{bg89,bg92}, where indeed existence and basic gradient integrability estimates have been obtained for SOLA. 
Following \cite[Definition 1.1]{km18}, we adopt the following
formulation of SOLA, which is suitable for local problems. 
\begin{definition}\label{defisola}
Let $p>2-1/n$, and let $a$ satisfy \eqref{0}.
Let $\mu$ be a locally finite signed Radon measure on
$\Omega$. A function $u\in W^{1,1}_{\loc}(\Omega)$, with
$
|u|^{p-1}+|Du|^{p-1}\in L^1_{\loc}(\Omega),
$
is called a SOLA to \eqref{mainex} if there exist a sequence 
$\{\mu_i\}\subset  C^\infty(\Omega)$ and local weak solutions
$u_i\in W^{1,p}_{\loc}(\Omega)$ to
$
-\diver\, a(Du_i)=\mu_i$
in $\Omega,
$
such that, for every open set $U\Subset\Omega$,
\eqn{sola.conv}
$$
\lim_{i\to\infty}
\int_U(|u_i-u|^{p-1}+|Du_i-Du|^{p-1})\dx=0.
$$
Moreover, it is required that 
$
\mu_i\rightharpoonup^*\mu~$
locally in the sense of measures, 
and
\eqn{sola.mass}
$$
\limsup_{i\to\infty}\int_B|\mu_i|\dx
\le|\mu|(\overline B)
\qquad\mbox{for every ball }B\Subset\Omega.
$$
When $\mu\in L^{1}_{\loc}(\Omega)$ we additionally require that 
$
\mu_i\to\mu$
strongly in $L^{1}_{\loc}(\Omega)$.
\end{definition}
For $p\ge2$, condition \eqref{sola.conv} is precisely
strong convergence in $W^{1,p-1}_{\loc}(\Omega)$.
For $p<2$, it is understood in the very sense of \rif{sola.conv}, without requiring strong convergence in
$W^{1,1}_{\loc}(\Omega)$.
Condition \eqref{sola.mass} controls the total variation
of the approximating data and is relevant because the
measures we are considering may be signed. The continuity of $a$ and \eqref{sola.conv} imply that
$a(Du_i)\to a(Du)$ locally in measure. Moreover,
\eqref{sola.conv} implies that the family
$\{|Du_i|^{p-1}\}$ is locally uniformly integrable.
By the growth assumption on $a$, the same holds for
$\{a(Du_i)\}$. Vitali's convergence theorem, or a variant of Lebesgue dominated convergence, therefore yields
\eqn{solaflussi}
$$
a(Du_i)\to a(Du)
\qquad\mbox{strongly in }L^1_{\loc}(\Omega;\mathbb R^n).
$$
Passing to the limit in the weak formulations, we conclude
that every SOLA is a distributional solution:
\eqn{debole}
$$
\int_\Omega\langle a(Du),D\varphi\rangle\dx
=\int_\Omega\varphi\,{\rm d}\mu
\qquad\mbox{for every }\varphi\in C^\infty_0(\Omega).
$$
For $1<p\le 2-1/n$, solutions, in any way they are defined, need not belong to
$W^{1,1}_{\loc}(\Omega)$, as again displayed by $G_p$ in \eqref{greenpbb}. In this range, the gradient cannot in general be
represented by a locally integrable weak gradient and a need for a weaker notion emerges. 
Following the approach of \cite{dhm97}, we again make use of the
approximate gradient and adopt for this case the 
notion of solution obtained as a limit of approximations. In this case, the ghost of Sobolev regularity comes into play via \eqref{ghost} below. 
\begin{definition}\label{solasingolare}
Let $1<p\le2-1/n$, and let $a$ satisfy \eqref{0}.
Let $\mu$ be a locally finite signed Radon measure
on $\Omega$. Let $u:\Omega\to\mathbb R$ be a measurable function,
approximately differentiable almost everywhere, such that
\eqn{ghost}
$$
\begin{cases}
\eta\circ u\in W^{1,1}_{\loc}(\Omega)
\qquad\mbox{for every }\eta\in C^1_{0}(\mathbb R)\\[4pt]
|u|^{p-1}+|D_{\mathrm{ap}}u|^{p-1}
\in L^1_{\loc}(\Omega).
\end{cases}
$$
We call $u$ a SOLA to \eqref{mainex}
if there exist $\mu_i\in C^\infty(\Omega)$ and local
weak solutions $u_i\in W^{1,p}_{\loc}(\Omega)$ to
$
-\diver\,a(Du_i)=\mu_i$
in $\Omega$, 
such that, for every open set $U\Subset\Omega$,
\eqn{solasingulare}
$$
\lim_{i\to\infty}
\int_U
\left(
|u_i-u|^{p-1}
+|Du_i-D_{\mathrm{ap}}u|^{p-1}
\right)\dx=0.
$$
Moreover, it is required that 
$
\mu_i \rightharpoonup^*\mu$
locally in the sense of measures,
and \eqref{sola.mass} holds. 
When $\mu\in L^{1}_{\loc}(\Omega)$, we additionally require that
the same approximating sequence satisfy
$
\mu_i\to\mu$ 
strongly in $L^{1}_{\loc}(\Omega).$
\end{definition}
\begin{remark}\label{solino}{\em 
It is easily seen that  both \eqref{solaflussi} and \eqref{debole} hold in this case when $Du$ is replaced by $D_{\mathrm{ap}}u$. For $1<p\le2-1/n$, the solutions constructed in the scalar
case in \cite[Theorem 2]{dhm97}, under assumptions 
\eqref{0}, fulfill Definition \ref{solasingolare} and are
therefore covered by our local regularity results. Another notion of solution suitable to the case $p<2-1/n$ and which is related to the one in Definition \ref{solasingolare} is the one of renormalized solution and it is considered in \cite{iquattro} for the global case.}
\end{remark}

\subsection{Calder\'on-Zygmund type results}\label{risultaticz}
We now come to the main results of the paper, hereby detailing the picture in \rif{summy}. These fall into three cases. The first is when data $\mu$ belong to $L^\gamma$, locally, for $\gamma>1$. The second is when $\mu$ is a (locally finite) Radon measure.  The third is when $\mu \in L\log L_{\loc}$. 
\begin{theorem}[Nonlinear Calder\'on-Zygmund I]\label{teogamma}
Let $p>1$ and let $a\colon\er^n\to\er^n$ satisfy \eqref{0}.
There exists $\sigma_0\equiv\sigma_0(n,p,\Lambda)>0$
such that the following holds whenever
\eqn{migliora}
$$1<\gamma< 2+\sigma_0\qquad \mbox{and} \qquad \mu\in L^\gamma_{\loc}(\Omega).$$
\begin{itemize}
\item If $p>2-1/n$ and $u$ is a SOLA to \eqref{mainex} in the sense
of Definition \ref{defisola}, then
\eqn{locally}
$$
a(Du)\in W^{1,\gamma}_{\loc}(\Omega;\er^n).
$$
Moreover, 
\eqn{gammanonlineare}
$$
\left(\dashint_{B_R}|Da(Du)|^\gamma\dx\right)^{1/\gamma}
\le \frac cR\dashint_{B_{2R}}(|a(Du)|+s^{p-1})\dx
   +c\left(\dashint_{B_{2R}}|\mu|^\gamma\dx\right)^{1/\gamma}
$$
holds whenever $B_R\Subset B_{2R}\subset \Omega$ are concentric balls, where $c\equiv c(n,p,\Lambda,\gamma)$.
\item If $1<p\le 2-1/n$ and $u$ is a SOLA to \eqref{mainex} in the
sense of Definition \ref{solasingolare}, the same conclusions hold
with $D_{\mathrm{ap}}u$ in place of $Du$.
\end{itemize}
\end{theorem}

\begin{remark}\label{sferetta}{\em Here, and for all the rest of the paper, when encountering statements like Theorem \ref{teogamma}, we can always assume that $B_{2R}\Subset \Omega$. This follows by taking small concentric balls $B_r\Subset B_{R}$ in place of $B_R$, and then letting $r \uparrow R$.}
\end{remark}

Theorem \ref{teogamma} is in fact a special case of a more general result asserting that the same estimates hold for general Lorentz spaces, that is Theorem \ref{teogammagen} in Section \ref{generale} below, and claiming that 
$$
\mu \in L_{\loc}(\gamma,q)(\Omega), \quad 1<\gamma<2+\sigma_0, \quad  0<q\leq \infty \quad  \Longrightarrow \quad Da(Du)\in L_{\loc}(\gamma,q)(\Omega;\er^{n\times n}).
$$ In particular, \eqref{gammanonlineare} follows taking $\gamma=q$ in \eqref{stimalorentz}; see \eqref{lolo} below. Note that Theorem \ref{teogamma} recovers the
corresponding local estimates of \cite{cm18, gm23} under the common structural and integrability
assumptions. See Remark \ref{uppere} below for the upper bound on $\gamma$ and \cite{cm20} for a parabolic case. 
\begin{theorem}[Nonlinear Calder\'on-Zygmund II]\label{teomisura}
Let $p>1$ and let $a\colon \er^n\to \er^n$ be a vector field  
satisfying \eqref{0}; let $\mu$ be a locally finite signed Radon measure
on $\Omega$.
\begin{itemize}
\item If $p>2-1/n$ and $u$ is a SOLA to \eqref{mainex} in the sense of
Definition \ref{defisola}, then
\eqn{locallym}
$$
D_{\mathrm{ap}}a(Du)\in\mathcal M^1_{\loc}(\Omega).
$$
Moreover, 
\eqn{misureprin}
$$
\|D_{\mathrm{ap}}a(Du) \|_{\mathcal M^1(B_R)}
\le
\frac{c}{R}
\int_{B_{2R}}(|a(Du)|+s^{p-1})\dx
+c|\mu|(B_{2R})
$$
holds whenever $B_R\Subset B_{2R}\subset \Omega$ are concentric balls, with  $c\equiv c(n,p,\Lambda)$.
\item If $1<p \leq 2-1/n$ and $u$ is a SOLA to \eqref{mainex} in the sense of
Definition \ref{solasingolare}, then \eqref{locallym}-\eqref{misureprin} hold with $D_{\mathrm{ap}}u$ in place of $Du$. \end{itemize}
\end{theorem}
Estimates \eqref{misureprin} and \eqref{gammanonlineare}
extend \eqref{sti112} and \eqref{gammalineare}, respectively (take $a(z)\equiv z$), 
to the nonlinear setting, including general vector fields
with linear growth when $p=2$. For $1<\gamma<n$ in the range covered by
Theorem \ref{teogamma}, Sobolev embedding also recovers
the corresponding local gradient integrability in the first estimate of 
\eqref{sta3}.
\begin{theorem}[Nonlinear Calder\'on-Zygmund III]\label{teologl}
Let $p>1$, let $a\colon\er^n\to\er^n$ satisfy \eqref{0}, and let
$\mu\in L\log L_{\loc}(\Omega)$.
\begin{itemize}
\item If $p>2-1/n$ and $u$ is a SOLA to \eqref{mainex} in the sense of
Definition \ref{defisola}, then
\eqn{localew}
$$
a(Du)\in W^{1,1}_{\loc}(\Omega;\er^n).
$$
Moreover,
\eqn{logmedia}
$$
\dashint_{B_R} |Da(Du)|\dx
\le \frac cR\dashint_{B_{2R}}(|a(Du)|+s^{p-1})\dx
   +c\dashint_{B_{2R}}|\mu|
     \log \left(\textnormal{e}+\frac{|\mu|}{\dashint_{B_{2R}}|\mu|\dx}\right)\dx
$$
holds whenever $B_R\Subset B_{2R}\subset \Omega$ are concentric balls, where $c\equiv c(n,p,\Lambda)$. The last integral in \eqref{logmedia} is understood to be zero when $\dashint_{B_{2R}}|\mu|\dx=0$. 
\item If $1<p\le 2-1/n$ and $u$ is a SOLA to \eqref{mainex} in the sense
of Definition \ref{solasingolare}, the same conclusions hold with
$D_{\mathrm{ap}}u$ in place of $Du$.
\end{itemize}
\end{theorem}

\begin{remark}[Data, SOLA and energy solutions]\label{solare}
{\em
Let $p>1$, and let $u$ be a SOLA in the sense of
Definition \ref{defisola} or \ref{solasingolare}, depending on the occurrence of \eqref{thebound}. If
\eqn{dualino}
$$
\mu\in L^1_{\loc}(\Omega)\cap W^{-1,p'}_{\loc}(\Omega),
$$
then $u\in W^{1,p}_{\loc}(\Omega)$ and $u$ solves
\eqref{mainex} in the usual weak sense. See Section \ref{dualinosec} for a justification. Note that a natural, global definition of SOLA can be given for solutions to homogeneous problems of the type 
$$
\begin{cases}
\displaystyle
\ -\diver\,a(Du)=\mu\quad &\mbox{in} \ \ \Omega\\
\displaystyle
\ u=0\quad &\mbox{on} \ \ \partial \Omega
\end{cases}
$$
as for instance described in \cite{bg89}. 
In this case, when $\mu\in L^1(\Omega)\cap W^{-1,p'}(\Omega)$, the
coincidence of SOLA and energy solutions was observed
by Cianchi and Maz'ya \cite[Remark~3.3]{cm17}. By the Sobolev embedding, \eqref{dualino} 
holds whenever $\mu\in L^\gamma_{\loc}(\Omega)$ with
\eqn{antono}
$$
\begin{cases}
\displaystyle
\gamma\ge\frac{np}{np-n+p}
&\mbox{if }1<p<n,\\[2mm]
\gamma>1
&\mbox{if }p=n,\\[1mm]
\gamma\ge1
&\mbox{if }p>n.
\end{cases}
$$
For fixed $1<\gamma<\infty$, condition \eqref{antono} is
equivalent to
$$
p\ge\frac{n\gamma}{n(\gamma-1)+\gamma}.
$$
For $\gamma=2$, this gives $p\ge 2n/(n+2)$, so the energy
regime also includes part of the range $1<p\le 2-1/n$.
When $n=2$ and $\gamma\ge2$, every $p>1$ is admissible.
}
\end{remark}
\begin{remark}[The range in \eqref{migliora} and two counterexamples]\label{uppere}{\em Via an example for the case $p=2$ reported in \cite{acfjk20}, let us observe how the conclusion $a(Du)\in W^{1,\gamma}_{\loc}(\Omega)$ in Theorem \ref{teogamma} 
cannot be, in general, extended to arbitrary exponents $\gamma>2$. Indeed, following \cite[Remark 15]{acfjk20}, for $0<\alpha<1$,
consider
$
f(z):=z^2|z|^{\alpha-1}=u+iv$ for 
$z\in\mathbb C$, 
where $f(0)=0$. In polar coordinates,
$
u(r,\theta)=r^{1+\alpha}\cos(2\theta)$ and $
v(r,\theta)=r^{1+\alpha}\sin(2\theta).
$
Through the correspondence established in
\cite[Theorem 5 and Remark 6]{acfjk20}, this example
yields an autonomous vector field $a$ satisfying
\eqref{0} with $p=2$ ($s$ becoming irrelevant at this stage), such that
$a(Du)=(D_2v,-D_1v)$ and $\diver\, a(Du)=0$. The field $a$ is globally Lipschitz, strongly monotone,
and smooth outside the origin. Its structural constant $\Lambda$ 
depends on $\alpha$.
Since
$
|Da(Du)|=|D^2v|\approx |x|^{\alpha-1}$
for $x\ne0$, 
we have 
$a(Du)\notin W^{1,\gamma}_{\loc}(\mathbb R^2)$
whenever 
$\gamma\ge 2/(1-\alpha).$
In particular, for any prescribed $\gamma>2$, choosing
$\alpha=1-2/\gamma$ gives a counterexample to the extension of \eqref{locally} to this exponent. 
Note that the structural constant $\Lambda$ varies with this choice;
thus this construction does not assert failure for
every $\gamma>2$ at a fixed value of $\Lambda$. This is in accordance with the philosophy of Theorem \ref{megliosola}, where $\sigma_0$ depends also on $\Lambda$. Another example, again in the plane, comes from \cite{bdw20}, and involves the $p$-Laplacean with $1<p<2$ and $\mu=0$. 
Indeed, for planar $p$-harmonic energy solutions $u$, the optimal
H\"older exponent of the flux $|Du|^{p-2}Du$ is
$$
\alpha_p=\frac{p+\sqrt{p^2+12p-12}}{6}<1
$$
by \cite[Section~2.6, p.~606]{bdw20}. Hence, by Morrey's embedding, for every $\gamma>2/(1-\alpha_p)$
there exists a planar $p$-harmonic function $u$ such that
$|Du|^{p-2}Du\notin W^{1,\gamma}_{\loc}$.}
\end{remark}
The higher-integrability estimate stated below plays a key role
in the proof of Theorem~\ref{teogamma}.
\begin{theorem}[Nonlinear improved Plancherel]\label{megliosola}
Let $p>1$ and let $a\colon\er^n\to\er^n$ satisfy \eqref{0}.
There exists $\sigma_0\equiv\sigma_0(n,p,\Lambda)>0$
such that the following holds whenever
\eqn{apparenza}
$$2\leq \gamma\leq  2+\sigma_0\qquad \mbox{and} \qquad \mu\in L^\gamma_{\loc}(\Omega).$$
\begin{itemize}
\item If $p>2-1/n$ and $u$ is a SOLA to \eqref{mainex} in the sense
of Definition \ref{defisola}, then \eqref{locally} holds. 
Moreover, for every choice of 
$\delta>0$, $a_{0}\in\mathbb R^n$, 
\eqn{solalta}
$$
\left(
\dashint_{B_R}|Da(Du)|^\gamma\dx
\right)^{1/\gamma}
\le
\frac{c}{R}
\left(
\dashint_{B_{2R}}|a(Du)-a_{0}|^\delta\dx
\right)^{1/\delta}
+c\left(
\dashint_{B_{2R}}|\mu|^\gamma\dx
\right)^{1/\gamma}
$$
holds whenever $B_R\Subset B_{2R}\subset \Omega$ are concentric balls, where $c\equiv c(n,p,\Lambda,\gamma,\delta)$. 
\item If $1<p\le 2-1/n$ and $u$ is a SOLA to \eqref{mainex} in the
sense of Definition \ref{solasingolare}, the same conclusions hold
with $D_{\mathrm{ap}}u$ in place of $Du$.
\end{itemize}\end{theorem}
Indeed, the number $\sigma_0$ appearing in \eqref{migliora} is exactly the one introduced here in \eqref{apparenza}. The reason why we tie Theorem \ref{megliosola} to the name of Plancherel will become apparent in Section \ref{spiega}.

\subsection{A glimpse of the techniques and ingredients from obstacle problems}\label{spiega}
The proof of \eqref{summy} builds on the comparison schemes and level-set methods developed in \cite{isei,min07,min10,akm18}. In such papers gradient integrability results for solutions were derived; here we deal essentially with second order derivatives (maximal regularity).  
In retrospect, and perhaps surprisingly, the argument follows the spirit
of the original Calder\'on--Zygmund theory with no appeal to a
representation formula such as \rif{rappresenta}. A new ingredient comes from linearization methods used by Duzaar in his fundamental work on
harmonic mappings \cite{d87} and subsequently developed for
variational obstacle problems by Fuchs \cite{f90} and by Fuchs
and the third-named author \cite{fm00}. We refer to
Remark \ref{penalizza} for a closer comparison and more references and ancestors. The construction is particularly transparent in the variational case - see Proposition \ref{propvariazionale} - and for the range $1\leq \gamma <2$. To describe it at
the level of a priori estimates, suppose that $\mu$ is (locally) bounded 
and that $u\in W^{1,p}_{\loc}(\Omega)$ is a local minimizer (see \rif{defilocal} below)
of the functional
\eqn{uff}
$$
v\mapsto\int_{\Omega}[F(Dv)-\mu v]\dx,
$$
where $a\equiv \partial F$ satisfies \eqref{0} with $s>0$ and 
the Euler--Lagrange equation is \eqref{mainex}. As in \cite{min07,akm18}, the idea is to compare
$u$ with a solution for which stronger estimates are available.
In those papers the comparison functions were obtained by gluing together solutions to homogeneous problems on certain grids adapted to Besov scales. Here, instead, we use a more global, nonlinear method. We fix a ball $\mathcal B\Subset\Omega$ and, for each
level $\lambda>0$, construct a single comparison function on
the whole ball by setting
$$
v_\lambda\in\operatorname*{argmin}_{v\in u+W^{1,p}_0(\mathcal B)}
\left\{
\int_{\mathcal B}F(Dv)\dx
+\lambda\int_{\mathcal B}|v-u|\dx
\right\}.
$$
For large $\lambda$, the penalization forces $v_\lambda$ to agree
with $u$ on a large part of $\mathcal B$. More precisely, the complement of
the contact set $\{u = v_\lambda\}$ - here we use the classical terminology of obstacle problems - satisfies
\eqn{smalla}
$$
|\{u\ne v_\lambda\}\cap\mathcal B|
\le\frac1\lambda\int_{\{u\ne v_\lambda\}\cap\mathcal B}|\mu|\dx
\le\frac{\|\mu\|_{L^1(\mathcal B)}}{\lambda}.
$$
Since the additional penalization term is $\lambda$-Lipschitz, a variational argument involving the  $L^1$--$L^\infty$ duality gives
\eqn{solu}
$$
-\diver\,a(Dv_\lambda)=g_\lambda, \quad \mbox{in $\mathcal B$}, 
$$
where $|g_\lambda|\le\lambda$ almost everywhere. More precisely,
\eqn{takesplace0}
$$
g_\lambda(x)=
\begin{cases}
\mu(x) &\text{if }u(x)=v_\lambda(x),\\
\lambda\operatorname{sgn}(u(x)-v_\lambda(x))
&\text{if }u(x)\ne v_\lambda(x),
\end{cases}
\qquad\mbox{for a.e. }x\in\mathcal B.
$$
The value of $g_\lambda$ off the contact set follows from
minimality. On the contact set, locality of weak derivatives
first gives $Du=Dv_\lambda$ almost everywhere. Since both
fluxes belong locally to $W^{1,2}$ by standard regularity theory\footnote{Indeed, $u$ solves \eqref{mainex} with $s>0$ and $v_{\lambda}$ solves \eqref{solu}. In both cases the right-hand side is a locally bounded function and therefore regularity theory applies giving the existence of second derivatives, locally, for both $u$ and $v_{\lambda}$. See Section \ref{cici} for more details.}, it follows that 
\eqn{coinci}
$$
Da(Dv_\lambda)=Da(Du)
\qquad\mbox{a.e. on }\mathcal B\cap\{u=v_\lambda\}.
$$
Taking traces also explains the identity $g_\lambda=\mu$
on the contact set, as in obstacle problems \cite{fm00}.
We can now see how the comparison controls the level sets
of $Da(Du)$. By \eqref{coinci} and Chebyshev's inequality,
\eqn{interpola}
$$
\left|\left\{x\in\mathcal B/2:|Da(Du)|>\lambda\right\}\right|
\le
|\{u\ne v_\lambda\}\cap\mathcal B|
+\frac1{\lambda^2}\int_{\mathcal B/2}|Da(Dv_\lambda)|^2\dx.
$$
The two typical ingredients of classical Calder\'on--Zygmund theory
are now visible in \eqref{interpola} and in the general scheme of the proof. The bad set $\{u\ne v_\lambda\}$
is small by \eqref{smalla}. On the contact set $\{u=v_\lambda\}$,
we have $|\mu|\leq\lambda$ and $Da(Du)=Da(Dv_\lambda)$ almost
everywhere, by \eqref{takesplace0} and \eqref{coinci}. To control the second term
in \eqref{interpola}, we use the quadratic estimate of
Proposition~\ref{cmprop} together with the comparison estimates
from \cite{dm10,min07,np23}. This gives the central level-set
inequality
\eqn{decaro}
$$
|\{x\in B_{R}:|Da(Du)|>\tau\}|  \lesssim \frac{c(u,\mu,B_{2R})}{\tau^2}+
\frac{1}{\tau^{2}}
\int_{B_{2R}\cap\{|\mu|\le\tau\}}|\mu|^{2}\dx+
\frac{1}{\tau}
\int_{B_{2R}\cap\{|\mu|>\tau/2\}}|\mu|\dx,
$$
which relates the
level sets of $|Da(Du)|$ to those of $|\mu|$ and extends the
gradient estimate of \cite{min10} to derivatives of $a(Du)$. Integration over level sets then implies a priori estimates in rearrangement invariant function spaces, including Lorentz spaces; for this see Proposition \ref{gammaprop} in Section \ref{generale}. Once the relevant estimates are obtained for more regular solutions, they can be transported to the original solutions via approximations. When $\mu$ is merely a measure, this requires more care and approximation and regularity estimates must be carried out simultaneously. As Figure~\ref{fig:cz-plancherel} illustrates, the quadratic estimate \eqref{5} applied to $v_\lambda$ plays the same role in the nonlinear level-set argument as Plancherel's identity does in the classical proof. The figure shows the parallel between the nonlinear approach considered here and the classical linear one.

\begin{figure}[htbp]
\centering
\begin{tikzpicture}[x=\linewidth,y=1cm,>=stealth,
  every node/.style={font=\small,align=center,inner sep=0pt},
  rowname/.style={anchor=west,align=left}]
  \node at (.40,0) {\textbf{Calder\'on--Zygmund}};
  \node at (.82,0) {\textbf{Quadratic estimate}};
  \draw[black!55] (.001,-.29) -- (.999,-.29);

  \node[rowname] at (.01,-1.30)
    {\textbf{Laplacian}\\[3pt]$-\Delta u=\mu$};
  \node at (.40,-1.30)
    {Decompose $\mu$ at height $\lambda$\\[3pt]
     $|\mu|\le\lambda$ a.e. outside the bad cubes\\[3pt]
     Weak $L^1$ from the level sets of $|D^2u|$\\[3pt]
     Integrate in $\lambda$ for $1<\gamma<2$};
  \node at (.82,-1.30)
    {Plancherel's theorem or testing\\[4pt]
     $\|D^2u\|_2=\|\mu\|_2$ on $\mathbb R^n$};
 \draw[<->] (.600,-1.54) -- (.677,-1.54)
    node[midway,above=2pt,font=\scriptsize] {interpolation};
  \draw[black!35] (.001,-2.31) -- (.999,-2.31);

  \node[rowname] at (.01,-3.32)
    {\textbf{Nonlinear}\\[3pt]$-\operatorname{div}a(Du)=\mu$};
  \node at (.40,-3.32)
    {Split into $\{u=v_\lambda\}$ and $\{u\ne v_\lambda\}$\\[3pt]
     $|\mu|\le\lambda$ a.e. on $\{u=v_\lambda\}$\\[3pt]
     Weak $L^1$ from the level sets of $|Da(Du)|$\\[3pt]
     Integrate in $\lambda$ for $1<\gamma<2$};
  \node at (.82,-3.32)
    {Testing\\[3pt]
     $L^2_{\loc}$ bounds for $Da(Dv_{\lambda})$};
  \draw[<->] (.600,-3.56) -- (.677,-3.56)
    node[midway,above=2pt,font=\scriptsize] {integration};
  \draw[black!55] (.001,-4.33) -- (.999,-4.33);
\end{tikzpicture}
\caption{For $1<\gamma<2$, the upper arrow denotes interpolation
between the weak-$(1,1)$ and strong-$(2,2)$ bounds for
$\mu\mapsto D^2u$. The lower arrow denotes integration in $\lambda$
of the a priori level-set bound for $|Da(Du)|$, obtained using
the quadratic estimate for $Da(Dv_\lambda)$.}
\label{fig:cz-plancherel}
\end{figure}
The parallel with Plancherel's theorem suggests one further observation.
In the nonlinear argument leading to \rif{decaro}, the endpoint itself can be moved from $L^2$
to $L^{2+\sigma_0}$. Indeed, by Gehring's lemma the quadratic estimate
for $Da(Dv_\lambda)$ improves to an $L^{2+\sigma_0}$ estimate, as shown
in Corollary~\ref{t.higher}. It is in this sense that
Theorem~\ref{megliosola} plays the role of an improved Plancherel theorem.
With this stronger endpoint, the same level-set argument gives
Proposition~\ref{gammalevel} and reaches the full Lorentz range
$1<\gamma<2+\sigma_0$.

\vspace{3mm}

{\bf Acknowledgments and use of AI.} This work is supported by the European Research Council, through the ERC StG project NEW, nr.~101220121. The authors used LLMs to assist with language editing, presentation and optimization of the proofs. 

\section{Notation, inequalities, function spaces, lemmas}\label{notazioni}

In this paper we denote by $c$ a general positive constant such that $c\geq 1$, possibly varying from line to line. Relevant
dependencies on parameters will be emphasized using parentheses, for instance $c\equiv c(n,p)$ indicates that $c$ depends only on $n,p$.  By  $\texttt{x} \lesssim \texttt{y}$, with $\texttt{x},\texttt{y}$ being two non-negative real numbers, we mean that  $\texttt{x}\leq c\,  \texttt{y}$ holds for a constant $c$, i.e., a constant whose dependence will be clear from the context and, in most of the cases, at most depending on the ambient dimension $n$. In less frequent cases, the constant will depend on a fixed set of parameters that will be clear from the context.  When we wish to emphasize the dependence on, say, $\gamma$ and $\sigma$, we write $\texttt{x}\lesssim_{\gamma,\sigma}\texttt{y}$. The symbol $\mathds{1}_{A}$ will be used to denote the indicator function of a set $A$. 
We denote by 
$$ B_r(x_0):=\{ x \in \er^n \, : \,  |x- x_0|< r\} \quad\mbox{and}\quad Q_r(x_0):=x_0+(-r,r)^n$$ the open ball and cube  with center $x_0$ and ``radius'' $r>0$, respectively. When not important we shall omit denoting the center as follows: $B_r \equiv B_r(x_0),Q_r \equiv Q_r(x_0)$. This will happen, in particular, when several balls and cubes will appear without indication on the center; in such cases, unless differently specified, they will always be concentric. Moreover, with $B$ being a generic ball with radius $r$, by $\sigma B$ we mean the ball concentric to $B$ having radius $\sigma r$, $\sigma>0$. Unless otherwise stated, different balls in the same context will have the same center. The same will apply for cubes. With $\mathcal A \subset \er^{n}$ being a measurable subset with positive and finite measure, and with 
$g \colon \mathcal A \to \er^{k}$, $k\geq 1$, being an integrable map, we shall denote by  $$
   (g)_{\mathcal A} \equiv \dashint_{\mathcal A}  g \, dx  := \frac{1}{|\mathcal A|}\int_{\mathcal A}  g(x) \, d x
$$
its integral average; here $|\mathcal A|$ denotes the Lebesgue measure of $\mathcal A$.

\subsection{Auxiliary maps and analytic inequalities}
In the rest of the paper, since we are going to deal with several approximation procedures involving operators satisfying assumptions similar to the ones in \rif{0}, it is convenient to introduce this more general version
\eqn{0bis}
$$
\texttt{A}(s,L):=
\begin{cases}
\displaystyle
\ a\in C^0(\mathbb{R}^{n};\mathbb{R}^{n})\cap C_{\loc}^{1}(\mathbb{R}^{n}\setminus \{0\};\mathbb{R}^{n})\vspace{1.5mm}\\
\displaystyle
\ \snr{a(z)}+\snr{\partial a(z)} (|z|^2+s^{2})^{1/2}\le  L (|z|^2+s^{2})^{(p-1)/2}\vspace{1.5mm}\\
\displaystyle
\ \langle\partial a(z)\xi,\xi\rangle\ge  L^{-1} (|z|^2+s^{2})^{(p-2)/2}\snr{\xi}^{2}, 
\end{cases} \quad 0\leq  s, \ \   1 \leq    L,
$$ 
for every $z\in \er^n\setminus\{0\}, \xi\in \er^n$. The parameter $L$ will later be linked to $\Lambda$ appearing in \rif{0}. This is consistent with the fact that our estimates will be independent of $s$, but their constants may depend on $L$. In this section we assume that the vector field $a$ satisfies \rif{0bis}. Note that $\texttt{A}(s,\Lambda)$ coincides with \rif{0}. 

We introduce some auxiliary functions and vector fields and a set of related algebraic inequalities. Here and below, we denote, for $s\geq 0$
$$H_s(z):=|z|^2+s^{2}, \qquad
V_s(z):=H_s(z)^{\frac{p-2}{4}}z,\qquad z\in\mathbb R^n.
$$
The vector field  $V_s(\cdot)$ is a locally bi-Lipschitz bijection of $\er^n$ into itself when $s>0$ and the following algebraic property holds for $s\geq 0$:
\eqn{diff-V}
$$
|V_s(z_1)-V_s(z_2)|^2 \approx_{p} (|z_1|^2+|z_2|^2+s^{2})^{\frac{p-2}{2}}|z_1-z_2|^2\;,
$$
valid for every choice of $z_1, z_2 \in \er^n$ together with
\eqn{diff-a}
$$
|a(z_1)-a(z_2)| \approx_{n,p,L}  (|z_1|^2+|z_2|^2+s^{2})^{\frac{p-2}{2}}|z_1-z_2|.
$$
Moreover, we have 
\eqn{diff-a2}
$$
|V_s(z_1)-V_s(z_2)|^2 \lesssim_{n,p,L} \langle a(z_1)-a(z_2), z_1-z_2\rangle. 
$$
This together with \eqref{diff-V} yields 
\eqn{diff-a3}
$$
(|z_1|^2+|z_2|^2+s^{2})^{\frac{p-2}{2}}|z_1-z_2|^2 \lesssim_{n,p, L} \langle a(z_1)-a(z_2), z_1-z_2\rangle. 
$$
For the above property we refer for instance to \cite[Section 2.2]{dfm25} and related references. We moreover have\footnote{Here $\mathds{1}_{\{p<2\}}=1$ when $1<p<2$ and $\mathds{1}_{\{p<2\}}=0$ otherwise.}
\eqn{sopradue}
$$
\snr{z_{1}-z_{2}}^{p}\lesssim_p  \snr{V_{s}(z_{1})-V_{s}(z_{2})}^{2} +  \mathds{1}_{\{p<2\}}\snr{V_{s}(z_{1})-V_{s}(z_{2})}^p(\snr{z_1}+s)^{p(2-p)/2}.
$$
See \cite[(3.13)]{dfm23}. 
We next record two consequences of \eqref{0bis}. By \cite[Lemma 2.1, inequality (2.6)]{akm18}, we have
\eqn{sati9}
$$
H_s(z)^{\frac{p-1}{2}}
\le c(|z|^{p-1}+s^{p-1})
\le c(|a(z)|+s^{p-1}),
\qquad z\in\mathbb R^n,
$$
where $c\equiv c(n,p, L)$.
Moreover, ellipticity in \eqref{0bis} gives
\eqn{sati2}
$$
|\partial a(z)\xi|
\ge L^{-1}H_{s}(z)^{\frac{p-2}{2}}|\xi|,
\qquad z\in \er^n\setminus\{0\},\quad \xi\in\mathbb R^n.
$$
Indeed, assuming with no loss of generality that $\xi\ne0$, using \eqref{0bis} and 
Cauchy--Schwarz inequality we find
$$
 L^{-1}H_s(z)^{\frac{p-2}{2}}|\xi|^2
\le \langle\partial a(z)\xi,\xi\rangle
\le |\partial a(z)\xi|\,|\xi|.
$$
Dividing by $|\xi|$ proves \eqref{sati2};
the case $\xi=0$ is immediate. We also have
\eqn{sati4}
$$
|H_s(z)^{\frac{p-2}{2}}z-H_s(\xi)^{\frac{p-2}{2}}\xi|
\le L\max\{1,p-1\}|a(z)-a(\xi)|,
\qquad z,\xi\in\mathbb R^n.
$$
Indeed, for $z\ne\xi$, integrating and using \eqref{sati} and ellipticity in \eqref{0bis}, we obtain
$$
\begin{aligned}
&|H_s(z)^{\frac{p-2}{2}}z-H_s(\xi)^{\frac{p-2}{2}}\xi|\\
&\qquad\le\max\{1,p-1\}|z-\xi|
\int_0^1 H_s(\xi+t(z-\xi))^{\frac{p-2}{2}}\,{\rm d}t\\
&\qquad\le L\max\{1,p-1\}
\frac{\langle a(z)-a(\xi),z-\xi\rangle}{|z-\xi|}
\le L\max\{1,p-1\}|a(z)-a(\xi)|.
\end{aligned}
$$
\subsection{Lorentz spaces}\label{lorentz.s}

We recall the definition of Lorentz spaces in terms
of level sets. Let $E\subset\er^n$ be a measurable subset and
let $g$ be an $\er^k$-valued
measurable map defined on $E$.
For $0<\gamma<\infty$ and $0<q<\infty$, we set
\eqn{lorentz.def}
$$
\|g\|_{L(\gamma,q)(E;\er^k)}
:=
\left(
\gamma\int_0^\infty
\left[
\tau^\gamma
|\{x\in E:|g(x)|>\tau\}|
\right]^{q/\gamma}
\frac{{\rm d}\tau}{\tau}
\right)^{1/q},
$$
while, for $q=\infty$, we set $L(\gamma,q)=\mathcal M^\gamma$ as defined in \eqref{marci}-\eqref{marc}. 
The Lorentz space $L(\gamma,q)(E)\equiv L(\gamma,q)(E;\er^k)$ consists of
those functions for which the corresponding
quasinorm is finite. It follows that 
\eqn{lolo}
$$
L(\gamma,\gamma)(E)=L^\gamma(E),
\qquad
\|g\|_{L(\gamma,\gamma)(E)}
=\|g\|_{L^\gamma(E)}.
$$
For various properties and definitions concerning Lorentz spaces and their use in the present setting we refer to \cite[Section 4]{dfm23}. Here we report a simple result that we are going to use later. It is probably already present in the literature but, since we were not able to find a suitable reference for it, we include the simple proof for completeness.

\begin{lemma}\label{debolelo}
Let $E\subset\er^n$ be a measurable set of finite measure,
let $1<\gamma<\infty$ and $0<q\le\infty$, and suppose that
$
G_k\rightharpoonup G$
weakly in $L^1(E;\er^m)$.
Then 
\eqn{lorenzolower}
$$
\|G\|_{L(\gamma,q)(E)}
\le c(\gamma,q)
\liminf_{k\to\infty}\|G_k\|_{L(\gamma,q)(E)}.
$$
In particular, the same conclusion holds if
$G_k\rightharpoonup G$ weakly in $L^t(E;\er^m)$
for some $1<t<\infty$.
\end{lemma}

\begin{proof}
For $F\in L^1(E;\er^m)$, let $F^*$ denote the decreasing
rearrangement of $|F|$. Recall that, for every $r>0$,
$$
F^{**}(r):=\frac1r\int_0^r F^*(s)\,{\rm d}s
=\frac1r\sup_{\substack{A\subset E\\ |A|\le r}}
\int_A|F|\dx,
$$
where the supremum is taken over measurable subsets of $E$. For each measurable subset $A\subset E$, the functional
$F\mapsto\int_A|F|\dx$ is convex and continuous on
$L^1(E;\er^m)$, hence weakly lower semicontinuous.
Taking the supremum over $A$, we conclude that
$F\mapsto F^{**}(r)$ is weakly lower semicontinuous
for every fixed $r>0$. Therefore 
\eqn{lorentz.rearr.lower}
$$
G^{**}(r)\le\liminf_{k\to\infty}G_k^{**}(r)
\qquad\mbox{for every }r>0.
$$
Suppose first that $0<q<\infty$. By the classical rearrangement
identity in \cite[Section 4, p.~1128]{dfm23}, we have
$$
\|G\|_{L(\gamma,q)(E)}^q
=\int_0^\infty
\bigl(r^{1/\gamma}G^*(r)\bigr)^q\frac{{\rm d}r}{r}.
$$
Using $G^*\le G^{**}$, \eqref{lorentz.rearr.lower} and Fatou's
lemma, and then applying \cite[Section 4, (4.6)]{dfm23}, we find
$$
\begin{aligned}
\|G\|_{L(\gamma,q)(E)}^q
\le\int_0^\infty
\bigl(r^{1/\gamma}G^{**}(r)\bigr)^q\frac{{\rm d}r}{r} &\le\liminf_{k\to\infty}
\int_0^\infty
\bigl(r^{1/\gamma}G_k^{**}(r)\bigr)^q\frac{{\rm d}r}{r}\\
&\le c(\gamma,q)^q
\liminf_{k\to\infty}\|G_k\|_{L(\gamma,q)(E)}^q,
\end{aligned}
$$
which implies \eqref{lorenzolower}. We next consider $q=\infty$. By \eqref{marc},
$$
\|F\|_{L(\gamma,\infty)(E)}
=\sup_{s>0}s^{1/\gamma}F^*(s).
$$
In particular, integrating
$F^*(s)\le s^{-1/\gamma}\|F\|_{L(\gamma,\infty)(E)}$
over $(0,r)$ gives
$$
r^{1/\gamma}F^{**}(r)
\le\frac{\gamma}{\gamma-1}\|F\|_{L(\gamma,\infty)(E)}.
$$
Applying this inequality to $G_k$ and using
\eqref{lorentz.rearr.lower}, we obtain, for every $r>0$,
$$
r^{1/\gamma}G^*(r)
\le\liminf_{k\to\infty}r^{1/\gamma}G_k^{**}(r)
\le\frac{\gamma}{\gamma-1}
\liminf_{k\to\infty}\|G_k\|_{L(\gamma,\infty)(E)}.
$$
Taking the supremum over $r>0$ proves \eqref{lorenzolower}
also for $q=\infty$. 
\end{proof}
\subsection{Two lemmas}
The first lemma is \cite[Lemma 1.1]{gg82}. 
\begin{lemma}\label{iterlem}
Let $h\colon [\varrho_1, \varrho_2]\to [0, \infty)$ be a bounded function, and let $\tx{a},\tx{b},q$ be non-negative numbers. Assume that the inequality 
$$
h(\tau_1)\le  \frac{h(\tau_2)}{2}+\frac{\tx{a}}{(\tau_2-\tau_1)^{q}}+\tx{b}
$$
holds whenever $\varrho_1\le \tau_1< \tau_2\leq \varrho_2$. Then 
$$
h(\varrho_1)\lesssim_q \frac{\tx{a}}{(\varrho_2-\varrho_1)^{q}}+ \tx{b}
$$ holds too. 
\end{lemma}
The following lemma follows from the argument giving (6.65) from
(6.63) in \cite[Remark~6.12, pp.~205--206]{giu03}. See also
\cite[Lemma~3.3]{dks12} for the corresponding statement on balls.

\begin{lemma}\label{giustino}
Let $1<t<\infty$, $0<\delta<1$ and $A\ge1$. Let $f,g$ be
nonnegative functions on $Q_{4R}$, with
$f\in L^t_{\loc}(Q_{4R})\cap L^\delta(Q_{4R})$ and
$g\in L^1(Q_{4R})$. Assume that
$$
\left(\dashint_{Q_r}f^t\dx\right)^{1/t}
\le A\dashint_{Q_{2r}}f\dx
   +A\left(\dashint_{Q_{2r}}g\dx\right)^{1/t}
$$
for every cube $Q_r=Q_r(y)$ such that $Q_{2r}(y)\Subset Q_{4R}$. Then
$$
\left(\dashint_{Q_{2R}}f^t\dx\right)^{1/t}
\le c\left(\dashint_{Q_{4R}}f^\delta\dx\right)^{1/\delta}
   +c\left(\dashint_{Q_{4R}}g\dx\right)^{1/t},
$$
where $c\equiv c(n,t,\delta,A)$. The same result holds upon replacing cubes with balls. 
\end{lemma}

\section{Higher differentiability results}\label{cici}
In this section we develop an extension of 
\cite[Theorem 2.1]{cm18} for vector fields satisfying
\eqref{0bis}. We also extend the results of \cite[Section 4]{akm18} to the non-homogeneous case, using also some arguments from \cite{min07}.  
\begin{lemma}\label{l.0}
Let $A,K\in\mathbb R^{n\times n}$, with $K$ symmetric
and positive semidefinite. Set
$$
A_{\mathrm{s}}:=\frac{A+A^T}{2},
$$
and denote by $\lambda_{\min}$ and $\lambda_{\max}$
the smallest and largest eigenvalues of $A_{\mathrm{s}}$,
respectively. Then
$$
\lambda_{\min}\operatorname{trace}(K)
\le \operatorname{trace}(AK)
= \operatorname{trace}(KA)
\le \lambda_{\max}\operatorname{trace}(K).
$$
\end{lemma}
\begin{proof}
Since $K$ is symmetric, $\operatorname{trace}(AK)=\operatorname{trace}(KA)=\operatorname{trace}(A_{\mathrm{s}}K)$.
The inequalities follow by applying \cite[Lemma 4.3]{akm18} to $A_{\mathrm{s}}$ and $K$.
\end{proof}
For the a priori estimates below, we consider weak solutions
$u\in W^{1,p}_{\loc}(\Omega)$ to \eqref{mainex}, under
assumptions
\rif{0bis} and \eqn{1.2}
$$
s>0,\qquad
a\in C^1(\mathbb R^n;\mathbb R^n),\qquad
\mu\in L^\infty_{\loc}(\Omega).
$$
Conditions \rif{0bis} and \rif{1.2} guarantee that \rif{mainex} is nondegenerate; they also ensure the boundedness and the uniform ellipticity of $\partial a$
on bounded subsets of $\mathbb R^n$. For the rest of this section the constants generically denoted by $c$ will be such that $c\geq1$ and, when a dependence on $L$ will occur, it will be such that $c$ is a non-decreasing function of $L$. Classical local regularity theory for scalar quasilinear
elliptic equations yields
$
u\in C^{1,\alpha}_{\loc}(\Omega)
$
for some $\alpha\equiv\alpha(n,p,L)\in(0,1)$. In particular, $Du$ is locally bounded. A standard difference-quotient argument therefore gives
\eqn{man2}
$$
u\in W^{2,2}_{\loc}(\Omega)
\cap W^{1,\infty}_{\loc}(\Omega), \qquad a(Du)\in W^{1,2}_{\loc}(\Omega;\mathbb R^n),
$$
so that $u$ is also a so-called strong solution, i.e., 
equation \eqref{mainex} holds almost everywhere. For the relevant regularity theory entailing \eqref{man2} we refer to \cite{dfm25, man86, man88}.

\begin{proposition}\label{cmprop}
Let $p>1$, and let $u$ be a solution to \eqref{mainex}
under assumptions \eqref{0bis} and \rif{1.2}. 
For every choice of $\delta>0$ and $a_{0}\in\mathbb R^n$, estimate
\eqn{5}
$$
\dashint_{B_R} |Da(Du)|^2\dx
\le 
\frac{c}{R^2}
\left(\dashint_{B_{2R}}|a(Du)-a_{0}|^{\delta}\dx
\right)^{2/\delta}+c\dashint_{B_{2R}}\mu^2\dx
$$
holds with $c\equiv c(n,p, L,\delta)$ whenever $B_R\Subset B_{2R}\subset \Omega$ are concentric balls. 
\end{proposition}

\begin{proof}
By Remark \ref{sferetta} it suffices to prove the estimate assuming that 
$B_{2R}\Subset\Omega$. Write $B=B_R$ and keep $a_{0}$ fixed throughout the argument. In the rest of the proof $c\geq 1$ will usually denote a constant depending only on $n,p, L$, but otherwise independent of the other objects in question, and, in particular, of $s$ and the vector field $a$ and the vector $a_{0}$. 
For $i,j\in\{1,\ldots,n\}$ and $z\in\mathbb R^n$, define the linearizing matrix
\eqn{sati0}
$$
B_{ij}(z)
:=H_{s}(z)^{\frac{p-2}{2}}
\left(
\delta_{ij}+(p-2)\frac{z_{i} z_j}{ H_{s}(z)}
\right),
$$
which is symmetric and satisfies
\eqn{sati}
$$
\min\{1,p-1\}H_{s}(z)^{\frac{p-2}{2}}\mathds{I}
\le B(z)\le
\max\{1,p-1\}H_{s}(z)^{\frac{p-2}{2}}\mathds{I}
$$
in the sense of matrices. 
Applying \eqref{sati2} with $z=Du$ to each row of $D^2u$,
and using the chain rule\footnote{Gradients are regarded as row vectors. The action of a matrix
on a vector is understood as contraction of indices:
$$
(A\xi)_i:=\sum_{j=1}^n A_{ij}\xi_j,
\qquad i\in\{1,\ldots,n\}.
$$}, we obtain
$$
\begin{aligned}
H_s(Du)^{p-2}|D^2u|^2
&=H_s(Du)^{p-2}
\sum_{k=1}^n |D(D_k u)|^2\\
&\le  L^2
\sum_{k=1}^n
|\partial a(Du)D(D_k u)|^2 = L^2
\sum_{k=1}^n |D_ka(Du)|^2
= L^2|Da(Du)|^2.
\end{aligned}
$$
Therefore we have 
\eqn{sati3}
$$
\begin{aligned}
|D(H_{s}(Du)^{\frac{p-2}{2}}Du)|
&\stackrel{\eqref{sati0}}{=}|B(Du)D^2u| \\ &\stackrel{\eqref{sati}}{\le}\max\{1,p-1\}H_{s}(Du)^{\frac{p-2}{2}}|D^2u|\\
&\stackrel{\eqref{sati2}}{\leq} L\max\{1,p-1\}|Da(Du)|.
\end{aligned}
$$
Fix $a_{0}\in\mathbb R^n$. Since $a$ is continuous, strictly monotone and coercive, it maps $\mathbb R^n$ onto $\mathbb R^n$ -- for this refer to \eqref{diff-a}-\eqref{diff-a2}. We can therefore choose $\xi\in\mathbb R^n$ such that $a(\xi)=a_{0}$. Differentiating \eqref{mainex} in the sense of distributions with respect to the $x_{k}$-variable, $k\in \{1, \ldots, n\}$, gives
\eqn{0.1}
$$
\sum_{i,j=1}^n
\int_\Omega
\partial_{z_j}a^i(Du)\,D_{jk}u\,D_i\varphi\dx
=-\int_\Omega\mu D_{k}\varphi\dx,
$$
for every $\varphi\in C^{\infty}_{0}(\Omega)$.
Fix $0\leq\eta\in C^{\infty}_{0}(2B)$.
By density, we may test \eqref{0.1} with
$$\varphi=\eta^2\big(H_{s}(Du)^{\frac{p-2}{2}}D_{k} u-H_{s}(\xi)^{\frac{p-2}{2}}\xi_k\big).$$
Summing over $k\in \{1, \ldots, n\}$, we obtain
$$
\begin{aligned}
0={}&
\sum_{i,j,k=1}^n
\int_{2B}
\eta^2\partial_{z_j}a^i(Du)\,
D_{jk}u\,D_i(H_{s}(Du)^{\frac{p-2}{2}}D_{k} u)\dx\\
&+2\sum_{i,j,k=1}^n
\int_{2B}
\eta
\partial_{z_j}a^i(Du)\,
D_{jk}u\,D_i\eta\,(H_{s}(Du)^{\frac{p-2}{2}}D_{k} u-H_{s}(\xi)^{\frac{p-2}{2}}\xi_k)\dx \\ &+\int_{2B}
\mu\,\diver(\eta^2(H_{s}(Du)^{\frac{p-2}{2}}Du-H_{s}(\xi)^{\frac{p-2}{2}}\xi))\dx
=:(\mathrm I)+(\mathrm{II})+(\mathrm{III}).
\end{aligned}
$$
In order to estimate $(\mathrm I)$, observe that
$$
D_i(H_{s}(Du)^{\frac{p-2}{2}}D_{k} u)
=\sum_{m=1}^n B_{km}(Du)D_{mi}u.
$$
Note that by the definition of matrix multiplication,
$$
\bigl[\partial a(Du)D^2uB(Du)D^2u\bigr]_{ii}
=
\sum_{j,k,m=1}^n
\partial_{z_j}a^i(Du)\,
D_{jk}u\,B_{km}(Du)\,D_{mi}u.
$$
Using the preceding two identities, we obtain
$$
\begin{aligned}
(\mathrm I)
&=\int_{2B}\eta^2
\sum_{i=1}^n
\bigl[\partial a(Du)D^2uB(Du)D^2u\bigr]_{ii}\dx\\
&=\int_{2B}\eta^2
\operatorname{trace}
(\partial a(Du)D^2uB(Du)D^2u)\dx.
\end{aligned}
$$
Note that no symmetry of $\partial a(Du)$ is needed
for this identity.
The matrix $D^2uB(Du)D^2u$ is symmetric and positive
semidefinite\footnote{Indeed, since both $D^2u$ and $B(Du)$
are symmetric,
$$
(D^2uB(Du)D^2u )^T
=(D^2u)^TB(Du)^T(D^2u)^T
=D^2uB(Du)D^2u.
$$
Moreover, for every $\xi\in\mathbb R^n$, the symmetry
of $D^2u$ and \eqref{sati} give
$$
\begin{aligned}
\langle D^2uB(Du)D^2u\,\xi,\xi \rangle
&= \langle B(Du)D^2u\,\xi,D^2u\,\xi\rangle\ge\min\{1,p-1\}H_s(Du)^{\frac{p-2}{2}}
|D^2u\,\xi|^2.
\end{aligned}
$$
Note that no positivity assumption on the Hessian $D^2u$ is required here.}, while \eqref{0bis} gives
$$
\frac{\partial a(Du)+\partial a(Du)^T}{2}
\ge L^{-1}H_{s}(Du)^{\frac{p-2}{2}}\mathds{I}.
$$
Applying Lemma \ref{l.0}, we therefore obtain
$$
(\mathrm I)
\ge\frac1 L
\int_{2B}\eta^2H_{s}(Du)^{\frac{p-2}{2}}
\operatorname{trace}(D^2uB(Du)D^2u)\dx.
$$
Moreover, using the symmetry of $D^2u$ and the lower
bound in \eqref{sati}, we obtain
$$
\begin{aligned}
\operatorname{trace}(D^2uB(Du)D^2u)
&=\sum_{i,k,m=1}^n
D_{ik}u\,B_{km}(Du)\,D_{mi}u\\
&=\sum_{i=1}^n
\left\langle B(Du)D(D_i u),D(D_i u)\right\rangle\\
&\ge
\min\{1,p-1\}H_s(Du)^{\frac{p-2}{2}}
\sum_{i=1}^n|D(D_i u)|^2\\
&=
\min\{1,p-1\}H_s(Du)^{\frac{p-2}{2}}|D^2u|^2.
\end{aligned}
$$
Finally, the chain rule and the upper bound for
$|\partial a|$ in \eqref{0bis}$_2$ imply
$$
\begin{aligned}
|Da(Du)|^2
&=\sum_{i=1}^n|D_i(a(Du))|^2=\sum_{i=1}^n
\left|\partial a(Du)D(D_i u)\right|^2\\
&\le|\partial a(Du)|^2
\sum_{i=1}^n|D(D_i u)|^2\le L^2H_s(Du)^{p-2}|D^2u|^2.
\end{aligned}
$$
Combining the content of the last three displays we obtain 
\eqn{sati6}
$$
\begin{aligned}
(\mathrm I)
&\ge\frac{\min\{1,p-1\}}{ L}
\int_{2B}\eta^2H_s(Du)^{p-2}|D^2u|^2\dx\\
&\ge\frac{\min\{1,p-1\}}{ L^3}
\int_{2B}\eta^2|Da(Du)|^2\dx.
\end{aligned}
$$
For the second term, noting that 
$$
\sum_{j=1}^n\partial_{z_j}a^i(Du)D_{jk}u
=D_k(a^i(Du)),
$$
and using \eqref{sati4}, $a(\xi)=a_{0}$, and the Cauchy--Schwarz and Young
inequalities, we obtain
\eqn{sati7}
$$
\begin{aligned}
|(\mathrm{II})|
&\le
c\int_{2B}
\eta\,|Da(Du)|\,|a(Du)-a_{0}||D\eta|\dx\\
&\le
\frac{\min\{1,p-1\}}{4 L^3}
\int_{2B}\eta^2|Da(Du)|^2\dx+c\int_{2B}|D\eta|^2 |a(Du)-a_{0}|^2\dx.
\end{aligned}
$$
For the third term, expanding the divergence, we obtain
$$
(\mathrm{III})
=2\int_{2B}\eta\mu
\langle H_s(Du)^{\frac{p-2}{2}}Du-H_s(\xi)^{\frac{p-2}{2}}\xi,D\eta\rangle\dx +\int_{2B}\mu\eta^2
\diver(H_s(Du)^{\frac{p-2}{2}}Du)\dx.
$$
Using \eqref{sati4} and \eqref{sati3}, $a(\xi)=a_{0}$, and the elementary inequality $|\operatorname{trace}M|\le\sqrt n\,|M|$ we obtain
$$
\begin{aligned}
|(\mathrm{III})|
&\le c\int_{2B}\eta\,|\mu|\,
|a(Du)-a_{0}||D\eta|\dx\\
&\quad+\sqrt n\, L\max\{1,p-1\}
\int_{2B}|\mu|\eta^2|Da(Du)|\dx
\end{aligned}
$$
and
finally applying Young's inequality we come to 
$$
\begin{aligned}
|(\mathrm{III})|
&\le
\frac{\min\{1,p-1\}}{4 L^3}
\int_{2B}\eta^2|Da(Du)|^2\dx\\
&\quad 
+c\int_{2B} |a(Du)-a_{0}|^2|D\eta|^2\dx+c\int_{2B}\eta^2\mu^2\dx.
\end{aligned}
$$
Combining this last estimate with those in \eqref{sati6} and \eqref{sati7}, and reabsorbing the terms featuring $Da(Du)$, we obtain the following Caccioppoli type inequality:
\eqn{0.3}
$$
\int_{2B}\eta^2|Da(Du)|^2\dx
\le c\int_{2B}
|a(Du)-a_{0}|^2|D\eta|^2\dx+c\int_{2B}\eta^2\mu^2\dx
$$
for every $0\leq \eta\in C^{\infty}_{0}(2B)$,
with $c\equiv c(n,p, L)$ independent of $a_{0}$ and $s$. We now lower the exponent on the right-hand side of \eqref{0.3} by adapting the argument also used in the present setting in \cite[Lemma 3.1]{min07}. The case $\delta\ge2$ trivially follows by \eqref{0.3} and H\"older's inequality, via a standard choice of the cut-off function $\eta$. Assume henceforth that $0<\delta<2$, and set
$$
\chi:=
\begin{cases}
\dfrac{n}{n-2}&\mbox{if} \ \  n>2\\[7pt]
2&\mbox{if} \ \ n=2,
\end{cases}
\qquad \qquad 
\alpha:=\frac{\chi(2-\delta)}{2\chi-\delta}.
$$
Then $0<\alpha<1$ and
\eqn{rere}
$$
\frac12=\frac{\alpha}{2\chi}
+\frac{1-\alpha}{\delta}.
$$
For $R\le r<t\le2R$, choose
$\eta\in C^\infty_0(B_t)$ such that
$\eta=1$ on $B_r$, $0\le\eta\le1$, and
$|D\eta|\le c/(t-r)$.
Using \eqref{0.3}  we obtain
$$
\int_{B_t}
|D[\eta|a(Du)-a_{0}|]|^2\dx
\le  \frac c{(t-r)^2}
\int_{B_t}|a(Du)-a_{0}|^2\dx +
c\int_{B_{2R}}\mu^2\dx.
$$
Applying Sobolev's inequality to
$\eta|a(Du)-a_{0}|\in W^{1,2}_0(B_t)$,
we find
$$
\left(\dashint_{B_r}|a(Du)-a_{0}|^{2\chi}\dx\right)^{\frac1{2\chi}} \le
\frac{cR}{t-r}
\left(\dashint_{B_t}|a(Du)-a_{0}|^2\dx
\right)^{\frac12}+cR\left(\dashint_{B_{2R}}\mu^2\dx\right)^{\frac12}.
$$
On the other hand, recalling \eqref{rere}, H\"older's inequality yields
$$
\left(
\dashint_{B_t}
|a(Du)-a_{0}|^2\dx
\right)^{\frac12}\le
\left(
\dashint_{B_t}
|a(Du)-a_{0}|^{2\chi}\dx
\right)^{\frac{\alpha}{2\chi}}
\left(
\dashint_{B_t}
|a(Du)-a_{0}|^\delta\dx
\right)^{\frac{1-\alpha}{\delta}}.
$$
Combining the inequalities in the last two displays, using
$|B_t|\ge2^{-n}|B_{2R}|$, and applying Young's
inequality, we obtain
$$
\begin{aligned}
&
\left(\dashint_{B_r}|a(Du)-a_{0}|^{2\chi}\dx\right)^{\frac1{2\chi}}\le
\frac12
\left(\dashint_{B_t}|a(Du)-a_{0}|^{2\chi}\dx\right)^{\frac1{2\chi}}\\
&\qquad\qquad \qquad\qquad+
c\left(\frac R{t-r}\right)^{\frac1{1-\alpha}}
\left(
\dashint_{B_{2R}}
|a(Du)-a_{0}|^\delta\dx
\right)^{\frac1\delta}+
cR\left(
\dashint_{B_{2R}}\mu^2\dx
\right)^{\frac12}.
\end{aligned}
$$
Here and below, $c\equiv c(n,p, L,\delta)$
is independent of $a_{0}$ and $s$. By \eqref{man2} all the quantities appearing in the above display 
are finite for $r\in[3R/2,7R/4]$.
By \eqref{man2}, the function
$$
h(t):=\left(\dashint_{B_t}|a(Du)-a_0|^{2\chi}\dx\right)^{1/(2\chi)}
$$
is bounded on $[3R/2,7R/4]$. Applying Lemma~\ref{iterlem}
on this interval 
we come up with  
$$
\left(
\dashint_{B_{3R/2}}
|a(Du)-a_{0}|^{2\chi}\dx
\right)^{\frac1{2\chi}} \le
c\left(
\dashint_{B_{2R}}|a(Du)-a_{0}|^\delta\dx\right)^{\frac1\delta}+cR\left(\dashint_{B_{2R}}\mu^2\dx\right)^{\frac12}.
$$
Therefore, by H\"older's inequality,
\eqn{sati10}
$$
\begin{aligned}
\dashint_{B_{3R/2}}
|a(Du)-a_{0}|^2\dx
&\le
c\left(
\dashint_{B_{2R}}
|a(Du)-a_{0}|^\delta\dx
\right)^{\frac2\delta} +
cR^2\dashint_{B_{2R}}\mu^2\dx.
\end{aligned}
$$
Finally, apply \eqref{0.3} with a cutoff equal to
one on $B_R$, supported in $B_{3R/2}$, and with
gradient bounded by $c/R$.
Using \eqref{sati10}, we obtain
$$
\begin{aligned}
\int_{B_R}|Da(Du)|^2\dx
&\le
\frac c{R^2}
\int_{B_{3R/2}}|a(Du)-a_{0}|^2\dx+c\int_{B_{2R}}\mu^2\dx\\
&\le cR^{n-2}
\left(\dashint_{B_{2R}} |a(Du)-a_{0}|^\delta\dx\right)^{\frac2\delta}+
c\int_{B_{2R}}\mu^2\dx,
\end{aligned}
$$
from which \eqref{5} follows. 
\end{proof}
The following corollary is a consequence of Proposition \ref{cmprop},
of the Sobolev--Poincar\'e inequality, and of Gehring's lemma; see \cite[Chapter V, Proposition 1.1]{gia83}.
For the classical higher integrability argument, we also
refer to \cite[Theorem 4.1]{gg82} and
\cite[Section 6.5.2]{gm12}.
\begin{corollary}\label{t.higher}
Let $p>1$, and let $u$ be a weak solution to \eqref{mainex}
under assumptions \eqref{0bis} and \eqref{1.2}. 
There exists 
\eqn{launo}
$$\sigma_1\equiv\sigma_1(n,p, L)>0,$$
which is a non-increasing function of $L$, such that
$
a(Du)\in W^{1,2+\sigma_1}_{\loc}(\Omega;\mathbb R^n).
$
Moreover, for every choice of $\gamma \in [2, 2+\sigma_1]$, $\delta>0$ and 
$a_{0}\in\mathbb R^n$, we have
that \eqref{solalta}
holds 
for  $c\equiv c(n,p,L,\gamma,\delta)$ whenever $B_R\Subset B_{2R}\subset \Omega$ are concentric balls. \end{corollary}
\begin{proof} The proof is rather standard. 
By \eqref{man2}, we already know that
$a(Du)\in W^{1,2}_{\loc}(\Omega;\mathbb R^n)$.
Fix a ball $B_{2r}\Subset\Omega$.
Applying Proposition \ref{cmprop} with $\delta=2$ and
$
a_0=(a(Du))_{B_{2r}}
$
we obtain
$$
\begin{aligned}
\dashint_{B_r}|Da(Du)|^2\dx
&\le
\frac{c}{r^2}
\dashint_{B_{2r}}
\left|
a(Du)-(a(Du))_{B_{2r}}
\right|^2\dx+
c\dashint_{B_{2r}}|\mu|^2\dx,
\end{aligned}
$$
where $c\equiv c(n,p,L)$ is independent of $s$. Set
$
\vartheta:=2n/(n+1)\in(1,2).
$
Its Sobolev conjugate is $2n/(n-1)>2$.
Using Sobolev--Poincar\'e inequality in the preceding estimate yields
the reverse H\"older inequality
$$
\dashint_{B_r}|Da(Du)|^2\dx
\le
c\left(
\dashint_{B_{2r}}|Da(Du)|^\vartheta\dx
\right)^{2/\vartheta}
+c\dashint_{B_{2r}}|\mu|^2\dx.
$$
This holds for every ball $B_{2r}\Subset\Omega$,
with a constant depending only on $n,p,L$.
A standard application of the nonhomogeneous
Gehring lemma gives, after decreasing $\sigma_1$
if necessary, for every
$2\le\gamma\le2+\sigma_1$ and $B_{2r}\Subset\Omega$,
$$
\left(
\dashint_{B_r}|Da(Du)|^\gamma\dx
\right)^{1/\gamma} \le
c\left(
\dashint_{B_{2r}}|Da(Du)|^2\dx
\right)^{1/2} +
c\left(
\dashint_{B_{2r}}|\mu|^\gamma\dx
\right)^{1/\gamma},
$$
where $c\equiv c(n,p, L,\gamma)$.
Combining this estimate with \eqref{5}, applied on a
finite covering by smaller balls, and using
H\"older's inequality for the data term yields
\eqref{solalta}. Here recall Remark \ref{sferetta}. 
\end{proof}

\section{A comparison estimate, in two different cases}
In this section we present a first version of a comparison estimate between original solutions to \eqref{mainex} and solutions to suitable non-homogeneous equations. We first present a version that holds in the variational case, i.e., when $a$ comes from a potential, $a(\cdot)\equiv \partial F(\cdot)$ for a suitably convex integrand $F(\cdot)$, so that the one in \eqref{mainex} is the Euler-Lagrange equation of the functional
\eqref{uff}. 
Subsequently, we shall present an extension of the proof which is valid for any equation of the type \eqref{mainex}, not necessarily being the Euler-Lagrange equation of a functional as in \eqref{uff}. We report both the proofs to make the underlying principle very transparent, as in the variational case  the whole technique is based on a simple penalization method involving the functional \eqref{pertF} below. The integrand $F\colon \er^n \to \er$ we consider satisfies 
\eqn{0F}
$$
\begin{cases}
\displaystyle
\ F\in C^1(\mathbb{R}^{n})\cap C_{\loc}^{2}(\mathbb{R}^{n}\setminus \{0\})\vspace{1.5mm}\\
\displaystyle
\  L^{-1}(|z|^2+s^{2})^{p/2} \leq 
F(z)
\leq  L (|z|^2+s^{2})^{p/2} \vspace{1.5mm}\\
\displaystyle
\ \snr{\partial^2 F(z)}\le  L (|z|^2+s^{2})^{(p-2)/2}\vspace{1.5mm}\\
\displaystyle
\ \langle\partial^2 F(z)\xi,\xi\rangle\ge  L^{-1} (|z|^2+s^{2})^{(p-2)/2}\snr{\xi}^{2}, 
\end{cases} \qquad 1<p, 
\ \ 0\leq s, \ \   1 \leq  L
$$ 
for every $z\in \er^n\setminus\{0\}, \xi\in \er^n$. 
We note that a classical convexity argument \cite{mar85} and the assumptions in \eqref{0F} also imply
$$
\snr{\partial F(z)}\lesssim_{p}   L (|z|^2+s^{2})^{(p-1)/2}\,.
$$ In this setting we recall that a local minimizer of the functional \eqref{uff}, with $\mu \in L^{\infty}_{\loc}(\Omega)$, is a function $u \in W^{1,p}_{\loc}(\Omega)$ such that 
\eqn{defilocal}
$$
\int_{\mathcal B}[F(Du)-\mu u]\dx \leq \int_{\mathcal B}[F(Dv)-\mu v]\dx
$$
whenever $v \in u+W^{1,p}_0(\mathcal B)$ and $\mathcal B\Subset \Omega$ is a ball. It follows that $u$ weakly solves $-\diver \, \partial F(Du)=\mu$, that is 
\eqn{1.1}
$$
\int_{\mathcal B}\langle\partial F(Du),D\varphi\rangle\dx = \int_{\mathcal B} \mu \varphi \dx
$$
holds whenever $\varphi \in W^{1,p}_0(\mathcal B)$. 
\begin{proposition}\label{propvariazionale}
Let $F$ satisfy \eqref{0F} with $p>1$ and $s>0$.
Let $B\Subset 2B\subset\er^n$ be concentric balls, and let
$u\in W^{1,p}(2B)$ be a weak solution to \eqref{mainex} in $2B$,
with $a=\partial F$ and $\mu\in L^\infty(2B)$. For any $\lambda>0$ there exists $g_\lambda\in L^\infty(2B)$ with
\eqn{0.20}
$$
\begin{cases}
\, \nr{g_\lambda}_{L^1(2B)}\le\nr{\mu}_{L^1(2B)}\\[4pt]
\,   \nr{g_\lambda}_{L^2(2B)}^2\le\lambda\nr{\mu}_{L^1(2B)}\\[4pt]
\,  \nr{g_\lambda}_{L^\infty(2B)}\le\lambda,
\end{cases}
$$
such that the unique minimizer $v_\lambda$ of the functional
\eqn{pertF}
$$
v\mapsto\int_{2B}F(Dv)\dx+\lambda\int_{2B}\snr{v-u}\dx
$$
over $u+W^{1,p}_0(2B)$ weakly solves
\eqn{0.14f}
$$
-\diver\, \partial F(Dv_\lambda)=g_\lambda\qquad \mbox{in} \ \ 2B,
$$
and satisfies the comparison estimate
\eqn{piccolina}
$$
\lambda\snr{2B\cap\{u\not =v_\lambda\}}\le\int_{2B}\snr{\mu}\dx.
$$
Moreover, we have 
\eqn{takesplace}
$$
g_\lambda(x)=
\begin{cases}
\mu(x)
&\text{if }u(x)=v_\lambda(x)\\
\lambda\operatorname{sgn}(u(x)-v_\lambda(x))
&\text{if }u(x)\ne v_\lambda(x)
\end{cases}
\qquad\text{for a.e. }x\in2B
$$
and
\eqn{0.17ff}
$$
\begin{array}{@{}l@{}}
\partial F(Du), \partial F(Dv_\lambda) \in W^{1,2}_{\loc}(2B;\er^n)
\\[4pt]
D\partial F(Du)=D\partial F(Dv_\lambda)
\quad \text{a.e. on } 2B\cap\{u=v_\lambda\}.
\end{array}
$$
\end{proposition}

\begin{proof}

Consider the functional
$$
\mathcal J_\lambda(v):=\int_{2B}F(Dv)\dx+\lambda\int_{2B}\snr{v-u}\dx,\qquad \quad v\in u+W^{1,p}_0(2B).
$$
By \eqref{0F} and Poincaré's inequality, $\mathcal J_\lambda$ is coercive in the Dirichlet class. It is also weakly lower semicontinuous and strictly convex. Therefore, Direct Methods of the Calculus of Variations yield a unique minimizer $v_\lambda\in u+W^{1,p}_0(2B)$. Comparing $v_\lambda$ with $u$, we obtain
$$
\int_{2B}F(Dv_\lambda)\dx+\lambda\int_{2B}\snr{v_\lambda-u}\dx\le\int_{2B}F(Du)\dx.
$$
In particular, using this last inequality with \eqref{0F} gives
$$
\int_{2B}H_s(Dv_\lambda)^{p/2}\dx\le L^2\int_{2B}H_s(Du)^{p/2}\dx.
$$
Using minimality with $v_\lambda\pm t\varphi$, for
$\varphi\in W^{1,p}_0(2B)$ and $t>0$, dividing by $t$
and letting $t\to0$, we obtain  the Euler-Lagrange inequality
$$
\left|\int_{2B}\langle\partial F(Dv_\lambda),D\varphi\rangle\dx\right|\le\lambda\nr{\varphi}_{L^1(2B)}. 
$$
Thus the linear functional
$$
\varphi\mapsto\int_{2B}\langle\partial F(Dv_\lambda),D\varphi\rangle\dx
$$
extends continuously to $L^1(2B)$ and, by $L^1-L^\infty$ duality, there exists $g_\lambda\in L^\infty(2B)$ such that
\eqn{0.11f}
$$
\int_{2B}\langle\partial F(Dv_\lambda),D\varphi\rangle\dx=\int_{2B}g_\lambda\varphi\dx,\qquad \quad \varphi\in W^{1,p}_0(2B),
$$
and
$
\nr{g_\lambda}_{L^\infty(2B)}\le\lambda, 
$
that is, \eqref{0.20}$_3$. This also proves \eqref{0.14f}. We next identify $g_\lambda$ outside the contact set $\{u=v_{\lambda}\}$. Consider the admissible variations $v_\lambda+t(v_\lambda-u)$ with $ |t|<1$.
Since
$
\snr{v_\lambda+t(v_\lambda-u)-u}=(1+t)\snr{v_\lambda-u},
$
the function $t\mapsto\mathcal J_\lambda(v_\lambda+t(v_\lambda-u))$ is differentiable at zero and therefore 
$$
\int_{2B}\langle\partial F(Dv_\lambda),Dv_\lambda-Du\rangle\dx+\lambda\int_{2B}\snr{v_\lambda-u}\dx=0.
$$
Testing \eqref{0.11f} with $\varphi=v_\lambda-u$, we therefore obtain
$$
\int_{2B}\left[g_\lambda(v_\lambda-u)+\lambda\snr{v_\lambda-u}\right]\dx=0.
$$
By \eqref{0.20}$_3$, the integrand is nonnegative almost everywhere. It must therefore vanish almost everywhere, and we conclude that
\eqn{0.22bisf}
$$
g_\lambda=\lambda\operatorname{sgn}(u-v_\lambda)\qquad \mbox{a.e. on} \ \ 2B\cap\{u\not =v_\lambda\}.
$$
We now identify $g_\lambda$ on the contact set $\{u=v_{\lambda}\}$, thereby completing the proof of \eqref{takesplace}. Since $s>0$, standard local regularity theory for scalar equations with bounded right-hand side, followed by difference-quotient estimates, gives
\eqn{0.13f}
$$
\begin{array}{@{}l@{}}
u,v_\lambda\in W^{1,\infty}_{\loc}(2B)\cap W^{2,2}_{\loc}(2B)
\\[4pt]
\partial F(Du),\partial F(Dv_\lambda)\in W^{1,2}_{\loc}(2B;\mathbb R^n).
\end{array}
$$
For this see also \cite{dfm25, km14, man86, man88}. 
By locality of weak gradients \cite[Lemma 7.7]{gt01}, it follows that $Du=Dv_\lambda$ almost everywhere on $2B\cap\{u=v_\lambda\}$. 
Since both $\partial F(Du)$ and $\partial F(Dv_{\lambda})$ belong to $W^{1,2}_{\loc}(2B;\mathbb R^n)$, the same principle yields \eqref{0.17ff}$_2$. By \eqref{0.13f}, both $\partial F(Du)$ and $\partial F(Dv_{\lambda})$ have locally square
integrable weak divergences. Therefore \eqref{mainex}
and \eqref{0.11f} imply that 
$
g_\lambda=-\diver\, \partial F(Dv_\lambda)$ and $
\mu=-\diver\, \partial F(Du)$
hold a.e. in $2B$ so that by \eqref{0.17ff}$_2$, we conclude that
\eqn{0.177}
$$
g_\lambda=\mu\quad \mbox{a.e. on} \ \ 2B\cap\{u=v_\lambda\}.
$$
This completes the proof of \eqref{takesplace}. 
We next proceed to the proof of \eqref{piccolina}. Let $h_\eps$ be the function defined in Lemma \ref{l.ge} below, with $\eps\in(0,1]$. From now on, with some abuse of notation, we denote by $\eps$ a sequence $\{\eps_j\}$ such that $\eps_j\to 0$ and with $\eps\to 0$, we mean $\eps_j\to0$. Therefore $ h_\eps(u-v_\lambda)$ denotes a sequence of functions. Since $u-v_\lambda\in W^{1,p}_0(2B)$ and $ h_\eps(0)=0$, the function $ h_\eps(u-v_\lambda)$ is an admissible test function in \eqref{1.1} and \eqref{0.11f}. Subtracting these identities and using the monotonicity of $\partial F$ - that is \eqref{diff-a3} with $a(\cdot)\equiv \partial F(\cdot)$ - we find
\eqn{0.12}
$$
0\le\int_{2B}\langle\partial F(Du)-\partial F(Dv_\lambda),D h_\eps(u-v_\lambda)\rangle\dx =\int_{2B}(\mu-g_\lambda) h_\eps(
u-v_\lambda)\dx
$$
and therefore
\begin{eqnarray*}
\lambda\int_{2B}\snr{ h_\eps(
u-v_\lambda)}\dx & 
\stackrel{h_{\eps}(0)=0}{=} &
\lambda\int_{2B\cap\{u\not =v_{\lambda}\}}\snr{ h_\eps(
u-v_\lambda)}\dx \\
& 
\stackrel{\eqref{0.22bisf}}{=}
&\int_{2B\cap\{u\not =v_{\lambda}\}}g_\lambda h_\eps(
u-v_\lambda)\dx\\
& 
\stackrel{h_{\eps}(0)=0}{=}
&\int_{2B}g_\lambda h_\eps(
u-v_\lambda)\dx\\
&\stackrel{\eqref{0.12}}{\leq }&\int_{2B}\mu h_\eps(
u-v_\lambda)\dx\\
&\le&\int_{2B\cap\{u\not =v_\lambda\}}\snr{\mu}\dx. 
\end{eqnarray*}
Letting $\eps\to0$ and applying dominated convergence yields
\eqn{0.15}
$$
\lambda\snr{2B\cap\{u\not =v_\lambda\}}\le\int_{2B\cap\{u\not =v_\lambda\}}\snr{\mu}\dx,
$$
which implies \eqref{piccolina}. We can then bound
\begin{eqnarray}\label{0.19}
\int_{2B}\snr{g_{\lambda}}\dx&\stackrel{\eqref{0.177}}{=}&\int_{2B\cap\{u=v_{\lambda}\}}\snr{\mu}\dx+\int_{2B\cap\{u\not =v_{\lambda}\}}\snr{g_{\lambda}}\dx\nonumber \\
&\stackrel{\eqref{0.22bisf}}{=}&\int_{2B\cap\{u=v_{\lambda}\}}\snr{\mu}\dx+\lambda\snr{2B\cap \{u\not =v_{\lambda}\}}\stackrel{\eqref{0.15}}{\le}
\int_{2B}\snr{\mu}\dx.
\end{eqnarray}
Finally, using  
$|g_\lambda|\le\lambda$ we obtain
$$
\int_{2B}\snr{g_\lambda}^2\dx
\le\lambda\int_{2B}\snr{g_\lambda}\dx
\le\lambda\int_{2B}\snr{\mu}\dx.
$$
Together with \eqref{0.19}, this proves
$\eqref{0.20}_{1,2}$.
\end{proof}

\begin{remark}\label{penalizza}{\em 
The variational construction in Proposition \ref{propvariazionale} is related to the reduction of unilateral obstacle problems to equations with controlled right-hand side originally introduced in \cite{d87}; see \cite[Theorem 3 and Remark (3) in Section 3]{f90} for the case of the $p$-Laplacean equation and \cite{fm00} for nonuniformly elliptic problems. For $p\ge2$ and an obstacle $f\in W^{2,\infty}_{\loc}$, the minimizer $w$ considered there satisfies
$$
-\Delta_p w=\mathds{1}_{\{w=f\}}(-\Delta_p f),
\qquad
0\le-\Delta_p w\le(-\Delta_p f)^+.
$$
The linearization method described in Proposition \ref{propvariazionale}  is a sort of analogue of this representation procedure. In both arguments, the identification of the datum on the contact set relies on locality of the weak derivatives, that is, on \eqref{0.17ff}, and therefore on the differentiability of solutions. Here the $L^\infty$ bound for $g_\lambda$ follows directly from the Lipschitz continuity of the additional penalization term, which involves indeed a  $L^1$ norm. Related penalization methods and $L^1$-stability
estimates for coincidence sets are discussed in
\cite{rod05}. For older, related contributions in the scalar case, see the classical work of
Br\'ezis and Stampacchia \cite{bs68} and the work of Frehse and Mosco
\cite[pp.~107--108]{fm82}, who use Lewy--Stampacchia estimates to
control the right-hand side of the equation.}
\end{remark}
 
We now extend the result of Proposition \ref{propvariazionale} to the case of general equations, not necessarily of variational type. 
\begin{proposition}\label{p.3.1}
Let $p>1$, let $a$ satisfy \eqref{0bis} with $s>0$, and let
$B\Subset 2B\subset\er^n$ be concentric balls.
Let $u\in W^{1,p}(2B)$ be a weak solution to \eqref{mainex}
in $2B$ and assume  $\mu\in L^\infty(2B)$.
For every $\lambda>0$ there exists $g_\lambda\in L^\infty(2B)$
satisfying \eqref{0.20} such that the unique weak solution
$v_\lambda\in u+W^{1,p}_0(2B)$ to the Dirichlet problem
\eqn{0.14}
$$
\begin{cases}
\displaystyle
\ -\diver\,a(Dv_\lambda)=g_\lambda
&\mbox{in }2B,\\
\displaystyle
\ v_\lambda=u
&\mbox{on }\partial(2B)
\end{cases}
$$
satisfies the comparison estimate \eqref{piccolina}.
Moreover, $g_\lambda$ is given by \eqref{takesplace}, and
\eqn{0.17o}
$$
\begin{array}{@{}l@{}}
a(Du),a(Dv_\lambda)\in W^{1,2}_{\loc}(2B;\er^n),
\\[4pt]
Da(Du)=Da(Dv_\lambda)
\quad\text{a.e. on }2B\cap\{u=v_\lambda\}.
\end{array}
$$
In particular,
\eqn{diffe}
$$
\max\left\{
|2B\cap\{a(Du)\ne a(Dv_\lambda)\}|,
|2B\cap\{Da(Du)\ne Da(Dv_\lambda)\}|
\right\}
\le\frac1\lambda\int_{2B}\snr{\mu}\dx.
$$
\end{proposition}
\begin{proof}
We follow and modify the proof of Proposition~\ref{propvariazionale}, making
further use of the functions $h_\varepsilon$ from Lemma~\ref{l.ge}.
Fix $\lambda>0$. For $\varepsilon>0$ and $w\in W^{1,p}_0(2B)$,
define the operator 
$$
\langle\mathcal{L}_{\varepsilon}(w),\varphi\rangle:=\int_{2B}\langle a(Du+Dw),D\varphi\rangle\dx+\lambda\int_{2B}h_{\varepsilon}(w)\varphi\dx,\qquad \quad \varphi\in W^{1,p}_{0}(2B).
$$
As in the proof of Proposition \ref{propvariazionale} we let $\varepsilon$ tend to zero along a sequence. By \eqref{0bis}$_{1,2}$ and $\eqref{0.4}_{3}$ we see that
$$
\mathcal{L}_{\varepsilon}:W^{1,p}_{0}(2B)\to W^{-1,p'}(2B) 
$$
is a bounded, continuous operator. Furthermore, by $\eqref{0bis}_{3}$ and $\eqref{0.4}_{2}$, whenever $w_{1},w_{2}\in W^{1,p}_{0}(2B)$ we have
\begin{flalign*}
& \langle\mathcal{L}_{\varepsilon}(w_{1})-\mathcal{L}_{\varepsilon}(w_{2}),w_{1}-w_{2}\rangle\\
&\qquad =\int_{2B}\langle a(Du+Dw_{1})-a(Du+Dw_{2}),Dw_{1}-Dw_{2}\rangle \dx\nonumber \\
&\qquad 
\qquad +\lambda\int_{2B}\left(h_{\varepsilon}(w_{1})-h_{\varepsilon}(w_{2})\right)(w_{1}-w_{2})\dx\nonumber \\
&\quad \ \  \stackrel{\eqref{0bis}}{\ge} \frac{1}{c}\int_{2B}(\snr{Du+Dw_{1}}^{2}+\snr{Du+Dw_{2}}^{2}+s^{2})^{\frac{p-2}{2}}\snr{Dw_{1}-Dw_{2}}^{2}\dx\nonumber \\
&\qquad \qquad  +\lambda\int_{2B} \int_{0}^{1}h_{\varepsilon}'(w_{2}+\tau(w_{1}-w_{2}))\d\tau\snr{w_{1}-w_{2}}^{2}\dx\nonumber \\
&\ \ \stackrel{\eqref{diff-V},\eqref{0.4}}{\ge}\frac{1}{c}\int_{2B}\snr{V_{s}(Du+Dw_{1})-V_{s}(Du+Dw_{2})}^{2}\dx,
\end{flalign*}
for $c\equiv c(n,p, L)$, so that $\mathcal{L}_{\varepsilon}$ is monotone. Moreover, by \eqref{0bis}, Young's inequality and $h_{\varepsilon}(w)w\ge0$, we have
$$
\langle\mathcal{L}_{\varepsilon}(w),w\rangle\ge\frac{1}{c}\int_{2B}\snr{Dw}^{p}\dx-c\int_{2B}H_{s}(Du)^{p/2}\dx.
$$
Together with Poincaré's inequality, this proves the coercivity of $\mathcal{L}_{\varepsilon}$ on $W^{1,p}_{0}(2B)$. As a consequence, Browder-Minty's theorem applies and yields $w_{\varepsilon}\in W^{1,p}_{0}(2B)$ such that $\mathcal{L}_{\varepsilon}(w_{\varepsilon})=0$. Set $v_{\varepsilon}:=u+w_{\varepsilon}\in u+W^{1,p}_{0}(2B)$, so that $v_{\varepsilon}$ solves
\eqn{0.5}
$$
\int_{2B}\langle a(Dv_{\varepsilon}),D\varphi\rangle\dx=-\lambda\int_{2B}h_{\varepsilon}(v_{\varepsilon}-u)\varphi\dx\qquad \mbox{for all} \ \ \varphi\in W^{1,p}_{0}(2B).
$$
In \eqref{0.5}, we test against $\varphi=v_{\varepsilon}-u$ to gain
\eqn{0.6}
$$
0\stackrel{\eqref{0.4}_{1}}{\ge}-\lambda\int_{2B}h_{\varepsilon}(v_{\varepsilon}-u)(v_{\varepsilon}-u)\dx=\int_{2B}\langle a(Dv_{\varepsilon}),Dv_{\varepsilon}-Du\rangle\dx.
$$
Therefore
\begin{eqnarray}\label{0.7}
\frac{1}{c}\int_{2B}\snr{Dv_{\varepsilon}}^{p}\dx-cs^{p}\snr{B}&\stackrel{\eqref{0bis}_{2,3}}{\le}&\int_{2B}\langle a(Dv_{\varepsilon}),Dv_{\varepsilon}\rangle\dx\nonumber \\
&\stackrel{\eqref{0.6}}{\le}&\int_{2B}\langle a(Dv_{\varepsilon}),Du\rangle\dx\nonumber \\
&\stackrel{\eqref{0bis}_{2}}{\le}&\frac{1}{4c}\int_{2B}\snr{Dv_{\varepsilon}}^{p}\dx+c\int_{2B}H_{s}(Du)^{p/2}\dx,
\end{eqnarray}
with $c\equiv c(n,p, L)$. Combining \eqref{0.7} and Poincaré's inequality we further control
\begin{eqnarray*}
\int_{2B}\snr{v_{\varepsilon}}^{p}\dx&\le& c\snr{B}^{p/n}\int_{2B}\snr{Dv_{\varepsilon}-Du}^{p}\dx+c\int_{2B}\snr{u}^{p}\dx\nonumber \\
&\le&c\int_{2B}\snr{Dv_{\varepsilon}}^{p}\dx+c\int_{2B}\big(\snr{Du}^{p}+\snr{u}^{p}\big)\dx\nonumber \\
&\stackrel{\eqref{0.7}}{\le}&c\int_{2B}\big(H_{s}(Du)^{p/2}+\snr{u}^{p}\big)\dx,
\end{eqnarray*}
for $c\equiv c(n,p, L,\diam(B))$ and $\{v_{\varepsilon}\}_{\varepsilon>0}$ is uniformly bounded in $W^{1,p}(2B)$. By weak compactness and the Rellich theorem, there exists $v_{\lambda}\in u+W^{1,p}_{0}(2B)$ such that, up to a subsequence, not relabeled,
\eqn{0.8}
$$
\begin{cases}
\, Dv_{\varepsilon}\rightharpoonup Dv_{\lambda}& \  \mbox{weakly in} \ \ L^{p}(2B;\mathbb{R}^{n})\\[3pt]
\,  v_{\varepsilon}\to v_{\lambda}& \ \ \mbox{strongly in} \ \ L^{p}(2B).
\end{cases}
$$
By $\eqref{0bis}_2$, $a(Dv_\lambda)\in L^{p/(p-1)}(2B;\mathbb R^n)$. Hence $\eqref{0.8}_1$ gives
\eqn{0.9}
$$
\int_{2B}\langle a(Dv_{\lambda}),Dv_{\varepsilon}-Dv_{\lambda}\rangle\dx\to 0,
$$
while $\eqref{0.8}_{2}$ and $\eqref{0.4}_{3}$ give that
\eqn{0.10}
$$
\left|\ -\lambda\int_{2B}h_{\varepsilon}(v_{\varepsilon}-u)(v_{\varepsilon}-v_{\lambda})\dx \ \right|\le \lambda\int_{2B}\snr{v_{\varepsilon}-v_{\lambda}}\dx\to 0.
$$
As a consequence, we can upgrade $\eqref{0.8}_{1}$ to strong convergence. In fact, from \eqref{0.5} we have
\begin{eqnarray*}
\frac{1}{c}\int_{2B}\snr{V_{s}(Dv_{\varepsilon})-V_{s}(Dv_{\lambda})}^{2}\dx&\stackrel{\eqref{0bis}_{3}}{\le}&\int_{2B}\langle a(Dv_{\varepsilon})-a(Dv_{\lambda}),Dv_{\varepsilon}-Dv_{\lambda}\rangle \dx\nonumber \\
&\stackrel{\eqref{0.5}}{=}&-\lambda\int_{2B}h_{\varepsilon}(v_{\varepsilon}-u)(v_{\varepsilon}-v_{\lambda})\dx\nonumber \\
&&-\int_{2B}\langle a(Dv_{\lambda}),Dv_{\varepsilon}-Dv_{\lambda}\rangle\dx\stackrel{\eqref{0.9},\eqref{0.10}}{=}\textnormal{o}(1).
\end{eqnarray*}
Thus $V_{s}(Dv_{\varepsilon})\to V_{s}(Dv_{\lambda})$ strongly in $L^{2}(2B;\mathbb{R}^{n})$ and hence, $Dv_{\varepsilon}\to Dv_{\lambda}$ strongly in $L^{p}(2B;\mathbb{R}^{n})$. Since $|h_\varepsilon|\le1$, after passing
to a subsequence there exists
$\tx{m}\in L^\infty(2B)$ such that
\eqn{0.22}
$$
h_{\varepsilon}(u-v_{\varepsilon})
\rightharpoonup^{*} \tx{m}
\qquad\text{in }L^\infty(2B),
\qquad
|\tx{m}|\le1\quad\text{almost everywhere}.
$$
Along a further subsequence,
$v_\varepsilon\to v_\lambda$ almost everywhere
in $2B$. Lemma \ref{l.ge} therefore gives
$$
h_\varepsilon(u-v_\varepsilon)
\to\operatorname{sgn}(u-v_\lambda)
\qquad\text{almost everywhere on }
2B\cap\{u\ne v_\lambda\}.
$$
By dominated convergence and uniqueness of the
weak-$*$ limit on this set, we conclude that
\eqn{0.22bis}
$$
\tx{m}=\operatorname{sgn}(u-v_\lambda)
\qquad\text{almost everywhere on }
2B\cap\{u\ne v_\lambda\}.
$$
The strong convergence of $Dv_\varepsilon$ in
$L^p(2B;\mathbb R^n)$ and the growth assumption \eqref{0bis}$_2$ imply
$$
a(Dv_\varepsilon)\to a(Dv_\lambda)
\qquad\text{strongly in }L^{p/(p-1)}(2B;\mathbb R^n).
$$
Using also the oddness of $h_\varepsilon$
and \eqref{0.22}, we may therefore pass to the
limit in \eqref{0.5} and obtain
\eqn{0.11}
$$
\int_{2B}\langle a(Dv_\lambda),D\varphi\rangle\dx
= \int_{2B}g_{\lambda}\varphi\dx,
\qquad
\varphi\in W^{1,p}_0(2B),
$$
where
\eqn{0.18}
$$g_{\lambda}:=\lambda\tx{m},\qquad \quad \nr{g_{\lambda}}_{L^{\infty}(2B)}\stackrel{\eqref{0.22}}{\le} \lambda.$$
We conclude that $v_{\lambda}$ solves \eqref{0.14} and that $\eqref{0.20}_{3}$ holds true. Since $s>0$ and both right-hand sides in \eqref{mainex} and \eqref{0.11} are locally bounded under the present assumptions,  
standard local gradient bounds and difference-quotient
estimates yield
$
u,v_\lambda\in W^{1,\infty}_{\loc}(2B)\cap W^{2,2}_{\loc}(2B).
$
Consequently,
\eqn{appartegono}
$$
a(Du),a(Dv_\lambda)\in W^{1,2}_{\loc}(2B;\mathbb R^n).
$$
By locality of weak gradients, we have $Du=Dv_\lambda$,
and hence $a(Du)=a(Dv_\lambda)$, almost everywhere on
$2B\cap\{u=v_\lambda\}$. By \rif{appartegono} the very same locality argument
used in Proposition \ref{propvariazionale} applies also here.
Taking their weak derivatives and using the equations solved by $u$ and $v_{\lambda}$, that is, \eqref{mainex} and \eqref{0.11}, respectively, 
we obtain that both 
$
g_\lambda=\mu$ and 
$Da(Du)=Da(Dv_\lambda)$ hold a.e. on 
$2B\cap\{u=v_\lambda\}$.
Together with \eqref{0.18} and \eqref{0.22bis},
this proves \eqref{takesplace} and \eqref{0.17o}$_2$. Next, testing the difference of the equations with
$h_\tau(u-v_\lambda)$ and using \rif{diff-a3}, 
we obtain
$$
0\le
\int_{2B}\langle a(Du)-a(Dv_\lambda),
D h_\tau(
u-v_\lambda)\rangle\dx=\int_{2B}(\mu-g_\lambda)
 h_\tau(
u-v_\lambda)\dx.
$$
This plays the role of \eqref{0.12}.
The argument leading from \eqref{0.12} to
\eqref{0.19} in Proposition \ref{propvariazionale} uses only
this inequality and the identities on and outside
the contact set $\{u=v_{\lambda}\}$ and, as such, it extends to the present setting, proving \eqref{piccolina}
together with the $L^1$ estimate in \eqref{0.20}.
The $L^2$ estimate follows from $|g_\lambda|\le\lambda$. Finally, \eqref{diffe} follows directly from \eqref{piccolina} and \eqref{0.17o}. 
The proof is complete.
\end{proof}

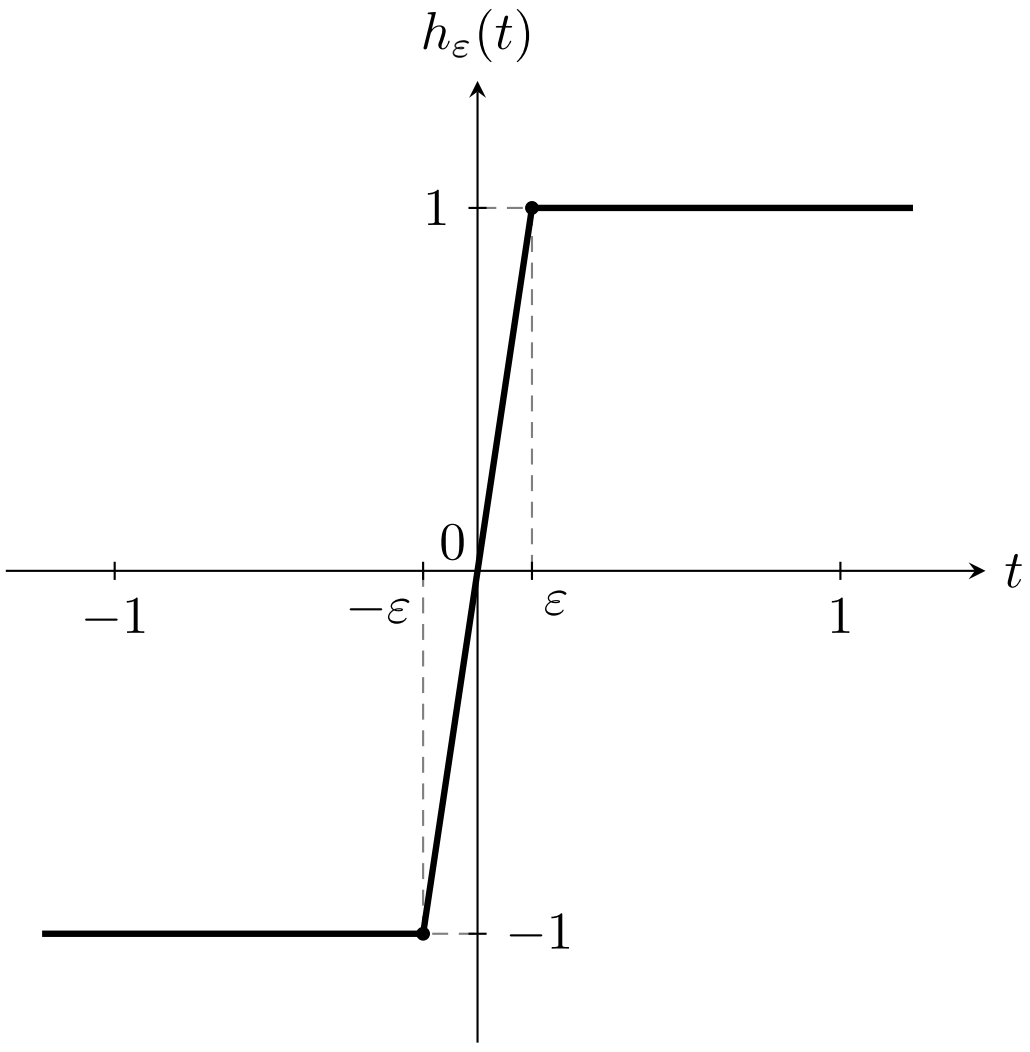
\begin{figure}[htbp]
\centering
\begin{tikzpicture}[x=2.4cm,y=2.4cm,>=stealth]

  \pgfmathsetmacro{\epsplot}{0.15}

  \draw[densely dashed,gray]
    (-\epsplot,0) -- (-\epsplot,-1) -- (0,-1);
  \draw[densely dashed,gray]
    (\epsplot,0) -- (\epsplot,1) -- (0,1);

  \draw[->] (-1.3,0) -- (1.4,0)
    node[right] {$t$};
  \draw[->] (0,-1.3) -- (0,1.35)
    node[above] {$h_{\varepsilon}(t)$};

  \draw[very thick]
    (-1.2,-1)
    -- (-\epsplot,-1)
    -- (\epsplot,1)
    -- (1.2,1);

  \fill (-\epsplot,-1) circle (1.3pt);
  \fill (\epsplot,1) circle (1.3pt);

  \draw (-\epsplot,0.025) -- (-\epsplot,-0.025)
    node[below left,inner sep=2pt] {$-\varepsilon$};
  \draw (\epsplot,0.025) -- (\epsplot,-0.025)
    node[below right,inner sep=2pt] {$\varepsilon$};

  \draw (-1,0.025) -- (-1,-0.025)
    node[below] {$-1$};
  \draw (1,0.025) -- (1,-0.025)
    node[below] {$1$};

  \draw (0.025,1) -- (-0.025,1)
    node[left] {$1$};
  \draw (-0.025,-1) -- (0.025,-1)
    node[right] {$-1$};

  \node[above left,inner sep=2pt] at (0,0) {$0$};

\end{tikzpicture}
\caption{The function
$h_{\varepsilon}(t)=T_1(t/\varepsilon)$.}
\label{fig.gamma}
\end{figure}

\begin{lemma}\label{l.ge}
For $\varepsilon>0$, $t\in \mathbb{R}$, set $h_{\varepsilon}(t):=T_{1}(t/\varepsilon)$, where 
for $\lambda >0$ and $t\in \mathbb{R}$, the truncation operator $T_{\lambda}$ is defined as 
\eqn{truop}
$$T_{\lambda}(t):=\max\{-\lambda,\min\{t,\lambda\}\}.$$ Then
\eqn{0.4}
$$
\begin{cases}
    \displaystyle
    \ th_{\varepsilon}(t)\ge 0\quad \mbox{for all} \ \ t\in \mathbb{R}\vspace{1mm}\\
    \displaystyle
    \ h_{\varepsilon}\mbox{ is Lipschitz continuous and nondecreasing}\vspace{1mm}\\
    \displaystyle
    \ \snr{h_{\varepsilon}(t)}\le 1\quad \mbox{for all}\ \ t\in \mathbb{R}\vspace{1mm}\\
    \displaystyle
    \ h_{\varepsilon}(0)=0\quad \mbox{for all} \ \ \varepsilon>0,
\end{cases}
$$
and
$$\lim_{\varepsilon\to 0} h_{\varepsilon}(t)= \textnormal{sgn}(t)\qquad \mbox{for all} \ \ t\in \mathbb{R},$$
where $\operatorname{sgn}(0):=0$. Moreover, let $\{a_{\varepsilon}\}_{\varepsilon>0}\subset \mathbb{R}$ be a family such that $a_{\varepsilon}\to_{\varepsilon\to 0} a_{0}$, for some $a_{0}\in \mathbb{R}$. Then
\begin{itemize}
\item If $a_0\not = 0$, then
$$
\lim_{\varepsilon\to 0} h_{\varepsilon}(a_{\varepsilon}) = \textnormal{sgn}(a_{0}).
$$
\item If $a_0=0$, then every cluster point of
$h_\varepsilon(a_\varepsilon)$ as $\varepsilon\to0$
belongs to $[-1,1]$.
\end{itemize}
\end{lemma}
\begin{proof}
Properties \eqref{0.4} are a straightforward consequence of the definition of $h_{\varepsilon}$. Moreover, $h_{\varepsilon}(0)=0$ for all $\varepsilon>0$, cf. \eqref{0.4}$_{4}$, while if $t\not =0$, we can find $\varepsilon_{t}\equiv \varepsilon_{t}(t)$ such that $\varepsilon^{-1}\snr{t}>1$ for all $\varepsilon\in (0,\varepsilon_{t})$, thus $h_{\varepsilon}(t)\to \textnormal{sgn}(t)$. For the rest of the statement, we distinguish two cases, $a_{0}\not =0$ and $a_{0}=0$. In the first one, for all sufficiently small
$\varepsilon>0$, we have
$|a_\varepsilon|>\varepsilon$ and
$\operatorname{sgn}(a_\varepsilon)=\operatorname{sgn}(a_0)$.
Therefore,
$
h_\varepsilon(a_\varepsilon)
=\operatorname{sgn}(a_0).
$ On the other hand if $a_{0}=0$, by $\eqref{0.4}_{3}$ every cluster point of $\{h_{\varepsilon}(a_{\varepsilon})\}_{\varepsilon>0}$ belongs to $[-1,1]$, although convergence might not hold. Conversely, we can construct infinitesimal families $\{a_{\varepsilon}\}_{\varepsilon>0}$ such that $h_{\varepsilon}(a_{\varepsilon})$ converges to any prescribed number in $[-1,1]$. In fact for any given $m\in [-1,1]$, set $a_{\varepsilon}=m\varepsilon$, so that $a_{\varepsilon}\to 0$ and $h_{\varepsilon}(a_{\varepsilon})=m$ for all $\varepsilon>0$. The proof is complete.
\end{proof}

\section{Revisiting two older comparison estimates}
Here we recover and revisit two comparison estimates already presented in the literature, according to the occurrence of the cases $p>2-1/n$ and $1<p\leq 2-1/n$. We start with the first case, where we use the comparison estimates developed in \cite[Lemma 4.1]{min07} and \cite[Lemma 4.2]{dm10}. See also \cite[Lemma 3.1]{akm18}. This leads to the following proposition. 
\begin{proposition}\label{l.2.3} Let $p>2-1/n$, and let $a$ satisfy \eqref{0bis}.
Let $B_{R}\Subset B_{2R}\subset \er^n$ be concentric balls, $u,v\in W^{1,p}(B_{2R})$ and $\mu_0\in L^1(B_{2R})$, and 
$v\in u+ W^{1,p}_{0}(B_{2R})$ be such that 
\eqn{diffeq}
$$
-\diver\, (a(Du)-a(Dv))=\mu_0 \qquad \mbox{in $B_{2R}$}
$$ holds in the sense of distributions. 
Then 
\begin{flalign}
\notag \mint_{B_{2R}}\snr{Dv-Du}^{p-1}\dx&\le c R\mint_{B_{2R}}\snr{\mu_{0}}\dx   \\ 
&\quad +c\mathds{1}_{\{p<2\}}\left(R\mint_{B_{2R}}\snr{\mu_0}\dx\right)^{p-1}\left(\mint_{B_{2R}}H_{s}(Du)^{\frac{p-1}{2}}\dx\right)^{2-p} \label{compari}
\end{flalign}
holds with $c\equiv c(n,p,L)$. The same estimate holds on $Q_{2R}$ when
$u-v\in W^{1,p}_0(Q_{2R})$ and \eqref{diffeq} holds in $Q_{2R}$.
\end{proposition}
\begin{proof}
The proof is essentially already contained in \cite{min07} for the case $p\geq 2$ and is a revisitation of the one in \cite{dm10} for the case $2-1/n<p<2$. As is common in these cases, it is based on a suitable use of the truncation operator $T_{\lambda}$ defined in \eqref{truop}. See also \cite{bg89}. We note that we use only the difference equation \eqref{diffeq} and the fact that
$u-v\in W^{1,p}_0(B_{2R})$. The point is that, since $\mu_0\in L^1(B_{2R})$,
bounded truncations of $u-v$ are admissible test functions
by approximation. Suppose first that $2\le p\le n$. Taking $q=p-1$ in the proof of
\cite[Lemma 4.1, (4.4)]{min07} gives \eqref{compari}. 
Indeed, the argument starts from the difference equation \cite[(4.8)]{min07}
and uses truncations of $u-v$ as test functions.
For $p>n$, we argue as in the proof of \cite[Lemma 4.4]{min07}.
Testing \eqref{diffeq} with $u-v$ and using monotonicity and
Morrey's inequality gives
$$
\begin{aligned}
\int_{B_{2R}}|Du-Dv|^p\dx
&\le c\|\mu_0\|_{L^1(B_{2R})}\|u-v\|_{L^\infty(B_{2R})}\\
&\le cR^{1-n/p}\|\mu_0\|_{L^1(B_{2R})}
                  \|Du-Dv\|_{L^p(B_{2R})}
\end{aligned}
$$
and \eqref{compari} follows again via H\"older's inequality. We now consider the case $2-1/n<p<2$ and give the truncation
argument for the exponent $q=p-1$ in \cite[Lemma 9.5, (9.28)]{min11}.
If $\mu_0=0$ almost everywhere in $B_{2R}$, testing \eqref{diffeq}
with $T_\lambda(u-v)$ and using strict monotonicity gives $u=v$.
We may therefore assume that $\int_{B_{2R}}|\mu_0|\dx>0$. We first reproduce the scaling argument in \cite[Remark 4.1]{dm10}. We take 
$$
A:=
\left(2R\dashint_{B_{2R}}|\mu_0|\dx\right)^{\frac1{p-1}}
+2R\dashint_{B_{2R}}|\mu_0|\dx
\left(
\dashint_{B_{2R}}H_s(Du)^{\frac{p-1}{2}}\dx
\right)^{\frac{2-p}{p-1}}.
$$
Writing $B_{2R}\equiv B_{2R}(x_0)$, we rescale as follows 
$$
\widetilde u(y):=\frac{u(x_0+2Ry)}{2RA},
\qquad
\widetilde v(y):=\frac{v(x_0+2Ry)}{2RA},
\qquad y\in B_1
$$
and 
$$
\widetilde a(z):=A^{1-p}a(Az),
\qquad
\widetilde\mu_0(y):=2RA^{1-p}\mu_0(x_0+2Ry).
$$
The field $\widetilde a$ satisfies \eqref{0bis} with the same
structural constants and with $s$ replaced by $s/A$.
Thus, dropping tildes, the definition of $A$ gives
\eqn{normalizza}
$$
\dashint_{B_1}|\mu_0|\dx\le1,
\qquad
\dashint_{B_1}|\mu_0|\dx
\left(
\dashint_{B_1}H_s(Du)^{\frac{p-1}{2}}\dx
\right)^{\frac{2-p}{p-1}}\le1.
$$
It suffices to prove 
\eqn{finale}
$$\dashint_{B_1}|Du-Dv|^{p-1}\dx\lesssim_{n,p, L}1,$$
where $B_1\equiv B_1(0)$. See again \cite[Lemma 4.2]{dm10}. Recalling that  $T_\lambda(u-v)$ has zero trace on $B_1$, testing the weak formulation of the difference equation \eqref{diffeq} with $T_\lambda(u-v)$ and using strict 
monotonicity, i.e., \eqref{diff-a2}, we obtain, for every $\lambda>0$,
\eqn{troncamento}
$$
\int_{B_1\cap\{|u-v|<\lambda\}}
|V_s(Du)-V_s(Dv)|^2\dx
\le c\lambda \int_{B_1}|\mu_0|\dx.
$$
From now on we take $\lambda\ge1$. We set $\nu:=2(p-1)$,
so that $1<\nu<p$. Applying
\eqref{sopradue} with $z_1=Du$, $z_2=Dv$ and parameter $s$,
and raising both sides to the power $\nu/p$, gives
$$
|Du-Dv|^\nu
\le c|V_s(Du)-V_s(Dv)|^{2\nu/p}
+c|V_s(Du)-V_s(Dv)|^\nu(|Du|+s)^{\nu(2-p)/2}.
$$
We integrate the preceding inequality over $B_1\cap\{|u-v|<\lambda\}$,
recalling that $DT_\lambda(u-v)=Du-Dv$ almost everywhere on this set
and $DT_\lambda(u-v)=0$ almost everywhere on its complement. This leads to consider two resulting integrals. For the first, since $\nu<p$, H\"older's inequality with
conjugate exponents $p/\nu$ and $p/(p-\nu)$ gives
$$
\begin{aligned}
&\frac1{|B_1|}\int_{B_1\cap\{|u-v|<\lambda\}}
|V_s(Du)-V_s(Dv)|^{2\nu/p}\dx\\
&\qquad\le
\left(
\frac1{|B_1|}\int_{B_1\cap\{|u-v|<\lambda\}}
|V_s(Du)-V_s(Dv)|^2\dx
\right)^{\nu/p}
\left(
\frac{|B_1\cap\{|u-v|<\lambda\}|}{|B_1|}
\right)^{1-\nu/p}\\
&\qquad\le c\left(\lambda\dashint_{B_1}|\mu_0|\dx\right)^{\nu/p} \leq c \lambda^{\nu/p},
\end{aligned}
$$
where the last inequality follows from \eqref{troncamento} and \eqref{normalizza}. 
For the second integral, we apply H\"older's inequality with
conjugate exponents $2/\nu$ and $2/(2-\nu)$. Recalling that
$\nu=2(p-1)$, we have
$$
\frac{\nu(2-p)}{2-\nu}=p-1,
\qquad
\frac{2-\nu}{\nu}=\frac{2-p}{p-1}.
$$
Thus, for every $\lambda\ge1$,
$$
\begin{aligned}
&\frac1{|B_1|}
\int_{B_1\cap\{|u-v|<\lambda\}}
|V_s(Du)-V_s(Dv)|^\nu
(|Du|+s)^{\nu(2-p)/2}\dx\\
&\qquad\le
\left(
\frac1{|B_1|}
\int_{B_1\cap\{|u-v|<\lambda\}}
|V_s(Du)-V_s(Dv)|^2\dx
\right)^{\nu/2}
\left(
\dashint_{B_1}(|Du|+s)^{p-1}\dx
\right)^{(2-\nu)/2}\\
&\qquad\le
c\left(
\lambda\dashint_{B_1}|\mu_0|\dx
\right)^{\nu/2}
\left(
\dashint_{B_1}H_s(Du)^{\frac{p-1}{2}}\dx
\right)^{(2-\nu)/2}\\
&\qquad=
c\lambda^{\nu/2}
\left[
\dashint_{B_1}|\mu_0|\dx
\left(
\dashint_{B_1}H_s(Du)^{\frac{p-1}{2}}\dx
\right)^{\frac{2-p}{p-1}}
\right]^{\nu/2}\\
&\qquad\le c\lambda^{\nu/2}
\le c\lambda^{\nu/p},
\end{aligned}
$$
where we used \eqref{troncamento} in the second inequality,
\eqref{normalizza} in the penultimate inequality, and $p<2$ and
$\lambda\ge1$ in the last one. All in all, the content of the last three displays leads to 
\eqn{leadsto}
$$
 \dashint_{B_1}|DT_\lambda(u-v)|^\nu\dx \le  c\lambda^{\nu/p}.
$$
Set $\nu^*:=n\nu/(n-\nu)$ and $b:=\nu^*(1-1/p)$.
Since $T_\lambda(u-v)$ has zero trace and $|T_\lambda(u-v)|\equiv \lambda$ on
$\{|u-v|\ge \lambda\}$, Sobolev's inequality  and \eqref{leadsto} give
$$
\lambda^{\nu^*}|B_1\cap\{|u-v|\ge \lambda\}|
\le \int_{B_1}|T_\lambda(u-v)|^{\nu^*}\dx
\le c\lambda^{\nu^*/p}.
$$
Consequently, for every $\tau,\lambda \ge1$, Chebyshev's inequality yields
\eqn{where}
$$
\begin{aligned}
|B_1\cap\{|Du-Dv|>\tau\}|
&\le |B_1\cap\{|u-v|\ge \lambda\}|
+\frac1{\tau^\nu}\int_{B_1}|DT_\lambda(u-v)|^\nu\dx\\
&\le \frac{c}{\lambda^{b}}+\frac{c\lambda^{\nu/p}}{\tau^{\nu}},
\end{aligned}
$$
where
$$
b:=\nu^*\left(1-\frac1p\right)
=\frac{n\nu(p-1)}{p(n-\nu)}.
$$
Choosing $\lambda=\tau^{\nu/(b+\nu/p)}$ in \eqref{where} gives
\eqn{where2}
$$
|B_1\cap\{|Du-Dv|>\tau\}|
\le \frac{c}{\tau^{\frac{n\nu(p-1)}{np-\nu}}},
\qquad \tau\ge1.
$$
Note that 
\eqn{maggiore}
$$\frac{n\nu(p-1)}{np-\nu}>p-1.$$
Indeed, since $\nu=2(p-1)$, this is equivalent to
$p>2(n+1)/(n+2)$, which follows from $p>2-1/n$ for $n\ge2$. Integrating \eqref{where2}, we therefore have 
$$
\begin{aligned}
\dashint_{B_1}|Du-Dv|^{p-1}\dx
&=\frac{p-1}{|B_1|}
\int_0^\infty t^{p-2}
|B_1\cap\{|Du-Dv|>t\}|\,{\rm d}t\\
&\le (p-1)\int_0^1 t^{p-2}\,{\rm d}t
+c\int_1^\infty
t^{p-2-\frac{n\nu(p-1)}{np-\nu}}\,{\rm d}t.
\end{aligned}
$$
By \eqref{maggiore} the exponent in the second
integral is strictly less than $-1$, and hence
$$
\dashint_{B_1}|Du-Dv|^{p-1}\dx
\le 1+\frac{c}{\frac{n\nu(p-1)}{np-\nu}-(p-1)}
\le c(n,p, L),
$$
which is \eqref{finale} and 
this completes the proof.
\end{proof}
\begin{remark}{\rm Note that in \cite{min07,dm10} the setting is that $u$ solves $-\diver\, a(Du) =\mu_0$ while $v$ solves $-\diver\, a(Dv) =0$, so that \eqref{diffeq} holds, which is then the only thing used in the proofs. }\end{remark}

With respect to the previous remark, the situation changes with the range $1<p\leq 2-1/n$, where we rework the material in \cite{np19,np22,np23}. In this paper the crucial point is again to obtain comparison estimates in the spirit of that in Proposition \ref{l.2.3}, but involving more refined integral quantities. Also note that in this case the estimates need to be supported on cubes, rather than on balls, in order to consider the mixed norms defined in \eqref{miscelan} below. 
\begin{lemma}\label{l.comparison.singular}
Let $1<p\le 2-1/n$, let $a$ satisfy \eqref{0bis}, and set
\eqn{ilkappa}
$$
\kappa:=\frac{(p-1)^2}{2}.
$$
With $Q_R\Subset Q_{2R}\subset \er^n$ being concentric cubes, let $u\in W^{1,p}(Q_{4R})$ and $\mu\in L^1(Q_{4R})$ solve
\eqn{base1}
$$-\diver\,a(Du)=\mu\qquad \mbox{in $Q_{4R}$}, 
$$ and let
$v\in u+W^{1,p}_0(Q_{2R})$ and
$\mu_0\in L^1(Q_{2R})$ satisfy
\eqn{diffeq2}
$$
-\diver\,(a(Du)-a(Dv))=\mu_0 \qquad \mbox{in $Q_{2R}$}. 
$$
Both equations are solved in the sense of distributions.
Then
\eqn{compara}
$$
\begin{aligned}
\left(\dashint_{Q_{2R}}|Du-Dv|^\kappa\dx\right)^{\frac{p-1}{\kappa}}
&\le cR\dashint_{Q_{2R}}|\mu_0|\dx +c\left(R\dashint_{Q_{2R}}|\mu_0|\dx\right)^{p-1}
\left(R\dashint_{Q_{4R}}|\mu|\dx\right)^{2-p}\\
&\quad+c\left(R\dashint_{Q_{2R}}|\mu_0|\dx\right)^{p-1}
\left(\dashint_{Q_{4R}}H_s(Du)^{\frac{p-1}{2}}\dx\right)^{2-p}
\end{aligned}
$$
holds with $c\equiv c(n,p, L)$. 
\end{lemma}
For the proof of Lemma \ref{l.comparison.singular}, we recall another
result from \cite{np23}. For this purpose, for every cube
$Q=z+(-r,r)^n$ , $z=(z_1,\ldots,z_{n})\in\er^{n}$, and every $f\in L^1(Q)$, we define
\eqn{miscelan}
$$
\mathcal N_{Q}(f):=
\left[
\dashint_{\tilde z+(-r,r)^{n-1}}
\left(
\dashint_{z_n-r}^{z_n+r}|f(x',x_n)|^{2-p}\,{\rm d}x_n
\right)^{\frac{p-1}{3-p}}
\,{\rm d}x'
\right]^{\frac{3-p}{(p-1)(2-p)}},
$$
where $\tilde z:=(z_1,\ldots,z_{n-1})\in\er^{n-1}$.
For $1<p<3/2$, Jensen's inequality gives
$$\mathcal N_Q(f)\le\dashint_Q|f|\dx,$$
so $\mathcal N_Q(f)$ is finite.
\begin{lemma}\label{miscela}
Let $1<p\le2-1/n$, let $Q_R\Subset Q_{2R}\subset \er^n$ be concentric cubes, and let $a$ satisfy \eqref{0bis}. Let $u,v\in W^{1,p}(Q_{2R})$, with
$v-u\in W^{1,p}_0(Q_{2R})$, and let 
$\mu_0\in L^1(Q_{2R})$ satisfy \eqref{diffeq2}
in the sense of distributions. If $1<p<3/2$ and $\kappa$ is as in \eqref{ilkappa}, then
\eqn{singular.mixed.comparison}
$$
\begin{aligned}
&
\left(
\dashint_{Q_{2R}}|Du-Dv|^\kappa\dx
\right)^{1/\kappa}
+
\left(
\dashint_{Q_{2R}}\left|\frac{u-v}{R}\right|^\kappa\dx
\right)^{1/\kappa}\\
&\qquad\le
c\left(
R\dashint_{Q_{2R}}|\mu_0|\dx
\right)^{\frac1{p-1}}
+c\left[
\mathcal N_{Q_{2R}}\left(\sqrt{H_s(Du)}\right)
\right]^{2-p}
R\dashint_{Q_{2R}}|\mu_0|\dx,
\end{aligned}
$$
where $c\equiv c(n,p, L)$. If $3/2\le p\le2-1/n$, then, for every $q$ such that 
\eqn{ilq}
$$
\frac{n}{2n-1}<q<\frac{n(p-1)}{n-1},
$$
we have
\eqn{singular.q.comparison}
$$
\begin{aligned}
\left(
\dashint_{Q_{2R}}|Du-Dv|^q\dx
\right)^{1/q}
&\le
c\left(
R\dashint_{Q_{2R}}|\mu_0|\dx
\right)^{\frac1{p-1}}\\
&\quad+
c\left(
R\dashint_{Q_{2R}}|\mu_0|\dx
\right)
\left(
\dashint_{Q_{2R}}H_s(Du)^{q/2}\dx
\right)^{\frac{2-p}{q}},
\end{aligned}
$$
where $c\equiv c(n,p,L,q)$.
\end{lemma}
For the case $p<3/2$, the proof of Lemma \ref{miscela} follows along the lines of 
\cite[Lemma 2.5]{np23}, with $\sqrt{H_s(Du)}$ replacing $|Du|$.
Indeed, the argument only uses the structural assumptions \eqref{0bis}
on $a$ and the truncation estimates obtained by testing
\eqref{diffeq2} with truncations of $u-v$.
From this, it follows that the datum appearing in the estimate is $\mu_0$, exactly as in Proposition \ref{l.2.3}, while 
$u$ is not required to solve any equation at this stage; only \eqref{diffeq2} is used. With analogous modifications, the case
$3/2\le p\le2-1/n$ follows from the proof of
\cite[Lemma 2.2]{np19}, in the range of exponents
recalled in \cite[Lemma 1.1]{np23}.
These preliminary estimates are stated separately
to distinguish the role of the difference equation
\eqref{diffeq2} from that of \eqref{base1}, which is additionally
used to derive \eqref{compara}.

\begin{proof}[Proof of Lemma \ref{l.comparison.singular}]
We first consider the case $1<p<3/2$.
The argument of \cite[Lemma 2.6, (2.11)]{np23},
adapted to the structure \eqref{0bis}, gives
\eqn{etab}
$$
\begin{aligned}
\mathcal N_{Q_{2R}}\left(\sqrt{H_s(Du)}\right)
&\le
c\left(R\dashint_{Q_{4R}}|\mu|\dx\right)^{\frac1{p-1}}
+c\left(
\dashint_{Q_{4R}}H_s(Du)^{\kappa/2}\dx
\right)^{1/\kappa}\\
&\le c\left(R\dashint_{Q_{4R}}|\mu|\dx\right)^{\frac1{p-1}}+c\left(
\dashint_{Q_{4R}}H_s(Du)^{\frac{p-1}{2}}\dx\right)^{\frac1{p-1}},
\end{aligned}
$$
where the last inequality follows from $\kappa<p-1$.
Here we use \eqref{base1} on $Q_{4R}$\footnote{After rescaling to $Q_1$, we retain the notation $u,\mu,s$.
In the normalizations \cite[(2.1) and (2.13)]{np23}, we add $s$ to the left-hand side.
Thus (2.13) reads $|\mu|(Q_1)^{1/(p-1)}+\mathcal N_{Q_1}(|Du|)+s\le1$.
Since $s\le1$, Poincar\'e's inequality on $Q_1$ absorbs the additional term in the weighted estimate.}. Note that the homogeneous gradient estimate used in the proof of
\cite[Lemma 2.6]{np23} can be replaced by the version in 
\cite[Theorem 3.3, estimate (3.12)]{akm18}, that takes into account the general case $s\geq0$. Combining the content of \eqref{etab} with \eqref{singular.mixed.comparison} 
we obtain \eqref{compara}. We next consider the remaining case $3/2\le p\le2-1/n$.
Choose $q$ satisfying $q>p-1$ and \eqref{ilq}, depending only on $n,p$, and set
$$
h(t):=
\left(
\dashint_{Q_t}H_s(Du)^{q/2}\dx
\right)^{1/q},
\qquad 2R\le t\le3R, 
$$
so that \eqref{singular.q.comparison} reads as
\eqn{anelli}
$$
\left(
\dashint_{Q_{2R}}|Du-Dv|^q\dx \right)^{1/q}
\le
c \left(R\dashint_{Q_{2R}}|\mu_0|\dx\right)^{\frac1{p-1}}+c\left(R\dashint_{Q_{2R}}|\mu_0|\dx\right) h(2R)^{2-p}.
$$
For $2R\le r<t\le3R$, let
$w_t\in u+W^{1,p}_0(Q_t)$ solve
$$
\begin{cases}
\displaystyle
\ -\diver\,a(Dw_t)=0\quad &\mbox{in} \ \ Q_t\\
\displaystyle
\ w_t=u\quad &\mbox{on} \ \ \partial Q_t.
\end{cases}
$$
Following the comparison step in the proof of
\cite[Lemma 2.6]{np23}, we apply
\eqref{singular.q.comparison} to $u$ and $w_t$, with
datum $\mu$, and use the homogeneous gradient estimate
in \cite[Theorem 3.3, (3.12)]{akm18}.
Since $q>p-1$, using H\"older's inequality yields 
$$
h(r)\le
c\left(\frac{R}{t-r}\right)^\beta
\left[
\left(
\dashint_{Q_{4R}}H_s(Du)^{\frac{p-1}{2}}\dx\right)^{\frac1{p-1}}+\left(R\dashint_{Q_{4R}}|\mu|\dx\right)^{\frac1{p-1}}+ \left(R\dashint_{Q_{4R}}|\mu|\dx\right) h(t)^{2-p}
\right],
$$
where $\beta=n/(p-1)>0$.
Since $0<2-p<1$, Young's inequality with conjugate
exponents $1/(2-p)$ and $1/(p-1)$ gives
$$
\begin{aligned}
h(r)
&\le\frac12 h(t)
+c\left(\frac{R}{t-r}\right)^{\frac{\beta}{p-1}}
\left[
\left(
\dashint_{Q_{4R}}H_s(Du)^{\frac{p-1}{2}}\dx
\right)^{\frac1{p-1}}
+\left(
R\dashint_{Q_{4R}}|\mu|\dx
\right)^{\frac1{p-1}}
\right]
\end{aligned}
$$
for every $2R\le r<t\le3R$.
Moreover, $h$ is bounded on $[2R,3R]$, since
$q<p$ and $u\in W^{1,p}(Q_{4R})$.
Another application of Lemma \ref{iterlem} now gives
$$
h(2R)\le
c\left(
\dashint_{Q_{4R}}H_s(Du)^{\frac{p-1}{2}}\dx
\right)^{\frac1{p-1}}
+c\left(
R\dashint_{Q_{4R}}|\mu|\dx
\right)^{\frac1{p-1}},
$$
where $c\equiv c(n,p,L)$. Using this estimate in \eqref{anelli} and using H\"older's inequality (recall $\kappa<q$) 
yields \eqref{compara}. \end{proof}

\section{A level-set estimate}
In this section, following \cite[Section 6]{min10}, where a level-set estimate was obtained for $Du$, we first derive a general level-set estimate, this time for $Da(Du)$, from which various a priori estimates in rearrangement invariant function spaces will follow.
\begin{proposition}\label{gammalevel}
Let $p>1$ and let $u$ be a weak
solution to \eqref{mainex} under assumptions \eqref{0bis} and \eqref{1.2}, and let $2\le\gamma_0\le 2+\sigma_1$, with $\sigma_1\equiv \sigma_1(n,p,L)$ as in \rif{launo}. If $B_R\Subset B_{2R}\subset \Omega$ are concentric balls and 
\eqn{lesse}
$$
\mathfrak{s}:=\frac1R 
\dashint_{B_{2R}}
(|a(Du)|+s^{p-1})\dx +\dashint_{B_{2R}}|\mu|\dx,
$$ 
then the level-set estimate 
\begin{flalign}
& |\{x\in B_{R}:|Da(Du)|>\tau\}|
\notag \\ &
\qquad  \le \frac{c|B_{2R}|\mathfrak{s}^{\gamma_0}}{\tau^{\gamma_0}}+
\frac{c}{\tau^{\gamma_0}}
\int_{B_{2R}\cap\{|\mu|\le\tau\}}|\mu|^{\gamma_0}\dx+
\frac{c}{\tau}
\int_{B_{2R}\cap\{|\mu|>\tau/2\}}|\mu|\dx  \label{gamma.level}
\end{flalign}
holds whenever $\tau>0$, for a constant $c\equiv c(n,p, L,\gamma_0)$.
\end{proposition}

\begin{proof} 
We set
\eqn{kappadelta}
$$
\kappa:=
\min\left\{p-1,\frac{(p-1)^2}{2}\right\},
\qquad
\delta:=\frac{\kappa}{p-1}
=\min\left\{1,\frac{p-1}{2}\right\}.
$$
Thus $0<\kappa\le p-1$ and $0<\delta\le1$. In the range $1<p\le 2-1/n$, this agrees with the definition of $\kappa$ in \eqref{ilkappa}, so that no ambiguity arises. The rest of the proof goes in two different steps and we can assume $B_{2R}\Subset \Omega$ by Remark \ref{sferetta}. 

{\em Step 1: The case $p > 2-1/n$}.   
Note that $\mathfrak s>0$ as $s>0$. In the rest of the proof we shorten $B=B_R$ with
$2B=B_{2R}\Subset\Omega$, while $c$ denotes a constant depending
only on $n,p,L,\gamma_0$ but independent of $s$. We shall give the proof in a way that makes it immediately usable for the case $p \leq 2-1/n$, that will be treated later on in Step 2.  
For every $\lambda>0$, let $v_\lambda$ and $g_\lambda$
be given by Proposition \ref{p.3.1}, and set
\eqn{basE}
$$
E_\lambda:=2B\cap\{u\ne v_\lambda\}.
$$
We recall that the construction gives (see \eqref{takesplace} and \eqref{0.17o})
$
g_\lambda=\mu$ and  $Da(Dv_\lambda)=Da(Du)$
a.e. in $2B\setminus E_\lambda$,
while
$
g_\lambda=\lambda\operatorname{sgn}(u-v_\lambda)$
a.e. in $E_\lambda.$ Therefore
\eqn{party}
$$
\int_{2B}|g_\lambda|\dx
=\int_{2B\setminus E_\lambda}|\mu|\dx
+\lambda|E_\lambda| \le\int_{2B}|\mu|\dx
$$
and, in particular,
$$
\int_{2B\setminus E_\lambda}|\mu|\dx+\lambda|E_\lambda|
\le
\int_{2B\setminus E_\lambda}|\mu|\dx
+\int_{E_\lambda}|\mu|\dx.
$$
Cancelling the common term, and 
splitting according to whether
$|\mu|\le\lambda/2$ or $|\mu|>\lambda/2$, we obtain
$$
\begin{aligned}
\lambda|E_\lambda| & \leq  \int_{E_\lambda}|\mu|\dx\le
\int_{E_\lambda\cap\{|\mu|\le\lambda/2\}}|\mu|\dx
+\int_{E_\lambda\cap\{|\mu|>\lambda/2\}}|\mu|\dx\\
&\le
\frac{\lambda}{2}
|E_\lambda\cap\{|\mu|\le\lambda/2\}|
+\int_{E_\lambda\cap\{|\mu|>\lambda/2\}}|\mu|\dx \notag \\ & \le
\frac{\lambda}{2}|E_\lambda|
+\int_{2B\cap\{|\mu|>\lambda/2\}}|\mu|\dx.
\end{aligned}
$$
Absorbing the first term on the right-hand side yields
\eqn{gamma.bad}
$$
|E_\lambda|
\le\frac2\lambda
\int_{2B\cap\{|\mu|>\lambda/2\}}|\mu|\dx.
$$
Finally, we estimate
\begin{eqnarray}
\int_{2B}|g_\lambda|^{\gamma_0}\dx
&=&\int_{2B\setminus E_\lambda}|\mu|^{\gamma_0}\dx
+\lambda^{\gamma_0}|E_\lambda|\nonumber \\
&\stackrel{\eqref{gamma.bad}}{\le}&
\int_{2B\cap\{|\mu|\le\lambda\}}|\mu|^{\gamma_0}\dx
+2\lambda^{\gamma_0-1}
\int_{2B\cap\{|\mu|>\lambda/2\}}|\mu|\dx. \label{gamma.g2}
\end{eqnarray}
Using \eqref{0.14} we have
$$
-\diver(a(Du)-a(Dv_\lambda))=\mu-g_\lambda
\qquad\mbox{in }2B.
$$
Moreover, \eqref{party} implies
\eqn{thisg}
$$
\int_{2B}|\mu-g_\lambda|\dx
\le2\int_{2B}|\mu|\dx.
$$
We next apply Proposition \ref{l.2.3} with $\mu_0=\mu-g_\lambda$. If $p\ge2$, this and \eqref{thisg} give
$$
\int_{2B}|Du-Dv_\lambda|^{p-1}\dx
\le cR\int_{2B}|\mu|\dx.
$$
If $2-1/n<p<2$, Proposition \ref{l.2.3} and again \eqref{thisg} give
$$
\int_{2B}|Du-Dv_\lambda|^{p-1}\dx
\le cR\int_{2B}|\mu|\dx +c
\left(R\int_{2B}|\mu|\dx\right)^{p-1}
\left(
\int_{2B}H_s(Du)^{\frac{p-1}{2}}\dx
\right)^{2-p}.
$$
On the other hand Young's inequality yields
\eqn{yyyy}
$$
\begin{aligned}
&
\left(R\int_{2B}|\mu|\dx\right)^{p-1}
\left(
\int_{2B}H_s(Du)^{\frac{p-1}{2}}\dx
\right)^{2-p}\\
&\qquad\le
(p-1)R\int_{2B}|\mu|\dx
+(2-p)\int_{2B}H_s(Du)^{\frac{p-1}{2}}\dx.
\end{aligned}
$$
Thus, in both cases,
\eqn{gamma.comp}
$$
\int_{2B}|Du-Dv_\lambda|^{p-1}\dx
\le
cR\int_{2B}|\mu|\dx
+c\int_{2B}H_s(Du)^{\frac{p-1}{2}}\dx.
$$
Using the growth assumption in \eqref{0bis}, \eqref{gamma.comp}, and \eqref{sati9}, we obtain
$$
\begin{aligned}
\int_{2B}(|a(Dv_\lambda)|+s^{p-1})\dx
&\le
c\int_{2B}(|Du|^{p-1}+s^{p-1})\dx
+c\int_{2B}|Du-Dv_\lambda|^{p-1}\dx\\
&\le
c\int_{2B}(|a(Du)|+s^{p-1})\dx
+cR\int_{2B}|\mu|\dx.
\end{aligned}
$$
Since $\kappa\le p-1$, H\"older's inequality and
\eqref{gamma.comp} give
\eqn{gamma.kappa.comparison}
$$
\left(
\dashint_{2B}|Du-Dv_\lambda|^\kappa\dx
\right)^{\frac{p-1}{\kappa}}
\le
cR\dashint_{2B}|\mu|\dx
+c\dashint_{2B}H_s(Du)^{\frac{p-1}{2}}\dx.
$$
Using the growth assumption \eqref{0bis}$_2$, $\delta(p-1)=\kappa$,
and again $\kappa\le p-1$, we obtain
\eqn{fludelta}
$$
\begin{aligned}
\left(
\dashint_{2B}
(|a(Dv_\lambda)|+s^{p-1})^\delta\dx
\right)^{1/\delta}
&\le
c\left(
\dashint_{2B}(|Dv_\lambda|+s)^\kappa\dx
\right)^{\frac{p-1}{\kappa}}\\
&\le
c\left(
\dashint_{2B}(|Du|+s)^\kappa\dx
\right)^{\frac{p-1}{\kappa}}\\
&\quad+
c\left(
\dashint_{2B}|Du-Dv_\lambda|^\kappa\dx
\right)^{\frac{p-1}{\kappa}}\\
&\le
c\dashint_{2B}(|a(Du)|+s^{p-1})\dx
+cR\dashint_{2B}|\mu|\dx\\
&\le cR\mathfrak{s},
\end{aligned}
$$
where we used \eqref{gamma.kappa.comparison} and \eqref{sati9} in the penultimate inequality and \eqref{lesse} in the last one. We can now apply Corollary~\ref{t.higher} to
$v_\lambda$, with exponent $\gamma_0$, $a_0=0$ and the exponent $\delta$
fixed above. Using \eqref{fludelta}, this yields
\eqn{predis}
$$
\begin{aligned}
\int_B|Da(Dv_\lambda)|^{\gamma_0}\dx
&\le \frac{c}{R^{\gamma_0+n(\gamma_0/\delta-1)}}
\left(
\int_{2B}(|a(Dv_\lambda)|+s^{p-1})^\delta\dx
\right)^{\gamma_0/\delta}\ +
c\int_{2B}|g_\lambda|^{\gamma_0}\dx\\
&\le c|B|\mathfrak{s}^{\gamma_0}+
c\int_{2B}|g_\lambda|^{\gamma_0}\dx\\
& \leq c|B|\mathfrak{s}^{\gamma_0} +c\int_{2B\cap\{|\mu|\le\lambda\}}|\mu|^{\gamma_0}\dx
+c\lambda^{\gamma_0-1}
\int_{2B\cap\{|\mu|>\lambda/2\}}|\mu|\dx.
\end{aligned}
$$
Note that in the last line we have used \eqref{gamma.g2}. 
For every $\tau>0$, recalling the definition of $E_\lambda$ in \eqref{basE} and using \eqref{0.17o} and Chebyshev's inequality we obtain
$$
\begin{aligned}
|\{x\in B:|Da(Du)|>\tau\}|
 &= |\{x\in B\cap E_\lambda :|Da(Du)|>\tau\}|+ |\{x\in B \setminus E_{\lambda}:|Da(Du)|>\tau\}|\\
 &= |\{x\in B\cap E_\lambda :|Da(Du)|>\tau\}|+ |\{x\in  B\setminus E_\lambda:|Da(Dv_{\lambda})|>\tau\}|\\
&\leq |E_\lambda|
+|\{x\in B:|Da(Dv_\lambda)|>\tau\}|\\
&\le
|E_\lambda|
+\frac1{\tau^{\gamma_0}}\int_B|Da(Dv_\lambda)|^{\gamma_0}\dx.
\end{aligned}
$$
Combining this estimate with \eqref{gamma.bad} and \eqref{predis},
and choosing $\lambda=\tau$ leads to 
\eqref{gamma.level}.

{\em Step 2: The case $1<p\leq 2-1/n$.}
Fix a cube $Q=Q_R$ such that $4Q=Q_{4R}\Subset\Omega$. 
The construction in Proposition \ref{p.3.1} applies
on cubes as well. Moreover, the corresponding version
of Corollary \ref{t.higher} follows by covering $Q$
with finitely many balls whose radii are comparable
to $R$ and whose doubles are compactly contained in $2Q$.
The constants in these statements have the same
dependence as in the corresponding statements on balls. This time we define
\eqn{lesseq}
$$
\mathfrak{s}_{4Q}:=
\frac1R\dashint_{4Q}(|a(Du)|+s^{p-1})\dx
+\dashint_{4Q}|\mu|\dx.
$$
For every $\lambda>0$, let
$v_\lambda\in u+W^{1,p}_0(2Q)$ and
$g_\lambda\in L^\infty(2Q)$ be given by
Proposition \ref{p.3.1}, and set
$
E_\lambda:=2Q\cap\{u\ne v_\lambda\}.
$
As in Step 1, we have
$
-\diver\,(a(Du)-a(Dv_\lambda))=\mu-g_\lambda$
in $2Q$. Moreover, enlarging the cubes on the right-hand side of \eqref{gamma.g2}, we have 
\eqn{gamma.g22}
$$
\int_{2Q}|g_\lambda|^{\gamma_0}\dx \le
\int_{4Q\cap\{|\mu|\le\lambda\}}|\mu|^{\gamma_0}\dx
+2\lambda^{\gamma_0-1}
\int_{4Q\cap\{|\mu|>\lambda/2\}}|\mu|\dx.
$$
We now apply Lemma \ref{l.comparison.singular},
with $\mu_0=\mu-g_\lambda$, thereby obtaining 
$$
\left(
\dashint_{2Q}|Du-Dv_\lambda|^\kappa\dx
\right)^{\frac{p-1}{\kappa}}
\le
cR\dashint_{4Q}|\mu|\dx +
c\left(R\dashint_{4Q}|\mu|\dx\right)^{p-1}
\left(
\dashint_{4Q}H_s(Du)^{\frac{p-1}{2}}\dx
\right)^{2-p}.
$$
Applying Young's inequality as in \eqref{yyyy} gives
$$
\left(
\dashint_{2Q}|Du-Dv_\lambda|^\kappa\dx
\right)^{\frac{p-1}{\kappa}}
\le
cR\dashint_{4Q}|\mu|\dx
+c\dashint_{4Q}H_s(Du)^{\frac{p-1}{2}}\dx.
$$
Applying the argument leading to \eqref{fludelta} with starting level $\mathfrak{s}_{4Q}$ in \eqref{lesseq} gives the following analogue of \eqref{predis}
$$
\begin{aligned}
\int_Q|Da(Dv_\lambda)|^{\gamma_0}\dx
&\le
c|Q|\mathfrak{s}_{4Q}^{\gamma_0}
+c\int_{2Q}|g_\lambda|^{\gamma_0}\dx \\ & \leq c|Q|\mathfrak{s}_{4Q}^{\gamma_0}+c\int_{4Q\cap\{|\mu|\le\lambda\}}|\mu|^{\gamma_0}\dx
+c\lambda^{\gamma_0-1}
\int_{4Q\cap\{|\mu|>\lambda/2\}}|\mu|\dx,
\end{aligned}
$$
where in the last line we have also used \eqref{gamma.g22}. We can now proceed exactly as in Step 1, thereby arriving at 
$$
|\{x\in Q:|Da(Du)|>\tau\}| \le \frac{c|4Q|\mathfrak{s}_{4Q}^{\gamma_0}}{\tau^{\gamma_0}}+
\frac{c}{\tau^{\gamma_0}}
\int_{4Q\cap\{|\mu|\le\tau\}}|\mu|^{\gamma_0}\dx+
\frac{c}{\tau}
\int_{4Q\cap\{|\mu|>\tau/2\}}|\mu|\dx,
$$
where $c\equiv c(n,p,L,\gamma_0)$. The above inequality now holds whenever $Q\Subset 4Q\Subset\Omega$ are cubes. 
Finally, in order to recover the full statement of Proposition \ref{gammalevel} and in particular to obtain \eqref{gamma.level}, cover $B_R$ by finitely many cubes
$Q_r(x_\ell)$, with $r=R/(8\sqrt n)$ and
$x_\ell\in B_R$, so that
$Q_{4r}(x_\ell)\subset B_{2R}$.
The number of cubes depends only on $n$, and their
starting levels are bounded by $c\mathfrak{s}$,
where $\mathfrak{s}$ is defined in \eqref{lesse}
for $B_R$.
Summing the preceding estimates at the same level
$\tau$ proves \eqref{gamma.level}.
\end{proof}

\section{Determining the threshold $\sigma_0(n,p,\Lambda)$ in Theorem \ref{teogamma}}
In this section we determine the threshold exponent $\sigma_0$ appearing in Theorem \ref{teogamma}. We first recall the following standard regularization result, for which we refer for instance to \cite{dfm23} and related references.
\begin{lemma}\label{lemmamollificazione}
Let $p>1$, and let $a$ satisfy \eqref{0}
with $s\ge0$ and $\Lambda\ge1$.
Fix, in terms of $n$ only, a nonnegative radial
mollifier $\phi\in C^\infty_{0}(B_1)$ such that
$\int_{B_1}\phi(y)\,{\rm d}y=1$ and 
$\phi>0$  in $B_{1/2}$. 
For $\varepsilon\in(0,1)$, set
$
\phi_\varepsilon(z):=\varepsilon^{-n}\phi(z/\varepsilon)$
and 
$$
s_\varepsilon:=s+\varepsilon, \qquad 
a_\varepsilon:=a*\phi_\varepsilon.
$$
Then $a_\varepsilon\in
C^\infty(\mathbb R^n;\mathbb R^n)$ and there exists $\tilde c(n,p)\geq 1$
such that
\eqn{a.mollification.structure}
$$
\begin{cases}
\displaystyle
|a_\varepsilon(z)|
+|\partial a_\varepsilon(z)|\sqrt{H_{s_\varepsilon}(z)}
\le
 \tilde c \Lambda 
H_{s_\varepsilon}(z)^{\frac{p-1}{2}}
\\[2mm]
\displaystyle
 \langle\partial a_\varepsilon(z)\xi,\xi\rangle
\ge 
\frac{1}{\tilde c \Lambda} H_{s_\varepsilon}(z)^{\frac{p-2}{2}}|\xi|^2
\end{cases}
$$
for every $z,\xi\in\mathbb R^n$.
In particular, the fields $a_\varepsilon$ satisfy
\eqref{0bis} with $s_\varepsilon>0$ in place of $s$
and a structural constant independent of
$\varepsilon$ and $s$.
Moreover, as $\varepsilon\to0$,
$$
\begin{aligned}
a_\varepsilon&\to a
&&\mbox{locally uniformly in }\mathbb R^n,
\\
\partial a_\varepsilon&\to\partial a
&&\mbox{locally uniformly in }\mathbb R^n\setminus\{0\}.
\end{aligned}
$$
Finally, for every bounded open set
$U\subset\mathbb R^n$ and every $w\in W^{1,p}(U)$,
\eqn{party2}
$$
a_\varepsilon(Dw)\to a(Dw)
\qquad\mbox{strongly in }L^{\frac{p}{p-1}}(U;\mathbb R^n). 
$$
\end{lemma}
The occurrence of \rif{a.mollification.structure} leads to define the following uniform structural constant 
\eqn{lambdone}
$$ L_0\equiv  L_0(n,p,\Lambda)  :=  \tilde c(n,p)\Lambda \geq \Lambda, $$ 
so that the vector fields $a_\eps$ considered in Lemma \ref{lemmamollificazione} satisfy assumptions $\texttt{A}(s_\eps, L_0)$ for every $\eps \in (0,1)$. 
We next look at Corollary \ref{t.higher} and look at the function $\sigma_1$ defined in \rif{launo}. We set 
\eqn{lazero}
$$
\sigma_0\equiv \sigma_0(n,p,\Lambda):=\sigma_1(n,p, L_0(n,p,\Lambda)),
$$
where $L_0$ is the structural constant appearing in \rif{lambdone}. Consequently, Corollary \ref{t.higher} applies for every
$2\le\gamma\le 2+\sigma_0$ to every local weak solution
$\tilde u\in W^{1,p}_{\loc}(\Omega)$ of
$-\diver\,a_\varepsilon(D\tilde u)=\mu$
with $\mu\in L^\infty_{\loc}(\Omega)$, while the constants in these estimates are independent of $\eps$.

\section{Estimates in Lebesgue and Lorentz spaces, when $\gamma >1$}\label{generale}
Here the main result is Theorem \ref{teogammagen}, which admits Theorem \ref{teogamma} as a special case. The proof proceeds in two stages: a priori estimates for more regular solutions in Proposition \ref{gammaprop}, and then approximation. This scheme will be followed also in the subsequent sections. 
\begin{theorem}\label{teogammagen}
Let 
$$p>2-1/n, \quad 1<\gamma<2+\sigma_0, \quad 0<q\leq \infty,$$ where $\sigma_0$ has been defined in \eqref{lazero}, and let $a$ satisfy \eqref{0}. Let $u$ be a SOLA to \eqref{mainex} in the sense of
Definition \ref{defisola}, with $\mu\in L(\gamma, q)$, locally. 
Then
\eqn{stimalorentz}
$$
\frac{\|Da(Du)\|_{L(\gamma,q)(B_R)}}{|B_R|^{1/\gamma}}
\le
\frac cR
\dashint_{B_{2R}}(|a(Du)|+s^{p-1})\dx
+c\frac{\|\mu\|_{L(\gamma,q)(B_{2R})}}{|B_{2R}|^{1/\gamma}}
$$
holds whenever $B_R\Subset B_{2R}\subset \Omega$ are concentric balls, where $c\equiv c(n,p,\Lambda,\gamma,q)$. When instead $1<p\leq 2-1/n$ and $u$ is a SOLA 
in the sense of Definition \ref{solasingolare},
the flux $a(D_{\mathrm{ap}}u)$ is weakly differentiable,
and estimate \eqref{stimalorentz} continues to hold
with $a(D_{\mathrm{ap}}u)$ in place of $a(Du)$.
\end{theorem}
We start with an a priori estimate valid for more regular solutions to more regular problems, and keep the notation introduced in \rif{a.mollification.structure} in mind. 
\begin{proposition}\label{gammaprop}
Let $p>1$, $1<\gamma<2+\sigma_0$ and $0<q\le\infty$, where $\sigma_0$ has been defined in \eqref{lazero}, and let
$u\in W^{1,p}_{\loc}(\Omega)$ be a weak solution to \eqref{mainex} under
assumptions $\textnormal{\texttt{A}}(s_\eps, L_0)$ in \eqref{0bis} with $L_0$ in \eqref{lambdone}, $s_\eps=s+\eps$, $s\geq 0$, $\eps\in (0,1)$, $a\in C^1(\mathbb R^n;\mathbb R^n)$ and $\mu\in L^{\infty}_{\loc}(\Omega)$.
Then 
\eqn{stimalorentz22}
$$
\frac{\|Da(Du)\|_{L(\gamma,q)(B_R)}}{|B_R|^{1/\gamma}}
\le
\frac cR
\dashint_{B_{2R}}(|a(Du)|+s_{\eps}^{p-1})\dx
+c\frac{\|\mu\|_{L(\gamma,q)(B_{2R})}}{|B_{2R}|^{1/\gamma}}
$$
holds whenever $B_R\Subset B_{2R}\subset \Omega$ are concentric balls, where $c\equiv c(n,p,\Lambda,\gamma,q)$. The estimate also holds on concentric cubes $Q_R\Subset Q_{2R}\subset \Omega$. 
\end{proposition}
\begin{proof} The proof rests on the use of Proposition \ref{gammalevel}, which we apply with the choices $\gamma_0=2+\sigma_0$, $s\equiv s_{\eps}$ and $L\equiv L_0$. We derive the Lorentz estimates by a dyadic decomposition
following the level-set summation approach, extending the one 
used in \cite[Section 6.1, proof of Theorem 11, Step 3]{min10}. 
We shorten $B=B_R$ and $2B=B_{2R}$, and let
$\mathfrak{s}>0$ be defined in \eqref{lesse} (with $s\equiv s_\eps$ as considered here).
For $\tau>0$, we shall use the following abbreviations:
$$
\begin{aligned}
\mathbf I_{a}(\tau) &:=
\tau^\gamma|\{x\in B:|Da(Du)|>\tau\}|, \quad 
\mathbf I_{\mu}(\tau):=
\tau^\gamma|\{x\in2B:|\mu|>\tau\}|,\\
\mathbf I_{0}(\tau) &:=
|2B|\min\{\tau^\gamma,
\mathfrak{s}^{\gamma_0}\tau^{\gamma-\gamma_0}\},
\end{aligned}
$$
so that, recalling \eqref{lorentz.def}, 
\eqn{tieniconto}
$$
\|Da(Du)\|_{L(\gamma,q)(B)}^q
=
\gamma\int_0^\infty
\mathbf I_{a}(\tau)^{q/\gamma}
\frac{{\rm d}\tau}{\tau}, \qquad 
\|\mu\|_{L(\gamma,q)(2B)}^q
=
\gamma\int_0^\infty
\mathbf I_{\mu}(\tau)^{q/\gamma}
\frac{{\rm d}\tau}{\tau}
$$
hold when $q<\infty$. We first concentrate on this case and then later we treat the case $q=\infty$. 
Combining \eqref{gamma.level} at the upper exponent $\gamma_0$ with the
trivial bound
$
|\{x\in B:|Da(Du)|>\tau\}|\le|B|
$
for $0<\tau\le\mathfrak{s}$, we obtain
$$
\begin{aligned}
\mathbf I_{a}(\tau)
&\le c\mathbf I_{0}(\tau)
+c\tau^{\gamma-\gamma_0}
\int_{2B\cap\{|\mu|\le\tau\}}|\mu|^{\gamma_0}\dx +
c\tau^{\gamma-1}
\int_{2B\cap\{|\mu|>\tau/2\}}|\mu|\dx. 
\end{aligned}
$$
We estimate the last two terms as follows
$$
\begin{aligned}
\tau^{\gamma-\gamma_0}
\int_{2B\cap\{|\mu|\le\tau\}}|\mu|^{\gamma_0}\dx
&\le
\tau^\gamma\sum_{j=0}^\infty
2^{-j\gamma_0}
|\{x\in2B:|\mu|>2^{-j-1}\tau\}|\\
&=
2^\gamma\sum_{j=0}^\infty
2^{-j(\gamma_0-\gamma)}\mathbf I_{\mu}(2^{-j-1}\tau), 
\end{aligned}
$$
and 
$$
\begin{aligned}
\tau^{\gamma-1}
\int_{2B\cap\{|\mu|>\tau/2\}}|\mu|\dx
&\le
\tau^\gamma\sum_{j=0}^\infty
2^j
|\{x\in2B:|\mu|>2^{j-1}\tau\}|\\
&=
2^\gamma\sum_{j=0}^\infty
2^{-j(\gamma-1)}\mathbf I_{\mu}(2^{j-1}\tau).
\end{aligned}
$$
Combining the content of the last three displays yields 
\eqn{lorentz.level}
$$
\mathbf I_{a}(\tau)
\le c\mathbf I_{0}(\tau)
+c\sum_{j=0}^\infty
2^{-j(\gamma_0-\gamma)}\mathbf I_{\mu}(2^{-j-1}\tau) +
c\sum_{j=0}^\infty
2^{-j(\gamma-1)}\mathbf I_{\mu}(2^{j-1}\tau)=:cS(\tau).
$$
In the following we shall use that, for every $k \in \mathbb Z$, 
\eqn{dilation}
$$
\int_0^\infty
\mathbf I_{\mu}(2^k\tau)^{q/\gamma}
\frac{{\rm d}\tau}{\tau}
=
\int_0^\infty
\mathbf I_{\mu}(t)^{q/\gamma}
\frac{{\rm d}t}{t},
$$
which is a consequence of the invariance of the Haar measure ${\rm d}\tau/\tau$ with respect to dilations. 
For every integer $m\ge0$, we define
\eqn{smsm}
$$
S_m(\tau):=\mathbf I_{0}(\tau)
+\sum_{j=0}^{m}
2^{-j(\gamma_0-\gamma)}\mathbf I_{\mu}(2^{-j-1}\tau)+\sum_{j=0}^{m}
2^{-j(\gamma-1)}\mathbf I_{\mu}(2^{j-1}\tau).
$$
As 
$
S_m(\tau)\uparrow S(\tau), 
$
the monotone convergence theorem gives
\eqn{monotona}
$$
\int_0^\infty\mathbf I_{a}(\tau)^{q/\gamma}
\frac{{\rm d}\tau}{\tau}
\le
c^{q/\gamma}\int_0^\infty S(\tau)^{q/\gamma}
\frac{{\rm d}\tau}{\tau}=
c^{q/\gamma}\lim_{m\to\infty}
\int_0^\infty S_m(\tau)^{q/\gamma}
\frac{{\rm d}\tau}{\tau}.
$$
It is therefore sufficient to find uniform bounds for the integrals involving $S_m$. 
Suppose first that $\gamma \leq q < \infty$. 
Applying Minkowski's inequality (we are considering finite sums here) and using \eqref{dilation} gives
$$
\begin{aligned}
\left(
\int_0^\infty S_m(\tau)^{q/\gamma}
\frac{{\rm d}\tau}{\tau}
\right)^{\gamma/q}
&\leq 
\left(
\int_0^\infty\mathbf I_{0}(\tau)^{q/\gamma}
\frac{{\rm d}\tau}{\tau}
\right)^{\gamma/q}\\
&\quad+
\left(
\sum_{j=0}^{m}2^{-j(\gamma_0-\gamma)}
+\sum_{j=0}^{m}2^{-j(\gamma-1)}
\right)
\left(
\int_0^\infty\mathbf I_{\mu}(\tau)^{q/\gamma}
\frac{{\rm d}\tau}{\tau}
\right)^{\gamma/q}.
\end{aligned}
$$
Since $1<\gamma<\gamma_0$, both geometric sums are bounded
independently of $m$. Raising the preceding inequality
to the power $q/\gamma$, letting $m\to\infty$, and
using \eqref{monotona}, we obtain
\eqn{ottenuta}
$$
\int_0^\infty\mathbf I_{a}(\tau)^{q/\gamma}
\frac{{\rm d}\tau}{\tau}
\le
c\int_0^\infty\mathbf I_{0}(\tau)^{q/\gamma}
\frac{{\rm d}\tau}{\tau}
+c\int_0^\infty\mathbf I_{\mu}(\tau)^{q/\gamma}
\frac{{\rm d}\tau}{\tau},
$$
where $c\equiv c(n,p,\Lambda,\gamma,q)$. If instead $0<q/\gamma<1$, subadditivity in \eqref{smsm} gives
$$
S_m(\tau)^{q/\gamma} \le \mathbf I_{0}(\tau)^{q/\gamma}
+\sum_{j=0}^{m}
2^{-j(\gamma_0-\gamma)q/\gamma}
\mathbf I_{\mu}(2^{-j-1}\tau)^{q/\gamma}+
\sum_{j=0}^{m}
2^{-j(\gamma-1)q/\gamma}
\mathbf I_{\mu}(2^{j-1}\tau)^{q/\gamma}.
$$
Again integrating the last inequality, using \eqref{dilation} and finally letting $m\to \infty$ leads to \eqref{ottenuta} also in this case. Observing that 
$$
\gamma\int_0^\infty
\mathbf I_{0}(\tau)^{q/\gamma}
\frac{{\rm d}\tau}{\tau}
=
\frac{\gamma_0\gamma}{(\gamma_0-\gamma)q}
|2B|^{q/\gamma}\mathfrak{s}^q
$$
and recalling \eqref{tieniconto}, inequality \eqref{ottenuta} gives 
\eqn{thisgives}
$$
\|Da(Du)\|_{L(\gamma,q)(B)}^q
\le
c|2B|^{q/\gamma}\mathfrak{s}^q
+c\|\mu\|_{L(\gamma,q)(2B)}^q.
$$
Finally, the embedding
$L(\gamma,q)(2B)\hookrightarrow L^1(2B)$ (recall $\gamma >1$) gives
$$
\dashint_{2B}|\mu|\dx
\lesssim_{\gamma,q} 
\frac{\|\mu\|_{L(\gamma,q)(2B)}}{|2B|^{1/\gamma}}.
$$
Inserting this bound into the definition of
$\mathfrak{s}$ in \eqref{lesse}, and the resulting inequality in \eqref{thisgives}, finally yields \eqref{stimalorentz22} in the case $q<\infty$.  We now treat the case $q=\infty$, where we directly use the elementary inequality
$$
\sup_{\tau>0}\sum_{j=0}^\infty f_j(\tau)
\le
\sum_{j=0}^\infty\sup_{t>0}f_j(t),
$$
valid for nonnegative functions $f_j$. We have 
$$
\begin{aligned}
\sup_{\tau>0}
\sum_{j=0}^\infty
2^{-j(\gamma_0-\gamma)}\mathbf I_{\mu}(2^{-j-1}\tau)
&\le
\sum_{j=0}^\infty
2^{-j(\gamma_0-\gamma)}
\sup_{\tau>0}\mathbf I_{\mu}(2^{-j-1}\tau)\\
&=
\sum_{j=0}^\infty2^{-j(\gamma_0-\gamma)} 
\sup_{\tau>0}\mathbf I_{\mu}(\tau)\stackrel{1<\gamma<\gamma_0}{=}c(\gamma,\gamma_0)\sup_{\tau>0}\mathbf I_{\mu}(\tau).
\end{aligned}
$$
Similarly,
$$
\begin{aligned}
\sup_{\tau>0}
\sum_{j=0}^\infty
2^{-j(\gamma-1)}\mathbf I_{\mu}(2^{j-1}\tau)
&\le
\sum_{j=0}^\infty
2^{-j(\gamma-1)}
\sup_{\tau>0}\mathbf I_{\mu}(2^{j-1}\tau)\\
&=
\sum_{j=0}^\infty2^{-j(\gamma-1)}
\sup_{\tau>0}\mathbf I_{\mu}(\tau)\stackrel{1<\gamma<\gamma_0}{=}c(\gamma )\sup_{\tau>0}\mathbf I_{\mu}(\tau).
\end{aligned}
$$
Moreover, by the definition of $\mathbf{I}_0$,
$
\sup_{\tau>0}\mathbf I_{0}(\tau)
=|2B|\mathfrak{s}^\gamma.
$ Using this last information, 
taking the supremum in \eqref{lorentz.level}, 
recalling the definition in \eqref{marc} 
 and 
taking the power $1/\gamma$, we obtain
$$
\|Da(Du)\|_{L(\gamma,\infty)(B)}
\le
c|2B|^{1/\gamma}\mathfrak{s}
+c\|\mu\|_{L(\gamma,\infty)(2B)}.
$$
The embedding
$L(\gamma,\infty)(2B)\hookrightarrow L^1(2B)$,
together with the definition of $\mathfrak{s}$,
then yields \eqref{stimalorentz22}, exactly as in the
case $q<\infty$. The estimate on cubes follows by covering $Q_R$ with finitely
many balls of radii comparable to $R$ whose doubles are contained
in $Q_{2R}$, and using the quasi-triangle inequality in $L(\gamma,q)$.
\end{proof}

\begin{proof}[Proof of Theorem \ref{teogammagen}]
We divide the proof into two steps according to whether \eqref{thebound} holds. 

{\em Step 1. The case $p>2-1/n$.} We fix $B_{2R}\Subset \Omega$ (recall Remark \ref{sferetta}). Let $\{\bar u_i\}$ and $\{\bar\mu_i\}$ be the approximating
sequences provided by Definition \ref{defisola}, so that
$$
\bar u_i\in W^{1,p}(B_{2R}), \quad 
\mu\in L(\gamma,q)(B_{2R}), \quad \bar\mu_i\to\mu \quad 
\mbox{strongly in $L^1(B_{2R})$}. 
$$
To proceed, we set 
\eqn{troncate}
$$
\mu_i:=\max\{-i,\min\{\mu,i\}\},
$$
so that each $\mu_i$ is bounded. 
Since $|\mu_i|\le|\mu|$ and $\mu_i\to\mu$ almost everywhere,
dominated convergence gives $\mu_i\to\mu$ strongly in $L^1(B_{2R})$.
Consequently,
\eqn{convy-}
$$
\bar\mu_i-\mu_i\to0\qquad\mbox{strongly in }L^1(B_{2R}).
$$
Moreover, by the definition of the Lorentz norm in terms of level sets,
\eqn{lorentzotronc}
$$
\|\mu_i\|_{L(\gamma,q)(B_{2R})}
\le \|\mu\|_{L(\gamma,q)(B_{2R})}
\qquad\mbox{for every }0<q\le\infty .
$$We further define 
$u_i\in\bar u_i+W^{1,p}_0(B_{2R})$ as the unique weak
solution to
$$
\begin{cases}
\displaystyle
\ -\diver\,a(Du_i)=\mu_i\quad &\mbox{in} \ \ B_{2R}\\
\displaystyle
\ u_i=\bar u_i\quad &\mbox{on} \ \ \partial B_{2R}.
\end{cases}
$$
Existence and uniqueness follow from standard monotonicity
methods. The above definitions imply $$-\diver\,(a(D\bar{u}_i)-a(Du_i)) =\bar\mu_i-\mu_i,$$ so that  
applying Proposition \ref{l.2.3} (where we check \rif{0bis} with $s$ coming from \rif{0} and  $L\equiv \Lambda$) with the obvious choice of $\bar{u}_i$ and $u_i$, and with $\mu_0=\bar\mu_i-\mu_i$,  gives
$$
\lim_{i}\int_{B_{2R}}|D\bar u_i-Du_i|^{p-1}\dx=0. 
$$
Indeed, this follows from \eqref{convy-} and the uniform bound on
$\int_{B_{2R}} H_s(D\bar u_i)^{(p-1)/2}\dx$ given by \eqref{sola.conv}. 
Consequently, \eqref{sola.conv}, continuity and growth properties 
of $a$ in \eqref{0} imply
\eqn{ragione}
$$
a(Du_i)\to a(Du)
\qquad\mbox{strongly in }L^1(B_{2R};\mathbb R^n).
$$
We now regularize the vector field.
Let $\varepsilon_j\downarrow0$, with
$\varepsilon_j\in(0,1)$, and let
\eqn{approssima2}
$$
a_j:=a_{\varepsilon_j},
\qquad s_j:=s+\varepsilon_j
$$
be given by Lemma \ref{lemmamollificazione}. Note that such vector fields satisfy assumptions $\texttt{A}(s_{j},L_0)$ in \rif{0bis} for every $j\in \mathbb N$, where $L_0\equiv L_0(n,p,\Lambda)$ has been defined in \rif{lambdone}.  
Next, for every $i\in\mathbb N$, we define
$u_{i,j}\in u_i+W^{1,p}_0(B_{2R})$ as the unique weak
solution to the Dirichlet problem
\eqn{solutio}
$$
\begin{cases}
\, -\diver\,a_j(Du_{i,j})=\mu_i & \mbox{in }B_{2R}\\
\, u_{i,j}=u_i & \mbox{on }\partial B_{2R}.
\end{cases}
$$
Existence and uniqueness follow from standard monotonicity
methods. Testing the weak formulation of \eqref{solutio}
with $u_{i,j}-u_i$ and using
\eqref{a.mollification.structure}, that is $\texttt{A}(s_{j},L_0)$ in \rif{0bis}, easily yields
\eqn{conv0}
$$
\sup_j\int_{B_{2R}}|Du_{i,j}|^p\dx<\infty,
$$
where the bound may depend on $i$.
By \eqref{party2} we have that 
$$a_j(Du_i)\to_{j\to \infty} a(Du_i)\quad \mbox{strongly in
$L^{p/(p-1)}(B_{2R};\mathbb R^n)$}
$$ for every $i\in \mathbb N$. Subtracting the equations for $u_{i,j}$ and $u_i$
and testing with $u_{i,j}-u_i$, we therefore obtain
$$
\begin{aligned}
&\int_{B_{2R}}
\langle
a_j(Du_{i,j})-a_j(Du_i),
Du_{i,j}-Du_i
\rangle\dx\\
&\qquad=
\int_{B_{2R}}
\langle
a(Du_i)-a_j(Du_i),
Du_{i,j}-Du_i
\rangle\dx
\to0.
\end{aligned}
$$
Thanks to \eqref{a.mollification.structure}, we can apply
\eqref{diff-a3} with $L\equiv L_0$ to the vector fields $a_j$.
The preceding display therefore implies
\eqn{conv1}
$$
\int_{B_{2R}}
(|Du_{i,j}|^2+|Du_i|^2+s_j^2)^{\frac{p-2}{2}}
|Du_{i,j}-Du_i|^2\dx
\to0,
$$
which, by \eqref{sopradue}, yields
\eqn{conv2}
$$
\int_{B_{2R}}|Du_{i,j}-Du_i|^p\dx\to_{j\to \infty}0.
$$
This is immediate when $p\ge2$.
When $1<p<2$, we use H\"older's inequality with conjugate
exponents $2/p$ and $2/(2-p)$ as follows:
$$
\begin{aligned}
\int_{B_{2R}}|Du_{i,j}-Du_i|^p\dx
&=
\int_{B_{2R}}
\left[
(|Du_{i,j}|^2+|Du_i|^2+s_j^2)^{\frac{p-2}{2}}
|Du_{i,j}-Du_i|^2
\right]^{p/2}\\
&\qquad\times
(|Du_{i,j}|^2+|Du_i|^2+s_j^2)^{\frac{p(2-p)}4}\dx\\
&\le
\left(\int_{B_{2R}}(|Du_{i,j}|^2+|Du_i|^2+s_j^2)^{\frac{p-2}{2}}|Du_{i,j}-Du_i|^2\dx\right)^{p/2}\\
&\qquad\times
\left(\int_{B_{2R}}(|Du_{i,j}|^2+|Du_i|^2+s_j^2)^{p/2}\dx\right)^{1-p/2}.
\end{aligned}
$$
At this stage \eqref{conv2} follows from \eqref{conv1}
and the uniform bound in \eqref{conv0}.
Finally, since $u_{i,j}-u_i\in W^{1,p}_0(B_{2R})$,
Poincar\'e's inequality yields
\eqn{approssima3}
$$
u_{i,j}\to_{j\to \infty} u_i
\qquad\mbox{strongly in }W^{1,p}(B_{2R}).
$$
The local uniform convergence of $a_j$ to $a$,
the growth assumptions in
\eqref{a.mollification.structure}, and a well-known variant of Lebesgue dominated convergence theorem give
\eqn{approssima4}
$$
a_j(Du_{i,j})\to a(Du_i)
\qquad\mbox{strongly in }
L^{p/(p-1)}(B_{2R};\mathbb R^n).
$$
Applying Proposition \ref{gammaprop} to $u_{i,j}$ on $B_R$ we obtain
$$
\begin{aligned}
\frac{
\|Da_j(Du_{i,j})\|_{L(\gamma,q)(B_{R})}
}{|B_R|^{1/\gamma}}
&\le
\frac cR
\dashint_{B_{2R}}
(|a_j(Du_{i,j})|+s_j^{p-1})\dx +
c\frac{\|\mu_i\|_{L(\gamma,q)(B_{2R})}}{|B_{2R}|^{1/\gamma}},
\end{aligned}
$$
where $c\equiv c(n,p,\Lambda,\gamma,q)$ is independent
of $i,j$ and $s$.
For fixed $i$, \eqref{approssima4}, the embedding
$L(\gamma,q)(B_{R})\hookrightarrow L^t(B_{R})$ for any $1<t<\gamma$,
and Poincar\'e's inequality imply that the sequence 
$\{a_j(Du_{i,j})\}_j$ is bounded in
$W^{1,t}(B_{R};\mathbb R^n)$.
By weak compactness and again \eqref{approssima4},
its weak limit is $a(Du_i)$.
In particular, passing to a not relabelled subsequence, depending on the fixed index $i$, we have 
$
Da_j(Du_{i,j})\rightharpoonup Da(Du_i)$
weakly in $L^t(B_{R};\mathbb R^{n\times n})$ as $j\to \infty$. 
Passing to the limit as $j\to\infty$ by
\eqref{lorenzolower}, we obtain
\eqn{gamma.est.i}
$$
\begin{aligned}
\frac{
\|Da(Du_i)\|_{L(\gamma,q)(B_{R})}
}{|B_{R}|^{1/\gamma}}
&\le
\frac cR
\dashint_{B_{2R}}
(|a(Du_i)|+s^{p-1})\dx +
c\frac{\|\mu_i\|_{L(\gamma,q)(B_{2R})}}{|B_{2R}|^{1/\gamma}}.
\end{aligned}
$$
Notice that the argument from \eqref{approssima2} to
\eqref{gamma.est.i} applies for every $p>1$ to any
$u_i\in W^{1,p}(B_{2R})$ solving the equation with
bounded datum $\mu_i$. It does not use the convergence
of the sequence indexed by $i$. We shall use this
observation in the singular case below. We finally let $i\to\infty$.
The strong convergence of $a(Du_i)$ in
$L^1(B_{2R};\mathbb R^n)$ and \eqref{lorentzotronc}
make the right-hand side of \eqref{gamma.est.i}
uniformly bounded. 
Using the embedding into $L^t$ and Poincar\'e's
inequality once more, we conclude that
$\{a(Du_i)\}_i$ is bounded in
$W^{1,t}(B_R;\mathbb R^n)$. Therefore, again up to subsequences, we have 
$a(Du_i) \rightharpoonup  a(Du)$ in $W^{1,t}(B_R;\mathbb R^n)$. Note that we have used \eqref{ragione} to identify  
the weak limit. Hence
$
a(Du)\in W^{1,t}(B_R;\mathbb R^n)
$. 
Applying \eqref{lorenzolower} once more yields \eqref{stimalorentz}. 

{\em Step 2. The case $1< p\leq 2-1/n$.} First, observe that it suffices to prove the following version of estimate \eqref{stimalorentz}, which is supported on concentric cubes $Q_R\Subset Q_{8R}\Subset \Omega$:
\eqn{conclusione}
$$
\frac{\|Da(D_{\mathrm{ap}}u)\|_{L(\gamma,q)(Q_R)}}{|Q_R|^{1/\gamma}}
\le
\frac cR\dashint_{Q_{2R}}(|a(D_{\mathrm{ap}}u)|+s^{p-1})\dx
+c\frac{\|\mu\|_{L(\gamma,q)(Q_{8R})}}{|Q_{8R}|^{1/\gamma}}.
$$
Eventually, the estimate on balls follows by a standard covering argument (see end of the proof of Proposition \ref{gammalevel}). 
Let $\{\bar u_i\}$ and
$\{\bar\mu_i\}$ be given by Definition \ref{solasingolare} and fix $Q_{8R}\Subset\Omega$. Let $u_i\in\bar u_i+W^{1,p}_0(Q_{4R})$ solve
$
-\diver\,a(Du_i)=\mu_i$ in $Q_{4R}.$
Applying Lemma \ref{l.comparison.singular} with $L\equiv \Lambda$, $2R$ in place
of $R$ and $\mu_0=\bar\mu_i-\mu_i$, we obtain
$$
\int_{Q_{4R}}|D\bar u_i-Du_i|^\kappa\dx\to0
$$
with $\kappa$ as in \eqref{ilkappa} and $\delta=(p-1)/2$. Using \eqref{solasingulare} and $\kappa<p-1$,
we obtain
\eqn{sottosotto}
$$
\int_{Q_{4R}}|Du_i-D_{\mathrm{ap}}u|^\kappa\dx\to0.
$$
The growth assumptions \eqref{0} of $a$,
together with $\delta(p-1)=\kappa$, imply
\eqn{gammastima1}
$$
\begin{cases}
a(Du_i)\to a(D_{\mathrm{ap}}u)
\qquad\mbox{in measure on }Q_{4R}\\[5pt]
\displaystyle 
\sup_i  \, \dashint_{Q_{4R}}(|a(Du_i)|+s^{p-1})^\delta\dx <\infty.
\end{cases}
$$
We next upgrade \eqref{gammastima1}$_1$ to an $L^1$-convergence on smaller cubes. For this, as remarked in Step 1, we notice that \eqref{gamma.est.i} holds with balls replaced by cubes. Moreover, given the definition of $u_i$ (now defined on $Q_{4R}$) we have that 
\eqn{gammastima}
$$
\begin{aligned}
\frac{
\|Da(Du_i)\|_{L(\gamma,q)(Q_{r})}
}{|Q_{r}|^{1/\gamma}}
&\le
\frac cr
\dashint_{Q_{2r}}
(|a(Du_i)|+s^{p-1})\dx +
c\frac{\|\mu_i\|_{L(\gamma,q)(Q_{2r})}}{|Q_{2r}|^{1/\gamma}}
\end{aligned}
$$
whenever $Q_{2r}\equiv Q_{2r}(\tilde x)\subset Q_{4R}$ is a cube (this time the former cube is not necessarily concentric with the latter). 
All this holds whenever $1<\gamma<2+\sigma_0$ and $q>0$, and therefore, if we take $t:=(1+\gamma)/2 \in (1,\gamma)$, recalling that $L(t,t)\equiv L^t$, we obtain 
\eqn{gammastima22}
$$
\begin{aligned}
\left(
\dashint_{Q_{r}}|Da(Du_i)|^t\dx
\right)^{1/t}
&\le
\frac cr \dashint_{Q_{2r}}(|a(Du_i)|+s^{p-1})\dx+
c\left(
\dashint_{Q_{2r}}|\mu_i|^t\dx
\right)^{1/t}.
\end{aligned}
$$
By Poincar\'e's inequality on $Q_r$ and the preceding estimate,
we have
$$
\begin{aligned}
\left(
\dashint_{Q_r}(|a(Du_i)|+s^{p-1})^t\dx
\right)^{1/t}
&\le
c\dashint_{Q_r}(|a(Du_i)|+s^{p-1})\dx
+cr\left(
\dashint_{Q_r}|Da(Du_i)|^t\dx
\right)^{1/t}\\
&\le
c\dashint_{Q_{2r}}(|a(Du_i)|+s^{p-1})\dx
+cR\left(
\dashint_{Q_{2r}}|\mu_i|^t\dx
\right)^{1/t}
\end{aligned}
$$
for every cube $Q_{2r}\Subset Q_{4R}$.
Applying Lemma \ref{giustino}, taking $\delta=(p-1)/2$ and $g=R^t|\mu_i|^t$, we find 
$$
\left(
\dashint_{Q_{2R}}(|a(Du_i)|+s^{p-1})^t\dx
\right)^{1/t} \le
c\left(
\dashint_{Q_{4R}}(|a(Du_i)|+s^{p-1})^\delta\dx
\right)^{1/\delta} +cR\left(\dashint_{Q_{4R}}|\mu_i|^t\dx\right)^{1/t}.
$$
The first term on the right-hand side is uniformly bounded
in $i$ by \eqref{gammastima1}$_2$. As for the second term,
$t<\gamma$ gives $\mu\in L^t(Q_{8R})$.
By \eqref{troncate} we have 
\eqn{rabbica}
$$
\|\mu_i\|_{L^t(Q_{4R})}\le\|\mu\|_{L^t(Q_{8R})},
\qquad
\|\mu_i\|_{L(\gamma,q)(Q_{2R})}
\le c\|\mu\|_{L(\gamma,q)(Q_{8R})}.
$$
We therefore infer that the sequence 
$
a(Du_i)$
 is bounded in $L^t(Q_{2R};\er^n)$.  
Since $t>1$, by equintegrability the convergence in measure in \eqref{gammastima1}$_1$
upgrades to 
strong convergence in $L^1(Q_{2R})$. 
Applying \eqref{gammastima22} with $r=R$ 
yields 
$
\sup_i\|a(Du_i)\|_{W^{1,t}(Q_R;\er^n)}<\infty.
$
By compactness, up to not relabelled subsequences, we therefore conclude with 
\eqn{ledue}
$$
\begin{cases}
a(Du_i)\to a(D_{\mathrm{ap}}u)& 
\quad\mbox{strongly in }\, L^1(Q_{2R};\er^n)\\[4pt]
Da(Du_i)\rightharpoonup Da(D_{\mathrm{ap}}u)& 
\quad\mbox{weakly in}\, L^t(Q_{R};\er^{n\times n}). 
\end{cases}
$$
We can now pass to the limit in \eqref{gammastima} with $r=R$.
Using \eqref{lorenzolower} and \eqref{ledue}$_2$  for the left-hand side, and \eqref{rabbica} and \eqref{ledue}$_1$ for the right-hand one, we obtain \eqref{conclusione}. Finally, the estimate on balls follows by the same covering
argument as in Step~2 of the proof of Proposition \ref{gammalevel},
using the quasi-triangle inequality in $L(\gamma,q)$.
\end{proof}

\section{Estimates when $\mu \in L\log L$}\label{lloglsec}

As in the preceding section, we first derive uniform a priori estimates for more regular solutions and then complement them with an approximation procedure.  A main difference is that the a priori estimates here, namely \rif{laplap} and \rif{cappino} below, are less explicit in order to facilitate a later passage to the limit. 
\begin{proposition}\label{proplogl}
Let $p>1$ and let
$u$ be a weak solution to \eqref{mainex} under
assumptions $\textnormal{\texttt{A}}(s_\eps, L_0)$ in \eqref{0bis} with $L_0$ in \eqref{lambdone}, $s_\eps=s+\eps$, $s\geq 0$, $\eps\in (0,1)$, $a\in C^1(\mathbb R^n;\mathbb R^n)$ and $\mu\in L^{\infty}_{\loc}(\Omega)$. Let  $B_R\Subset B_{2R}\subset\Omega$ be concentric balls. For every $\mathfrak t, \ttt>0$ we have 
\eqn{laplap}
$$
\int_{B_{R}} (|Da(Du)|-\mathfrak t)_+\dx
\le \frac{c|B_{2R}|\mathfrak s(u,\mu,s_\eps)^2}{\mathfrak t}
   +c\int_{B_{2R}}|\mu|
      \log\left(1+\frac{|\mu|}{\mathfrak t}\right)\dx,
$$
where 
\eqn{starty}
$$
\mathfrak s\equiv \mathfrak s(u,\mu,s_\eps):=\frac1R 
\dashint_{B_{2R}}
(|a(Du)|+s_{\eps}^{p-1})\dx +\dashint_{B_{2R}}|\mu|\dx,
$$ 
and 
\eqn{cappino}
$$
\int_{B_{R}} |Da(Du)|\dx
\le \frac cR\int_{B_{2R}}(|a(Du)|+s_{\eps}^{p-1})\dx
   +c\ttt|B_{2R}|+c\int_{B_{2R}}|\mu|\log\left(\textnormal{e}+\frac{|\mu|}{\ttt}\right)\dx.
$$
Both estimates hold with $c\equiv c(n,p,\Lambda)$ and remain valid on concentric cubes $Q_R\Subset Q_{2R}\subset \Omega$.
\end{proposition}

\begin{proof} We apply Proposition~\ref{gammalevel} with $s=s_\eps$, $L=L_0$
and $\gamma_0=2$. We write $B=B_R$ and $2B=B_{2R}$. 
We first prove  
\eqref{laplap}. To this aim, using the layer-cake formula we write
$$
\int_B (|Da(Du)|-\mathfrak t)_+\dx
=\int_{\mathfrak t}^{\infty}
  |\{x\in B:|Da(Du)(x)|>\tau\}|\,{\rm d}\tau .
$$
Integrating the level-set inequality \eqref{gamma.level} over $(\mathfrak t,\infty)$ now gives
$$
\begin{aligned}
\int_B (|Da(Du)|-\mathfrak t)_+\dx
&\le \frac{c|2B|\mathfrak s^2}{\mathfrak t}
 +c\int_{\mathfrak t}^{\infty}\frac{1}{\tau^2}
      \int_{2B\cap\{|\mu|\le\tau\}}\mu^2\dx\,{\rm d}\tau \\
&\quad
 +c\int_{\mathfrak t}^{\infty}\frac{1}{\tau}
      \int_{2B\cap\{|\mu|>\tau/2\}}|\mu|\dx\,{\rm d}\tau, 
\end{aligned}
$$
where $c\equiv c(n,p,\Lambda)$ (recall the dependence of $L_0$ in \rif{lambdone}). 
We change the order of integration in the last two integrals appearing in the above display. For the first of these, Tonelli's theorem gives
$$
\begin{aligned}
\int_{\mathfrak t}^{\infty}\frac{1}{\tau^2}
  \int_{2B\cap\{|\mu|\le\tau\}}\mu^2\dx\,{\rm d}\tau
&=\int_{2B}\mu(x)^2
  \int_{\max\{\mathfrak t,|\mu(x)|\}}^\infty
             \frac{{\rm d}\tau}{\tau^2} \dx =\int_{2B}\frac{\mu^2}{\max\{\mathfrak t,|\mu|\}}\dx .
\end{aligned}
$$
For the remaining term, the range of integration is
$\mathfrak t<\tau<2|\mu(x)|$, which is nonempty precisely when
$2|\mu(x)|>\mathfrak t$. Hence
$$
\begin{aligned}
\int_{\mathfrak t}^{\infty}\frac{1}{\tau}
  \int_{2B\cap\{|\mu|>\tau/2\}}|\mu|\dx\,{\rm d}\tau
&=\int_{2B\cap\{2|\mu|>\mathfrak t\}}|\mu(x)|
 \int_{\mathfrak t}^{2|\mu(x)|}
             \frac{{\rm d}\tau}{\tau} \dx \\
&=\int_{2B\cap\{2|\mu|>\mathfrak t\}}
  |\mu|\log\left(\frac{2|\mu|}{\mathfrak t}\right)\dx .
\end{aligned}
$$
Since $\min\{t,1\}\le c\log(1+t)$ for every $t\ge0$, we have
$$
\frac{\mu^2}{\max\{\mathfrak t,|\mu|\}}
=|\mu|\min\left\{\frac{|\mu|}{\mathfrak t},1\right\}
\le c|\mu|\log\left(1+\frac{|\mu|}{\mathfrak t}\right).
$$
Moreover, $2t\le(1+t)^2$ gives
$$
\log\left(\frac{2|\mu|}{\mathfrak t}\right)
\le 2\log\left(1+\frac{|\mu|}{\mathfrak t}\right)
\qquad\mbox{on }\{2|\mu|>\mathfrak t\}.
$$
Combining these inequalities proves \eqref{laplap}. Now fix $\ttt>0$ and take $\mathfrak t=\max\{\ttt,\mathfrak s\}$.
Using $|Da(Du)|\le\mathfrak t+(|Da(Du)|-\mathfrak t)_+$ and
$\mathfrak s^2/\mathfrak t\le\mathfrak s$ in \eqref{laplap}, we obtain
$$
\int_B |Da(Du)|\dx
\le c|2B|(\ttt+\mathfrak s)
   +c\int_{2B}|\mu|\log\left(1+\frac{|\mu|}{\ttt}\right)\dx .
$$
Controlling
\eqn{grandcontrol}
$$\int_{2B}|\mu|\dx 
\le\int_{2B}|\mu|\log\left(\textnormal{e}+\frac{|\mu|}{\ttt}\right)\dx
,$$ we arrive at \eqref{cappino} and the proof is complete as far as balls are concerned.  Finally, cover $Q_R$ by finitely many balls of radius comparable
to $R$ whose doubles lie in $Q_{2R}$. The number of balls depends
only on $n$, and their starting levels are bounded by $c(n)$ times
the starting level $\mathfrak s$, but this time computed on $Q_{2R}$. Summing \eqref{laplap}
over these balls at the same level $\mathfrak t$ gives \eqref{laplap}
on $Q_R$. Summing \eqref{cappino} with the same $\ttt$ on every ball
gives \eqref{cappino} on $Q_R$ as well. \end{proof}

\begin{proof}[Proof of Theorem \ref{teologl}]
In order to shorten the presentation, we shall denote by $Du$ the gradient of $u$ also when this denotes the approximate gradient $D_{\mathrm{ap}}u$; this comes into play only when $p\leq 2-1/n$. We use the truncations $\mu_i$ in \eqref{troncate}
and the solutions $u_i$ constructed in the proof of Theorem
\ref{teogammagen} in Section \ref{generale}. As in Step~1 of that proof, we take $U=B_R$ with
$B_{2R}\Subset\Omega$ when $p>2-1/n$. As in Step~2, we take $U=Q_R$
with $Q_{8R}\Subset\Omega$ when $1<p\le 2-1/n$. For fixed $i$, apply Proposition \ref{proplogl} to the regularized
solutions $u_{i,j}$ and let $j\to\infty$ as in the proof of
\eqref{gamma.est.i}. By \eqref{approssima4} and $s_j\to s$, we have $\mathfrak s(u_{i,j},\mu_i,s_{j}) \to 
\mathfrak s(u_{i},\mu_i,s)$ (see \rif{starty} for the definition). Weak lower semicontinuity on the left-hand
sides then gives \eqref{laplap} and \eqref{cappino} for $u_i$, with
field $a$, parameter $s$ and datum $\mu_i$. In particular,
$|\mu_i|\le|\mu|$ gives, for every $\ttt>0$,
\eqn{laplap22}
$$
\int_U |Da(Du_i)|\dx
\le \frac cR\int_{2U}(|a(Du_i)|+s^{p-1})\dx
   +c\ttt|2U|+c\int_{2U}|\mu|\log\left(\textnormal{e}+\frac{|\mu|}{\ttt}\right)\dx .
$$
We next show that $a(Du_i)\to a(Du)$ strongly in $L^1(2U;\er^n)$.
For $p>2-1/n$, this follows from \eqref{ragione}. Suppose then that
$1<p\le 2-1/n$, and set this time 
$
t:=n/(n-1)$ and $H:=1+|\mu|\log(\textnormal{e}+|\mu|)$. 
Since $\mu\in L\log L_{\loc}(\Omega)$, we have $H\in L^1(Q_{4R})$.
For every cube $Q_{2r}(y)\Subset Q_{4R}$, the Sobolev--Poincar\'e inequality on $Q_r(y)$ and \eqref{laplap22} with $\ttt=1$ give
$$
\left(\dashint_{Q_r}(|a(Du_i)|+s^{p-1})^t\dx\right)^{1/t}
\le c\dashint_{Q_{2r}}(|a(Du_i)|+s^{p-1})\dx
   +cr\dashint_{Q_{2r}}H\dx .
$$
Since $1/n+1/t=1$, we have
$$
r\dashint_{Q_{2r}}H\dx
=\frac14\left(\int_{Q_{2r}}H\dx\right)^{1/n}
        \left(\dashint_{Q_{2r}}H\dx\right)^{1/t}
\le \frac14\|H\|_{L^1(Q_{4R})}^{1/n}
        \left(\dashint_{Q_{2r}}H\dx\right)^{1/t}.
$$
Combining the last two displays, we may apply Lemma~\ref{giustino}
with $\delta\equiv (p-1)/2$ and $g\equiv \|H\|_{L^1(Q_{4R})}^{t/n}H$.
Using \eqref{gammastima1}$_2$ in the resulting estimate, we obtain
$\sup_i\|a(Du_i)\|_{L^t(Q_{2R})}<\infty$. 
Since $t>1$, the convergence in measure in \eqref{gammastima1}$_1$
and Vitali's theorem yield $a(Du_i)\to a(Du)$ strongly in
$L^1(Q_{2R};\er^n)$. We can now proceed for any $p>1$. The strong convergence
on $2U$ and $|\mu_i|\le|\mu|$ give a uniform bound for the starting
levels in \eqref{laplap}. We therefore infer 
$$
\sup_i\int_U (|Da(Du_i)|-\mathfrak t)_+\dx
\le \frac{C_U}{\mathfrak t}
   +c\int_{2U}|\mu|\log\left(1+\frac{|\mu|}{\mathfrak t}\right)\dx
\longrightarrow 0
\qquad\mbox{as $\mathfrak t\to\infty$}.
$$
This means that the sequence $\{Da(Du_i)\}$ is uniformly integrable on $U$ and therefore we can apply 
Dunford--Pettis theorem, extracting a (not relabelled) weakly convergent subsequence in
$L^1(U;\er^{n\times n})$. A standard test function argument allows us to identify 
the limit, which is the distributional derivative of $a(Du)$. Hence
$a(Du)\in W^{1,1}(U;\er^n)$ and, along this subsequence,
\eqn{debolina}
$$
Da(Du_i)\rightharpoonup Da(Du)
\qquad\mbox{weakly in $L^1(U;\er^{n\times n})$}.
$$
This proves \eqref{localew}. It remains to prove \eqref{logmedia}. Fix $\ttt>0$. By \eqref{debolina}
and the strong convergence on $2U$, we may pass to the limit in
\eqref{laplap22} by weak lower semicontinuity. For $p>2-1/n$ this
already gives the estimate on $B=B_R$. In the singular case, cover
$B$ by at most $c(n)$ cubes $Q_r$ with $r$ comparable to $R$ and
$Q_{8r}\Subset 2B$, and sum the estimates with the same $\ttt$ on every
cube. In both cases we obtain
$$
\int_B |Da(Du)|\dx
\le \frac cR\int_{2B}(|a(Du)|+s^{p-1})\dx
   +c\ttt|2B|+c\int_{2B}|\mu|\log\left(\textnormal{e}+\frac{|\mu|}{\ttt}\right)\dx .
$$
If $\dashint_{2B}|\mu|\dx>0$, take $\ttt\equiv \dashint_{2B}|\mu|\dx$.
Controlling as in \rif{grandcontrol} gives \eqref{logmedia}.
If $\mu=0$ almost everywhere on $2B$, the conclusion follows by
letting $\ttt\downarrow0$.
\end{proof}

\section{Estimates when  $\mu$ is a measure}
This section is devoted to the proof of Theorem \ref{teomisura}. This is given according to the occurrence of \eqref{thebound}. 
\begin{proof}[Proof of Theorem \ref{teomisura} when $p>2-1/n$.]
Fix a ball $B=B_R$ with $2B=B_{2R}\Subset\Omega$ (we can always assume this thanks to Remark \ref{sferetta}), and let
$\{u_i\}$ and $\{\mu_i\}$ be the approximating sequences
in Definition \ref{defisola}. As in \eqref{kappadelta}, set
$\delta:=\min\{1,(p-1)/2\}$. Let $a_j$ and $s_j$ be given
by \eqref{approssima2}, and let $u_{i,j}\in u_i+W^{1,p}_0(2B)$
solve \eqref{solutio} on $2B$. For each fixed $i$, the approximation
argument in Step~1 of the proof of Theorem \ref{teogammagen} in Section \ref{generale}
gives \eqref{approssima3} and \eqref{approssima4}.
In accordance with \eqref{lesse}, we further set
$$
\mathfrak{s}_{i,j}:=
\frac1R\dashint_{2B}
(|a_j(Du_{i,j})|+s_j^{p-1})\dx
+\frac{|\mu_i|(2B)}{|2B|},
$$
and
\eqn{lesse3}
$$
\mathfrak{s}_{i}:=
\frac1R\dashint_{2B}(|a(Du_i)|+s^{p-1})\dx
+\frac{|\mu_i|(2B)}{|2B|},
$$
so that
\eqn{lesse33}
$$\lim_{j\to \infty} \mathfrak{s}_{i,j}=\mathfrak{s}_{i}.$$
Moreover, defining
\eqn{lesse4}
$$
\mathfrak{s}:=
\frac1R\dashint_{2B}(|a(Du)|+s^{p-1})\dx
+\frac{|\mu|(\overline{2B})}{|2B|},
$$
we have, by \eqref{sola.mass}-\eqref{solaflussi} and \eqref{lesse3},
\eqn{superiori}
$$
\limsup_{i\to\infty}|\mu_i|(2B)\le |\mu|(\overline{2B}),
\qquad
\limsup_{i\to\infty}\mathfrak{s}_{i}\le\mathfrak{s}.
$$
We now come to the level-set estimates. For this, fix $\lambda>0$.
Applying Proposition \ref{p.3.1}\footnote{Proposition \ref{p.3.1} is applied here with $a\equiv a_j$, $s\equiv s_j>0$ and $L\equiv L_0$ as defined in \rif{lambdone}.} to $u_{i,j}$,
with vector field $a_j$, gives comparison maps
$v_{i,j,\lambda}\in u_{i,j}+W^{1,p}_0(2B)$. From \eqref{diffe} it follows that
\eqn{diffe22}
$$
|\{a_j(Du_{i,j})\ne a_j(Dv_{i,j,\lambda})\}\cap B|
\le\frac{|\mu_i|(2B)}{\lambda}.
$$
Estimates \eqref{fludelta} and \eqref{predis} in Step~1 of the proof
of Proposition \ref{gammalevel}\footnote{In this setting we are taking $a\equiv a_j$, $s\equiv s_j>0$ and $L\equiv L_0$ as defined in \rif{lambdone}.}, together with \eqref{0.20}$_2$,
give
\eqn{diffe23}
$$
\left(
\dashint_{2B}|a_j(Dv_{i,j,\lambda})|^\delta\dx
\right)^{1/\delta}
\le cR\mathfrak{s}_{i,j}
$$
and
\eqn{diffe24}
$$
\int_B|Da_j(Dv_{i,j,\lambda})|^2\dx \le c|B|\mathfrak{s}_{i,j}^2+c\lambda |\mu_i|(2B),
$$
respectively. We first let $j\to\infty$, keeping $i$ and $\lambda$
fixed.
By \eqref{lesse33}, \eqref{diffe23} and \eqref{diffe24}, the sequence $\{a_j(Dv_{i,j,\lambda})\}_j$ is bounded
in $W^{1,2}(B;\mathbb R^n)$\footnote{Here we are using Poincar\'e's inequality in the following form:
\eqn{measure.poincare.delta}
$$
\left(
\dashint_B|w|^2\dx
\right)^{1/2}
\le
c\left(
\dashint_B|w|^\delta\dx
\right)^{1/\delta}
+cR\left(
\dashint_B|Dw|^2\dx
\right)^{1/2},
$$
valid for every $w\in W^{1,2}(B;\mathbb R^n)$,
with $c\equiv c(n,\delta)$.}. 
By weak compactness and Rellich's theorem,
there exists $ \mathfrak{a}_{i,\lambda}\in W^{1,2}(B;\mathbb R^n)$
such that, up to passing to a not relabelled subsequence 
\eqn{gates0}
$$
\begin{cases}
a_j(Dv_{i,j,\lambda}) \to  \mathfrak{a}_{i,\lambda}
&\quad \mbox{strongly in }L^2(B;\mathbb R^n) \ \mbox{ and almost everywhere}.\\
a_j(Dv_{i,j,\lambda})
\rightharpoonup  \mathfrak{a}_{i,\lambda} & \quad \mbox{weakly in }W^{1,2}(B;\mathbb R^n).
\end{cases}
$$
After passing to yet another (not relabelled) subsequence, as in \eqref{approssima4}, we also have
$a_j(Du_{i,j})\to a(Du_i)$ almost everywhere in $B$.
It follows that
\eqn{gates}
$$
\mathds{1}_{\{a(Du_i)\ne  \mathfrak{a}_{i,\lambda}\}}
\le
\liminf_{j\to\infty}
\mathds{1}_{\{a_j(Du_{i,j})\ne a_j(Dv_{i,j,\lambda})\}}
\qquad\mbox{a.e. in }B.
$$
Indeed, at every point where both sequences converge
and $a(Du_i)\ne  \mathfrak{a}_{i,\lambda}$, we have
$$
a_j(Du_{i,j})-a_j(Dv_{i,j,\lambda})
\to a(Du_i)- \mathfrak{a}_{i,\lambda}\ne0.
$$
Thus the difference remains nonzero for all
sufficiently large $j$.
On $\{a(Du_i)=\mathfrak a_{i,\lambda}\}$, the left-hand side of \eqref{gates} vanishes. Fatou's lemma then yields
\eqn{gates2}
$$
|\{a(Du_i)\ne  \mathfrak{a}_{i,\lambda}\}\cap B|\le\liminf_{j\to\infty}
|\{a_j(Du_{i,j})\ne a_j(Dv_{i,j,\lambda})\}\cap B|\le\frac{|\mu_i|(2B)}{\lambda}.
$$
Since $0<\delta\le1$, \eqref{diffe23} and the strong $L^2$ convergence
in \eqref{gates0}$_1$ give 
$$
\left(
\dashint_B| \mathfrak{a}_{i,\lambda}|^\delta\dx
\right)^{1/\delta}
=
\lim_{j\to\infty}
\left(
\dashint_B|a_j(Dv_{i,j,\lambda})|^\delta\dx
\right)^{1/\delta} \le cR\lim_{j\to\infty}\mathfrak{s}_{i,j}
\stackrel{\eqref{lesse33}}{=}cR\mathfrak{s}_{i}.
$$
Finally, by \eqref{gates0}$_2$, again \eqref{lesse33}
and weak lower semicontinuity, we let $j\to \infty$ in \eqref{diffe24}, concluding with
\eqn{gates3}
$$
\int_B|D \mathfrak{a}_{i,\lambda}|^2\dx \le\liminf_{j\to\infty}
\int_B|Da_j(Dv_{i,j,\lambda})|^2\dx \le c\lambda|\mu_i|(2B)+c|B|\mathfrak{s}_{i}^2.
$$
We now let $i\to\infty$, still keeping $\lambda$ fixed.
The preceding bounds and \eqref{measure.poincare.delta}
imply that $\{ \mathfrak{a}_{i,\lambda}\}_i$ is bounded in
$W^{1,2}(B;\mathbb R^n)$.
Passing to a subsequence, we obtain
$ \mathfrak{a}_{\lambda}\in W^{1,2}(B;\mathbb R^n)$ such that
$$
\begin{cases}
 \mathfrak{a}_{i,\lambda}
\to  \mathfrak{a}_{\lambda}
&\quad \mbox{strongly in }L^2(B;\mathbb R^n)
\mbox{ and almost everywhere}\\
 \mathfrak{a}_{i,\lambda}
\rightharpoonup  \mathfrak{a}_{\lambda}
&\quad \mbox{weakly in }W^{1,2}(B;\mathbb R^n).
\end{cases}
$$
By \eqref{solaflussi}, and up to passing to another not relabelled subsequence, we may also assume that
$a(Du_i)\to a(Du)$ almost everywhere in $B$.
Hence, as for \eqref{gates}, we have
$$
\mathds{1}_{\{a(Du)\ne  \mathfrak{a}_{\lambda}\}}
\le
\liminf_{i\to\infty}
\mathds{1}_{\{a(Du_i)\ne  \mathfrak{a}_{i,\lambda}\}}
$$
almost everywhere in $B$.
Letting this time $i\to \infty$ in \eqref{gates2}, applying Fatou's lemma and recalling \eqref{sola.mass} we obtain
\eqn{measure.b.contact}
$$
|\{a(Du)\ne  \mathfrak{a}_{\lambda}\}\cap B|
\le\frac{|\mu|(\overline{2B})}{\lambda}.
$$
By weak lower semicontinuity, \eqref{gates3} and \eqref{superiori},
we also obtain
\eqn{measure.b.energy}
$$
\int_B|D \mathfrak{a}_{\lambda}|^2\dx
\le c|B|\mathfrak{s}^2+ c\lambda |\mu|(\overline{2B}).
$$
Choose a sequence $\lambda_k\to\infty$ and set
$
U_k:=B\cap\{a(Du)= \mathfrak{a}_{\lambda_k}\}.
$
By \eqref{measure.b.contact},
\eqn{gates5}
$$
\left|B\setminus\bigcup_{k=1}^\infty U_k\right|
\le\inf_k|B\setminus U_k|
\le\inf_k\frac{|\mu|(\overline{2B})}{\lambda_k}=0.
$$
Each $ \mathfrak{a}_{\lambda_k}\in W^{1,2}(B;\mathbb R^n)$ and therefore
is approximately differentiable almost everywhere.
At almost every point of $U_k$, the set $U_k$ has density one
and $\mathfrak a_{\lambda_k}$ is approximately differentiable.
Since $a(Du)=\mathfrak a_{\lambda_k}$ on $U_k$, \eqref{gates5}
gives approximate differentiability of $a(Du)$ almost everywhere
in $B$. Applying the same locality argument on
$B\cap\{a(Du)=\mathfrak a_\lambda\}$ for each fixed $\lambda>0$,
we obtain
\eqn{gates6}
$$
D_{\mathrm{ap}}a(Du)=D \mathfrak{a}_{\lambda}
\qquad\mbox{a.e. on }B\cap\{a(Du)= \mathfrak{a}_{\lambda}\}.
$$
For every $\tau,\lambda>0$, Chebyshev's inequality
and \eqref{measure.b.contact}-\eqref{measure.b.energy}
now give
$$
\begin{aligned}
|\{x\in B:|D_{\mathrm{ap}}a(Du)|>\tau\}|
&\le
|\{a(Du)\ne  \mathfrak{a}_{\lambda}\}\cap B|
+|\{x\in B:|D \mathfrak{a}_{\lambda}|>\tau\}|\\
&\le
|\{a(Du)\ne  \mathfrak{a}_{\lambda}\}\cap B|
+\frac1{\tau^2}\int_B|D \mathfrak{a}_{\lambda}|^2\dx\\
&\le
\frac{|\mu|(\overline{2B})}{\lambda}+\frac{c|B|\mathfrak{s}^2}{\tau^2}
+\frac{c\lambda |\mu|(\overline{2B})}{\tau^2}.
\end{aligned}
$$
Choosing $\lambda=\tau$, we obtain
$$
|\{x\in B:|D_{\mathrm{ap}}a(Du)|>\tau\}|
\le \frac{c|B|\mathfrak{s}^2}{\tau^2}+
\frac{c|\mu|(\overline{2B})}{\tau}.
$$
Again recalling \eqref{lesse4}, this immediately implies that
$$
\sup_{\tau>\mathfrak{s}}
\tau | \{x\in B : |D_{\mathrm{ap}}a(Du)|>\tau \} |
\leq c|B|\mathfrak{s}+c|\mu|(\overline{2B}).
$$
On the other hand, for $0<\tau\le\mathfrak{s}$, we trivially estimate
$
\tau|\{x\in B:|D_{\mathrm{ap}}a(Du)|>\tau\}|
\le |B|\mathfrak{s}
$
and therefore
$$
\sup_{\tau>0} \tau|\{x\in B:|D_{\mathrm{ap}}a(Du)|>\tau\}|\leq c|B|\mathfrak{s},
$$
that is, recalling the definition of $\mathfrak{s}$ in \eqref{lesse4} and the one in \eqref{marc},
$$
\|D_{\mathrm{ap}}a(Du)\|_{\mathcal M^1(B)}\le
\frac{c}{R}\int_{2B}(|a(Du)|+s^{p-1})\dx
+c|\mu|(\overline{2B}).
$$
Finally, apply the preceding estimate with $B=B_r$, where
$0<r<R$. Since $B_r\uparrow B_R$ and
$\overline{B_{2r}}\uparrow B_{2R}$ as $r\uparrow R$,
passing to the limit at each level $\tau>0$ and then taking
the supremum over $\tau$ gives \eqref{misureprin}.
Since $B_R$ was arbitrary, the proof is complete.
\end{proof}

\begin{proof}[Proof of Theorem \ref{teomisura} when $1<p\leq 2-1/n$.]
As in Step~2 of the proof of Theorem \ref{teogammagen} in Section \ref{generale}, it suffices
to prove that $a(D_{\mathrm{ap}}u)$ is approximately differentiable
almost everywhere in $Q_R$ and that
\eqn{misureprin.singular.cube}
$$
\|D_{\mathrm{ap}}a(D_{\mathrm{ap}}u)\|_{\mathcal M^1(Q_R)}
\le
\frac cR\int_{Q_{4R}}(|a(D_{\mathrm{ap}}u)|+s^{p-1})\dx
+c|\mu|(Q_{8R})
$$
whenever $Q_R\Subset Q_{8R}\Subset\Omega$ are concentric cubes; the case on balls follows by a standard covering argument. Fix such a cube $Q_{8R}$ and let $\{u_i\}$ and $\{\mu_i\}$ be
the approximating sequences in Definition \ref{solasingolare}.
We follow the proof of Theorem \ref{teomisura}, solving the
regularized problems \eqref{solutio} on $Q_{4R}$ and constructing
the comparison maps $v_{i,j,\lambda}$ on $Q_{2R}$.
By Step~2 of the proof of Proposition \ref{gammalevel} and
\eqref{0.20}$_2$, estimates \eqref{diffe22}-\eqref{diffe24} hold
with $Q_R$ and $Q_{2R}$ in place of $B$ and $2B$, respectively,
with $\delta=(p-1)/2$ and the starting level computed on $Q_{4R}$
as in \eqref{lesseq}. For the two passages to the limit, in $j$ and $i$, recall that, for fixed $i$,
\eqref{approssima4} gives $a_j(Du_{i,j})\to a(Du_i)$ strongly in
$L^1(Q_{4R};\er^n)$ as $j\to\infty$, while Remark \ref{solino}
gives $a(Du_i)\to a(D_{\mathrm{ap}}u)$ strongly in the same space
as $i\to\infty$. Moreover, covering $\overline{Q_{4R}}$ by
finitely many balls whose closures lie in $Q_{8R}$ (note that it is possible to do this keeping their
number depending only on $n$) and applying \eqref{sola.mass} on
each ball, we obtain
$$
\limsup_{i\to\infty}|\mu_i|(Q_{4R})\le c(n)|\mu|(Q_{8R}).
$$
We can therefore repeat the compactness argument in the proof
of Theorem \ref{teomisura}, using \eqref{measure.poincare.delta}
on $Q_R$ and letting first $j\to\infty$ and then $i\to\infty$.
The contact set argument in \eqref{gates5}-\eqref{gates6} gives
the approximate differentiability of $a(D_{\mathrm{ap}}u)$
almost everywhere in $Q_R$, and the subsequent level-set
estimate gives \eqref{misureprin.singular.cube}.
\end{proof}
\section{Proof of Theorem \ref{megliosola} and  Remark \ref{solare}}\label{dualinosec}
\begin{proof}[Proof of Theorem \ref{megliosola}]
It suffices to prove \eqref{solalta} for $0<\delta\le1$, since
the case $\delta>1$ follows from H\"older's inequality.
We repeat the approximation argument in Steps~1 and~2 of the
proof of Theorem \ref{teogammagen} in Section \ref{generale}, on balls for $p>2-1/n$
and on cubes for $1<p\le2-1/n$, applying Corollary \ref{t.higher}
to $u_{i,j}$ with $\sigma_0$ chosen uniformly in $j$
by \eqref{a.mollification.structure}, which guarantees that the dependence of the constants on $\Lambda$ remains stable.  Since $0<\delta\le1$, the strong $L^1$ convergence in
\eqref{approssima4} gives convergence of the oscillation term
as $j\to\infty$. The same holds as $i\to\infty$ by
\eqref{ragione} in the first case and by \eqref{ledue}$_1$ in the
second. Here \eqref{ledue}$_1$ follows by taking both Lorentz
indices equal to $3/2$ in Step~2, since $\gamma\ge2$ and
$\mu\in L^\gamma_{\loc}(\Omega)$. Moreover, $\mu_i\to\mu$
strongly in $L^\gamma(B_{2R})$ and $L^\gamma(Q_{2R})$,
respectively. Weak compactness and lower semicontinuity now
give \eqref{locally} and \eqref{solalta}, using the same covering
argument as in Step~2 to recover the estimate on balls in the
singular case.
\end{proof}

\begin{proof}[Proof of Remark \ref{solare}] We use some of the arguments already used in the proof of Theorem \ref{teogammagen} in Section \ref{generale}, keeping the notation used there. Indeed, 
fix $Q_{4R}\Subset\Omega$ and let $\{\bar u_i\}$ and $\{\bar \mu_i\}$ be
the approximating sequences provided by Definitions \ref{defisola} and \ref{solasingolare}, according to the occurrence of \eqref{thebound}. 
Since $\mu\in W^{-1,p'}(Q_{2R})$ by \eqref{dualino}, there exists a unique solution 
$u_i\in \bar u_i+W^{1,p}_0(Q_{2R})$ to
\eqn{approssima1111}
$$
\begin{cases}
\displaystyle
\ -\diver\,a(Du_i)=\mu\quad &\mbox{in} \ \ Q_{2R}\\
\displaystyle
\ u_i=\bar u_i\quad &\mbox{on} \ \ \partial Q_{2R}.
\end{cases}
$$
We use the comparison arguments preceding \eqref{ragione} and
leading to \eqref{sottosotto} in the proof of Theorem \ref{teogammagen} in Section \ref{generale},
taking $\mu$ itself in place of $\mu_i$. Indeed,
$\bar \mu_i-\mu\to0$ in $L^1(Q_{2R})$, and the integrals of
$|\bar \mu_i|+H_s(D\bar u_i)^{(p-1)/2}$ over $Q_{4R}$ are uniformly bounded.
Thus, fixing $0<\delta<\min\{1,p-1,(p-1)^2/2\}$, we obtain
\eqn{sonolimitati}
$$
\dashint_{Q_{2R}}|Du_i-D\bar u_i|^\delta\dx\to0,
\qquad
\sup_i\dashint_{Q_{2R}}|Du_i|^\delta\dx<\infty.
$$
By \eqref{sola.conv} and \eqref{solasingulare}, $Du_i$ converges
in measure on $Q_{2R}$ to $Du$ when $p>2-1/n$, and to
$D_{\mathrm{ap}}u$ when $1<p\le 2-1/n$. By \eqref{dualino}, we
may write $\mu=-\diver H$ in $Q_{2R}$ with
$H\in L^{p'}(Q_{2R};\er^n)$. Fix
$\max\{1,np/(n+p)\}<\theta<\min\{n,p\}$. For every cube $Q_{2r}=Q_{2r}(y)\Subset Q_{2R}$, choose
$\eta\in C^\infty_0(Q_{2r})$ with $0\le\eta\le1$,
$\eta\equiv1$ on $Q_r$ and $|D\eta|\le c/r$.
Testing \eqref{approssima1111} with $\eta^p(u_i-(u_i)_{Q_{2r}})$
and applying the Sobolev--Poincar\'e inequality on $Q_{2r}$, we obtain
$$
\left(\dashint_{Q_r}|Du_i|^p\dx\right)^{\theta/p}
\le c\dashint_{Q_{2r}}|Du_i|^\theta\dx
   +c\left(\dashint_{Q_{2r}}(|H|^{p'}+s^p)\dx\right)^{\theta/p}.
$$
We next apply Lemma~\ref{giustino} with $f\equiv |Du_i|^\theta$,
$t\equiv p/\theta$, $g\equiv |H|^{p'}+s^p$ and the exponent $\delta/\theta$. 
This gives 
$$
\left(\dashint_{Q_R}|Du_i|^p\dx\right)^{1/p}
\le c\left(\dashint_{Q_{2R}}|Du_i|^\delta\dx\right)^{1/\delta}
   +cs+c\left(\dashint_{Q_{2R}}|H|^{p'}\dx\right)^{1/p}.
$$
By \eqref{sonolimitati} the right-hand side is uniformly bounded with respect to $i$. Passing to a not relabelled 
almost everywhere convergent subsequence and applying Fatou's lemma in a standard way, 
we obtain that $Du\in L^p(Q_R;\er^n)$ when $p>2-1/n$ and that 
$D_{\mathrm{ap}}u\in L^p(Q_R;\er^n)$ when $1<p\leq 2-1/n$. In the first case $u\in W^{1,1}_{\loc}(\Omega)$ by definition and  therefore $u\in W^{1,p}(Q_R)$. In the second
case, take $\eta_k\in C^1_0(\er)$ equal to the identity on $[-k,k]$,
with $\sup_k\|\eta_k'\|_\infty<\infty$. By \eqref{ghost} and the
chain rule for approximate gradients,
$
D\eta_k(u)=\eta_k'(u)D_{\mathrm{ap}}u$
almost everywhere in $Q_R$.
Thus $\eta_k(u)\in W^{1,p}(Q_R)$ for each $k$. Since
$|\eta_k(u)|\le c|u|$, the $L^p$ version of
\eqref{measure.poincare.delta} on $Q_R$, with $\delta=p-1$, gives
$$
\left(\dashint_{Q_R}|\eta_k(u)|^p\dx\right)^{1/p}
\le c\left(\dashint_{Q_R}|u|^{p-1}\dx\right)^{1/(p-1)}
+cR\left(\dashint_{Q_R}|D_{\mathrm{ap}}u|^p\dx\right)^{1/p}.
$$
Hence $\{\eta_k(u)\}$ is bounded in $W^{1,p}(Q_R)$. Since
$\eta_k(u)\to u$ almost everywhere and
$D\eta_k(u)\to D_{\mathrm{ap}}u$ strongly in $L^p(Q_R;\er^n)$,
we conclude that $u\in W^{1,p}(Q_R)$ with
$Du=D_{\mathrm{ap}}u$ almost everywhere.
Since $Q_{4R}\Subset\Omega$ was arbitrary, $u\in W^{1,p}_{\loc}(\Omega)$. 
\end{proof}


\begin{thebibliography}{}
\bibitem[ABC14]{abc14}
G. Alberti, S. Bianchini, G. Crippa,
On the $L^p$-differentiability of certain classes of functions.
\emph{Rev. Mat. Iberoam.} 30, 349--367, (2014).
\bibitem[ACFJK20]{acfjk20}
K. Astala, A. Clop, D. Faraco, J. J{\"a}{\"a}skel{\"a}inen, A. Koski,
Improved H{\"o}lder regularity for strongly elliptic PDEs. 
\emph{J. Math. Pures Appl.} 140, 230--258, (2020). 
\bibitem[AKM18]{akm18} B. Avelin, T. Kuusi, G. Mingione, Nonlinear Calderón-Zygmund theory in the limiting case. \emph{Arch. Ration. Mech. Anal.} 227, 663–714, (2018). 
\bibitem[BDW20]{bdw20}
A.~Kh. Balci, L. Diening, M. Weimar,
Higher order Calder\'on--Zygmund estimates for the $p$-Laplace equation.
\emph{J. Diff. Equ.} 268, 590--635, (2020).
\bibitem[BBGGPV95]{isei}
P. B\'enilan, L. Boccardo, T. Gallou\"et, R. Gariepy, M. Pierre, J. L. V\'azquez,
An $L^1$-theory of existence and uniqueness of solutions of nonlinear elliptic equations.
\emph{Ann. Sc. Norm. Sup. Pisa Cl. Sci. (IV)} 22, 241--273, (1995).
\bibitem[BG89]{bg89}
L. Boccardo, T. Gallou\"et,
Nonlinear elliptic and parabolic equations involving measure data.
\emph{J. Funct. Anal.} 87, 149--169, (1989).
\bibitem[BG92]{bg92}
L. Boccardo, T. Gallou\"et,
Nonlinear elliptic equations with right hand side measures.
\emph{Comm. Partial Diff. Equ.} 17, 641--655, (1992).
\bibitem[BGV93]{bgv93}
L. Boccardo, T. Gallou\"et, J. L. V\'azquez,
Nonlinear elliptic equations in $\mathbb R^N$ without growth restrictions on the data.
\emph{J. Diff. Equ.} 105, 334--363, (1993).
\bibitem[BS68]{bs68}
H. Br\'ezis, G. Stampacchia,
Sur la r\'egularit\'e de la solution d'in\'equations elliptiques.
\emph{Bull. Soc. Math. France} 96, 153--180, (1968).
\bibitem[CZ52]{cz52}
A. P. Calder\'on, A. Zygmund,
On the existence of certain singular integrals.
\emph{Acta Math.} 88, 85--139, (1952).
\bibitem[CM14]{cm14}
A. Cianchi, V.~G. Maz'ya,
Gradient regularity via rearrangements for $p$-Laplacian type elliptic boundary value problems.
\emph{J. Eur. Math. Soc.} 16, 571--595, (2014).
\bibitem[CM17]{cm17}
A. Cianchi, V.~G. Maz'ya,
Quasilinear elliptic problems with general growth and merely integrable, or measure, data.
\emph{Nonlinear Anal.} 164, 189--215, (2017).
\bibitem[CM18]{cm18} A. Cianchi, V.~G. Maz'ya, Second-order two-sided estimates in
nonlinear elliptic problems. \emph{Arch. Ration. Mech. Anal.} 229, 569--599, (2018).
\bibitem[CM20]{cm20}
A. Cianchi, V.~G. Maz'ya,
Second-order regularity for parabolic $p$-Laplace problems.
\emph{J. Geom. Anal.} 30, 1565--1583, (2020).
\bibitem[DMOP99]{iquattro}
G. Dal Maso, F. Murat, L. Orsina, A. Prignet,
Renormalized solutions of elliptic equations with general measure data.
\emph{Ann. Sc. Norm. Sup. Pisa Cl. Sci. (IV)} 28, 741--808, (1999).
\bibitem[DFM23]{dfm23} C. De Filippis, G. Mingione, Nonuniformly elliptic Schauder theory.  \emph{Invent. Math.} 234, 1109--1196, (2023).
\bibitem[DFM25]{dfm25}
C. De Filippis, G. Mingione,
The sharp growth rate in nonuniformly elliptic Schauder theory.
\emph{Duke Math. J.} 174, 1775--1848, (2025).
\bibitem[DKS12]{dks12}
L. Diening, P. Kaplick\'y, S. Schwarzacher,
BMO estimates for the $p$-Laplacian.
\emph{Nonlinear Anal.} 75, 637--650, (2012).
\bibitem[DHM97]{dhm97}
G. Dolzmann, N. Hungerb\"uhler, S. M\"uller,
Non-linear elliptic systems with measure-valued right hand side.
\emph{Math. Z.} 226, 545--574, (1997).
\bibitem[D87]{d87}
F. Duzaar, Variational inequalities and harmonic mappings.
\emph{J. Reine Angew. Math.} 374, 39--60, (1987).
\bibitem[DM10]{dm10}
F. Duzaar, G. Mingione,
Gradient estimates via linear and nonlinear potentials.
\emph{J. Funct. Anal.} 259, 2961--2998, (2010).
\bibitem[FM82]{fm82}
J. Frehse, U. Mosco,
Irregular obstacles and quasi-variational inequalities of stochastic impulse control.
\emph{Ann. Sc. Norm. Sup. Pisa Cl. Sci. (IV)} 9, 105--157, (1982).
\bibitem[F90]{f90}
M. Fuchs, H\"older continuity of the gradient for degenerate variational inequalities.
\emph{Nonlinear Anal.} 15, 85--100, (1990).
\bibitem[FM00]{fm00}
M. Fuchs, G. Mingione,
Full $C^{1,\alpha}$-regularity for free and constrained local minimizers of elliptic variational integrals with nearly linear growth.
\emph{manuscripta math.} 102, 227--250, (2000).
\bibitem[G83]{gia83}
M. Giaquinta,
\emph{Multiple integrals in the calculus of variations
and nonlinear elliptic systems}. 
Annals of Mathematics Studies, vol.~105,
Princeton University Press, Princeton, NJ, 1983.
\bibitem[GG82]{gg82} M. Giaquinta, E. Giusti, On the regularity of the minima of variational integrals.
\emph{Acta Math.} 148, 31--46, (1982).
\bibitem[GM12]{gm12}
M. Giaquinta, L. Martinazzi,
\emph{An introduction to the regularity theory for elliptic systems,
harmonic maps and minimal graphs}.
Second edition, Appunti. Scuola Normale Superiore di Pisa
(Nuova Serie), vol.~11, Edizioni della Normale, Pisa, 2012.
\bibitem[GT01]{gt01}
D. Gilbarg, N.~S. Trudinger,
\emph{Elliptic partial differential equations of second order}.
Classics in Mathematics, Springer-Verlag, Berlin--Heidelberg, 2001.
\bibitem[Giu03]{giu03}
E. Giusti,
\emph{Direct methods in the calculus of variations}.
World Scientific, Singapore, 2003.
\bibitem[GM23]{gm23}
U. Guarnotta, S. Mosconi,
A general notion of uniform ellipticity and the regularity of the stress field
for elliptic equations in divergence form.
\emph{Anal. PDE} 16, 1955--1988, (2023).
\bibitem[IV99]{iv99}
T. Iwaniec, A. Verde,
On the operator $\mathcal{L}(f)=f\log|f|$.
\emph{J. Funct. Anal.} 169, 391--420, (1999).
\bibitem[KKT11]{kkt11}
T. Kilpel\"ainen, T. Kuusi, A. Tuhola-Kujanp\"a\"a,
Superharmonic functions are locally renormalized solutions.
\emph{Ann. Inst. H. Poincar\'e Anal. Non Lin\'eaire} 28, 775--795, (2011).
\bibitem[KM11]{km11}
T. Kuusi, G. Mingione,
A surprising linear type estimate for nonlinear elliptic equations.
\emph{C. R. Math. Acad. Sci. Paris} 349, 889--892, (2011).
\bibitem[KM14]{km14}
T. Kuusi, G. Mingione, Guide to nonlinear potential estimates. \emph{Bull. Math. Sci.} 4, 1--82, (2014).
\bibitem[KM18]{km18}
T. Kuusi, G. Mingione,
Vectorial nonlinear potential theory.
\emph{J. Eur. Math. Soc.} 20, 929--1004, (2018).
\bibitem[LSW63]{lsw63}
W. Littman, G. Stampacchia, H. F. Weinberger,
Regular points for elliptic equations with discontinuous coefficients.
\emph{Ann. Sc. Norm. Sup. Pisa Cl. Sci. (III)} 17, 43--77, (1963).
\bibitem[Man86]{man86}
J. J. Manfredi,
Regularity of the gradient for a class of nonlinear possibly
degenerate elliptic equations.
Ph.D. Dissertation, Washington University in St. Louis, (1986).
\bibitem[Man88]{man88}
J. J. Manfredi,
Regularity for minima of functionals with $p$-growth.
\emph{J. Diff. Equ.} 76, 203--212, (1988).
\bibitem[Mar85]{mar85}
P. Marcellini,
Approximation of quasiconvex functions, and lower semicontinuity of multiple integrals.
\emph{manuscripta math.} 51, 1--28, (1985).
\bibitem[Min07]{min07} G. Mingione, The Calderón–Zygmund theory for elliptic problems with measure data. \emph{Ann. Sc. Norm. Sup. Pisa Cl. Sci. (V)} 6, 195--261, (2007).
\bibitem[Min10]{min10}
G. Mingione, Gradient estimates below the duality exponent.
\emph{Math. Ann.} 346, 571--627, (2010).
\bibitem[Min11]{min11}
G. Mingione,
Nonlinear measure data problems.
\emph{Milan J. Math.} 79, 429--496, (2011).
\bibitem[NP19]{np19}
Q.-H. Nguyen, N. C. Phuc,
Good-$\lambda$ and Muckenhoupt--Wheeden type bounds
in quasilinear measure datum problems, with applications.
\emph{Math. Ann.} 374, 67--98, (2019).
\bibitem[NP22]{np22}
Q.-H. Nguyen, N. C. Phuc,
Existence and regularity estimates for quasilinear equations with measure data: the case $1<p\leq (3n-2)/(2n-1)$. 
\emph{Anal. PDE} 15, 1879--1895, (2022).
\bibitem[NP23]{np23}
Q.-H. Nguyen, N. C. Phuc,
A comparison estimate for singular $p$-Laplace equations
and its consequences. \emph{Arch. Ration. Mech. Anal.} 247:49, (2023).
\bibitem[R05]{rod05}
J. F. Rodrigues,
Stability remarks to the obstacle problem for $p$-Laplacian type equations.
\emph{Calc. Var.} 23, 51--65, (2005).
\end{thebibliography}
\end{document}